\documentclass[12 pt]{article}
\usepackage[english]{babel}
\usepackage[utf8]{inputenc}
\usepackage{johd}
\usepackage{natbib}
\usepackage{multirow}
\usepackage{graphicx}
\usepackage{subcaption}
\usepackage{multirow}
\usepackage{makecell}

\usepackage{geometry}
 \usepackage[ruled,vlined]{algorithm2e}
 
\usepackage[shortlabels]{enumitem}
\usepackage{graphicx,  amssymb,amsmath,amsthm, amsfonts, tikz} 
\usepackage[font=small,labelfont=bf]{caption}
\usepackage{subcaption}
\everymath{\displaystyle}

\newtheorem{theorem}{Theorem}
\newtheorem{lemma}{Lemma}
\newtheorem{remark}{Remark}

\title{Imaging-based contrast source inversion for biharmonic inverse scattering with phased and phaseless data}

 \author{Dinh-Liem Nguyen\thanks{Department of Mathematics, Kansas State University, Manhattan, KS 66506 (\href{mailto:dlnguyen@ksu.edu}{dlnguyen@ksu.edu})} \and  Nhung H. Nguyen\thanks{Department of Mathematics, Kansas State University, Manhattan, KS 66506 (\href{mailto:nhungnh@ksu.edu}{nhungnh@ksu.edu})} \and  Thi-Phong Nguyen\thanks{Department of Mathematical Sciences, New Jersey Institute of Technology, Newark, NJ 07102 (\href{mailto:thiphong.nguyen@njit.edu}{thiphong.nguyen@njit.edu})}} 

 \date{}

\begin{document}
\maketitle
\begin{abstract}
\noindent We propose an imaging-based contrast source inversion (IB-CSI) 
method for quantitative reconstruction in two-dimensional 
biharmonic inverse scattering with phased and phaseless 
measurements. 
The key idea is to employ the imaging function not only to localize 
the scatterers and initialize the iterative reconstruction but also 
to formulate a new data equation for quantitative inversion. For 
phaseless measurements, we derive in closed form the leading 
interference term in the imaging function, which is usually treated 
as an error of order $\mathcal O(R^{-1/2})$. Incorporating  this term into the data equation improves the asymptotic accuracy to 
$\mathcal O(R^{-1})$, where $R$ is the measurement radius. Unlike the quadratic data equation of conventional phaseless CSI, the 
resulting data equation is real-linear in the contrast source. Moreover, once the imaging function 
is computed, the computational cost per iteration is independent of 
the number of measurement points. Numerical experiments demonstrate that IB-CSI  consistently exhibits milder semi-convergence than conventional CSI 
methods in the presence of measurement noise, making the 
reconstruction less sensitive to the choice of stopping index. It 
also achieves a lower optimal error for phased data and comparable 
accuracy for phaseless data.
\end{abstract}

\noindent \keywords{inverse scattering, biharmonic waves, contrast source inversion, phaseless data, imaging function, qualitative indicator, quantitative reconstruction}\\

\section{Introduction}

We consider the inverse biharmonic scattering problem of recovering 
a spatially varying contrast function from phased or phaseless 
boundary measurements. While inverse scattering problems governed 
by second-order wave equations have been extensively studied, 
their counterparts for fourth-order wave equations have received 
comparatively less attention. The biharmonic operator differs 
from the Helmholtz operator in that its fundamental solution 
contains both propagating and exponentially decaying components. 
The mathematical analysis of forward and inverse biharmonic 
scattering problems, including well-posedness, uniqueness, and 
stability, has been investigated in 
\cite{CejaAyalaHarrisSanchezVizuet2025,LiWang2024,
RabieniaHaratbar2021,TyniSerov2018}.

Most existing numerical methods for inverse biharmonic scattering 
focus on qualitative reconstruction of the location and shape 
of scatterers, including direct imaging and sampling
methods \cite{CejaAyalaHarrisOzochiawaeze2026,
HarrisLiOzochiawaeze2026,ZhuGe2025}. Quantitative reconstruction 
has also been investigated using high-frequency asymptotic 
formulas \cite{HarjuKultimaSerovTyni2021} and inverse backscattering 
Born approximations \cite{KultimaSerov2022}. However, numerical 
methods for quantitative reconstruction that retain the full 
nonlinear scattering model remain largely unexplored, even for 
phased measurements. Quantitative reconstruction from phaseless 
measurements presents additional challenges, although substantial 
progress has been made for inverse scattering problems governed 
by second-order wave equations; see, for example, 
\cite{KlibanovEtAl2018}.
For quantitative inverse medium scattering, contrast source 
inversion (CSI) provides an effective iterative framework 
\cite{VanDenBergAbubakar2001,VanDenBergKleinman1997,
VanDenBergVanBroekhovenAbubakar1999}. By introducing the contrast 
source as the product of the unknown contrast and the total field, 
CSI avoids repeatedly solving the forward scattering problem 
during the inversion. Extensions of CSI to phaseless measurements 
have been developed for electromagnetic and scalar inverse 
scattering problems \cite{LiZhengLi2009,ZhengLiLi2009}. 
In these extensions, the data equation is quadratic in the 
contrast source, making the inversion more nonlinear than 
in the phased case.

Qualitative imaging methods, including those developed for 
phaseless data \cite{Chen2015PhaselessIB}, have also been combined 
with quantitative inversion to reduce the computational domain 
\cite{ItoJinZou2013}. In such approaches, the imaging function 
primarily provides geometric information about the scatterers, 
while quantitative reconstruction is performed using the original 
measurement data. A different approach is to exploit the 
mathematical relationship between the imaging function and the 
unknown coefficient or source to formulate a new data equation 
for quantitative inversion. Building on the imaging functional 
introduced in \cite{LeNguyenNguyenTruong2023}, we have recently 
explored this direction by integrating sampling-based imaging 
equations with the inverse Born series for phaseless inverse 
scattering \cite{NguyenTruong2026} and with a spectral model-informed 
neural network for inverse source problems 
\cite{NguyenRavi2026}.

In this paper we propose an imaging-based contrast source inversion 
(IB-CSI) method for inverse biharmonic scattering with phased and 
phaseless measurements. The method is based on the full nonlinear scattering 
model rather than a linearized approximation, and the imaging function serves three purposes: 
reducing the computational domain, providing an initial guess, and 
formulating a new data equation for quantitative reconstruction.
Our main analytical contribution concerns the phaseless case. The 
accuracy of phaseless imaging functions is limited by an interference 
term that is usually treated as an error of order 
$\mathcal O(R^{-1/2})$, where $R$ is the measurement radius. We derive 
this term in closed form and show that it depends on the contrast 
source only through its forward and backward far fields. It can 
therefore be moved from the error into the model, which improves the 
asymptotic accuracy to $\mathcal O(R^{-1})$ and makes the phaseless 
data equation as accurate as the phased one. The resulting data 
equation is real-linear in the contrast source, in contrast to the 
quadratic data equation of conventional phaseless CSI, and it is 
approximate where the latter is exact. Since the derivation uses only 
far field asymptotics, the construction is not restricted to the 
biharmonic setting. Moreover, once the imaging function is computed, 
the computational cost per iteration is independent of the number of 
measurement points.

Numerical experiments are conducted to investigate the performance of 
IB-CSI under different measurement configurations and noise levels. 
Comparisons with conventional CSI~\cite{VanDenBergKleinman1997} and its phaseless counterpart~\cite{LiZhengLi2009} demonstrate that the proposed method exhibits consistently 
milder semi-convergence in the presence of measurement noise, which 
makes the reconstruction less sensitive to the choice of stopping 
index. It also achieves a lower optimal error than CSI for phased 
data and comparable accuracy for phaseless data. In the phaseless 
case we further examine the effect of the correction term and confirm 
the improvement in the accuracy of the imaging equation predicted by 
Theorem 1.

The remainder of this paper is organized as follows. 
Section \ref{section2} introduces the forward and inverse 
biharmonic scattering problems. Section \ref{section3} presents 
the imaging functions and their mathematical analysis. 
Section \ref{section4} develops the imaging-based quantitative 
reconstruction method. Numerical experiments are presented 
in Section \ref{section5}.

\section{Problem setup}
\label{section2}

Let $D\subset\mathbb{R}^2$ be a bounded domain with smooth 
boundary containing the inhomogeneity, which is characterized 
by a contrast function $q\in L^\infty(\mathbb{R}^2)$ satisfying 
$\operatorname{supp}(q)\subset\overline{D}$. 
We consider the incident plane wave
$$u^i(x,d)=e^{ikx\cdot d}, \qquad x\in\mathbb{R}^2,\,d\in\mathbb{S}^1,$$
where $k>0$ is the wave number and $d\in\mathbb{S}^1$ denotes the incident direction.
We consider the scattering problem governed by the 
biharmonic wave equation
\begin{equation}\notag
\Delta^2 u-k^4(1+q(x))u=0 \qquad\text{in }\mathbb{R}^2,
\end{equation}
where the total field $u$ is decomposed as $u=u^i+u^s,$
with $u^s$ denoting the scattered field. Since the incident field satisfies
\[
\Delta^2u^i-k^4u^i=0 \qquad\text{in }\mathbb{R}^2,
\]
the scattered field satisfies
\begin{equation}\notag
\Delta^2u^s-k^4u^s=k^4q(x)u \qquad\text{in }\mathbb{R}^2.
\end{equation}
In addition, the scattered field and its Laplacian satisfy the Sommerfeld radiation conditions
\begin{equation}\notag
\begin{aligned}
\lim_{r\to\infty}\sqrt{r}\left(\partial_r u^s-iku^s\right)=0, \qquad
\lim_{r\to\infty}\sqrt{r}\left(\partial_r\Delta u^s-ik\Delta u^s\right)=0,
\end{aligned}
\end{equation}
where $r=|x|$ and the limits hold uniformly for all directions $\hat{x}=x/|x|\in\mathbb{S}^1$.

Let $G(x,y)$ denote the outgoing fundamental solution of $\Delta^2-k^4$, given by
\begin{equation}\notag
G(x,y)=\frac{1}{2k^2}
\bigl(\Phi_k(x,y)-\Phi_{ik}(x,y)\bigr),\qquad x\neq y,
\end{equation}
where
$$\Phi_\kappa(x,y)
=\frac{i}{4}H_0^{(1)}(\kappa|x-y|) ,\qquad x\neq y,$$
and $H_0^{(1)}$ is the Hankel function of the first kind of order zero. 
It is well known that the scattered field admits the volume potential representation
\begin{equation}\label{eq:ls_usc}
u^s(x,d)=k^4\int_D G(x,y)q(y)u(y,d)\,dy,\qquad x\in\mathbb{R}^2.
\end{equation}
Consequently, the total field satisfies the Lippmann–Schwinger equation
\begin{equation}\label{eq:lippmann_schwinger}
u(x,d)=u^i(x,d)+k^4\int_D G(x,y)q(y)u(y,d)\,dy,\qquad x\in\mathbb{R}^2.
\end{equation}
We assume throughout that the direct scattering problem admits a unique radiating solution for the contrasts considered; see~\cite{CejaAyalaHarrisSanchezVizuet2025} for its well-posedness.

We now formulate the inverse scattering problem. Let $B_R=\{x\in\mathbb{R}^2:|x|<R\}$ be an open ball of radius $R>0$ such that $\overline D\subset B_R$, and let the measurements be collected on the boundary $\Gamma_R=\partial B_R$, with outward unit normal $\nu$. Measuring on a circle of large radius allows us to exploit the asymptotic behavior of the scattered field as $R\to\infty$, on which the imaging functions of Section~\ref{section3} are built.
We consider the following inverse problems.

\vspace{0.3cm}
\noindent\textbf{Phased inverse problem.}
Given the complex-valued scattered waves $u^s(\cdot,d_j)$ on $\Gamma_R$ associated with $d_j$, $j=1,\ldots,N$, determine the spatially varying contrast function $q$ in $D$.

\vspace{0.3cm}

\noindent\textbf{Phaseless inverse problem.}
Given the modulus $|u(\cdot,d_j)|$ of the total waves on $\Gamma_R$ associated with $d_j$, $j=1,\ldots,N$, determine the spatially varying contrast function $q$ in $D$.

\vspace{0.3cm}

The phaseless data considered here is the modulus of the total 
field on $\Gamma_R$, which is what an intensity detector records. 
The modulus of the far field pattern is not measured directly, 
since separating the scattered field from the incident field 
requires either the phase or additional assumptions on the 
measurement setup. The total field intensity also retains the 
interference between the two fields, which carries the position of 
the scatterer, whereas the far field modulus is invariant under 
translation of the scatterer and cannot determine its position.

\section{Imaging function}
\label{section3}

We introduce an imaging function for phased and phaseless 
measurements on $\Gamma_R$. It provides an estimate of the 
support of the contrast $q$, allowing us to reduce the 
computational domain. More importantly, it yields an approximate 
integral equation that serves as the data equation for the 
quantitative reconstruction algorithm in Section~\ref{section4}.

Since $\tfrac{i}{8k^2}H_0^{(1)}(ik|x-y|)$ is real-valued, we have
\[
\operatorname{Im}G(x,y)=\frac{1}{8k^2}J_0(k|x-y|),
\]
which is smooth and solves the homogeneous Helmholtz equation in $\mathbb R^2$. Following \cite{Chen2015PhaselessIB}, we set 
\begin{equation}\notag
\tilde{u}(x,d)=
\begin{cases}
u^s(x,d), & \text{for phased data},\\[6pt]
\displaystyle\frac{|u(x,d)|^2-|u^i(x,d)|^2}{\overline{u^i(x,d)}}, & \text{for phaseless data}.
\end{cases}
\end{equation}
Motivated by the imaging function developed in 
\cite{LeNguyenNguyenTruong2023} for Helmholtz inverse scattering 
with Cauchy data, we introduce the following imaging function 
for both phased and phaseless biharmonic scattering data. 
For $z$ in a bounded sampling region $\Omega_s\supset D$, we define
\begin{equation}\label{imaging_funct}
\mathcal I(z,d)=\int_{\Gamma_R}\Psi(x,z)\,\tilde u(x,d)\,ds(x),
\qquad
\Psi(x,z)=\partial_{\nu(x)}\operatorname{Im}G(x,z)
-ik\operatorname{Im}G(x,z).
\end{equation}
Throughout this section, $C>0$ denotes a generic constant that may depend on $k$, $D$, $\|qu(\cdot,d)\|_{L^1(D)}$ and $\Omega_s$, but not on $R$, $\hat x$ or $z$.

\begin{lemma}\label{lem:scattered_field_decay}
 For $x=r\hat x$, $\hat x\in\mathbb S^1$, we have
\[
u^s(r\hat x,d)=\frac{e^{i\pi/4}}{\sqrt{8\pi k}}\frac{e^{ikr}}{\sqrt r}\left[u^\infty(\hat x,d)+\mathcal O(r^{-1})\right]+\mathcal O(r^{-1/2}e^{-kr}),
\]
where
\begin{equation}\label{eq:far-field}
    u^\infty(\hat x,d)=\frac{k^2}{2}\int_D e^{-ik\hat x\cdot y}q(y)u(y,d)\,dy,
\end{equation}
as $r\to\infty$, uniformly in $\hat x$. Moreover, for sufficiently large $r$,
\[
\sup_{\hat x\in\mathbb S^1}|(\partial_r-ik)u^s(r\hat x,d)|\le Cr^{-3/2}.
\]
\end{lemma}

\begin{proof}
By the decomposition of $G$ and the volume representation \eqref{eq:ls_usc}, $u^s=u^s_k-u^s_{ik}$, where
\[
u^s_\kappa(x)=\frac{k^2}{2}\int_D\Phi_\kappa(x,y)\,q(y)u(y,d)\,dy,\qquad \kappa\in\{k,ik\}.
\]
The function $u^s_k$ is a radiating solution of $\Delta v+k^2v=0$ in $\mathbb R^2\setminus\overline D$. By the well-known asymptotic behavior of radiating solutions in two dimensions (see \cite{ColtonKress2013}), uniformly in $\hat x$,
\[
u^s_k(r\hat x)=\frac{e^{i\pi/4}}{\sqrt{8\pi k}}\frac{e^{ikr}}{\sqrt r}\left[u^\infty(\hat x,d)+\mathcal O(r^{-1})\right],
\qquad
(\partial_r-ik)u^s_k(r\hat x)=\mathcal O(r^{-3/2}),
\]
where $u^\infty$ is given by \eqref{eq:far-field}.
For $u^s_{ik}$, we use $H_0^{(1)}(it)=\tfrac{2}{i\pi}K_0(t)$, where the modified Bessel functions satisfy $K_n(t)=\mathcal O(t^{-1/2}e^{-t})$ as $t\to\infty$. Since $D$ is bounded, this gives
\[
|u^s_{ik}(r\hat x)|+|\partial_r u^s_{ik}(r\hat x)|\le Cr^{-1/2}e^{-kr},
\]
for sufficiently large $r$, uniformly in $\hat x$. Combining the two parts yields both statements.
\end{proof}

By the asymptotics of $J_0$ and $J_1$, we likewise have, uniformly for $z\in\Omega_s$ and $\hat x\in\mathbb S^1$,
\begin{equation}\label{eq:psi_asym}
\Psi(R\hat x,z)=-\frac{i\,e^{i\pi/4}}{8k}\sqrt{\frac{2}{\pi kR}}\;e^{-ikR}\,e^{ik\hat x\cdot z}+\mathcal O(R^{-3/2}).
\end{equation}
For phaseless data, expanding $\tilde u$ gives
\begin{equation}\label{eq:utilde_expansion}
\tilde u=\frac{|u|^2-|u^i|^2}{\overline{u^i}}
=u^s+\frac{|u^s|^2}{\overline{u^i}}+\frac{u^i}{\overline{u^i}}\,\overline{u^s}
=u^s+e^{ikx\cdot d}\,|u^s|^2+e^{2ikx\cdot d}\,\overline{u^s}.
\end{equation}
Hence the phaseless imaging function contains, besides the phased part, two interference terms, with the integrands $\Psi\,e^{ikx\cdot d}|u^s|^2$ and $\Psi\,e^{2ikx\cdot d}\,\overline{u^s}$. In direct imaging methods, these terms are treated as errors and bounded by $\mathcal O(R^{-1/2})$ (similarly to \cite{Chen2015PhaselessIB,NingHanZou2024,ZhuGe2025}). This is harmless for locating the scatterers, but it would make the phaseless data equation of Section~\ref{section4} less accurate than the phased one. 

The term with $|u^s|^2$ is not the obstacle: it is quadratic in the scattered field and contributes only $\mathcal O(R^{-1})$, the same as the remainder for phased data, so we leave it in the remainder. The slow rate $R^{-1/2}$ comes entirely from the term with $\overline{u^s}$, whose oscillatory integrand is stationary only at the two directions $\hat x=\pm d$ (see \cite{NingHanZou2024}). Instead of bounding this term, Lemma~\ref{lem:oscillatory_integrals} computes it. Its leading part depends on the contrast source only through its forward and backward far fields, so it is an explicit, real-linear function of the unknown. It can therefore be moved from the error into the model, and the phaseless data equation becomes as accurate as the phased one, of order $R^{-1}$.  
Let
\[
m^\pm(d)=\int_D e^{\mp ikd\cdot y}\,q(y)u(y,d)\,dy,
\]
so that $u^\infty(\pm d,d)=\frac{k^2}{2}m^\pm(d)$ are the forward and backward far fields, and define
\begin{equation}\label{eq:EF_terms}
\mathcal V(z,d)=\tau_+\,\overline{m^+(d)}\,e^{ikd\cdot z}+\tau_-\,\overline{m^-(d)}\,e^{-ikd\cdot z}
\end{equation}
with the constants
\begin{equation}\label{eq:EF_constants}
\tau_+=\frac{e^{-3i\pi/4}}{32\sqrt{\pi kR}},\qquad
\tau_-=\frac{e^{-i\pi/4}e^{-4ikR}}{32\sqrt{\pi kR}}.
\end{equation}

\begin{lemma}\label{lem:oscillatory_integrals}
As $R\to\infty$, uniformly for $z\in\Omega_s$, we have
\begin{equation}\label{eq:osc_E}
\int_{\Gamma_R}\Psi(x,z)\,e^{2ikx\cdot d}\,\overline{u^s(x,d)}\,ds(x)=\mathcal V(z,d)+\mathcal O(R^{-1}).
\end{equation}
\end{lemma}

\begin{proof}
We first show that, uniformly for $d\in\mathbb S^1$ and $w\in\mathbb R^2$, $w$ bounded, as $\lambda\to\infty$,
\begin{equation}\label{eq:stationary_phase}
\int_0^{2\pi}e^{i\lambda(\hat x(\theta)\cdot d-1)}\,e^{ik\hat x(\theta)\cdot w}\,d\theta
=\sqrt{\frac{2\pi}{\lambda}}\Bigl[e^{-i\pi/4}\,e^{ikd\cdot w}+e^{i\pi/4}e^{-2i\lambda}\,e^{-ikd\cdot w}\Bigr]+\mathcal O(\lambda^{-3/2}).
\end{equation}
Set $V=\lambda d+kw$. By rotational invariance and the integral representation of $J_0$,
\[
J_0(\rho)=\frac{1}{2\pi}\int_0^{2\pi}e^{i\rho\cos\theta}\,d\theta,
\]
we have
\[
\int_0^{2\pi}e^{i\lambda(\hat x(\theta)\cdot d-1)}\,e^{ik\hat x(\theta)\cdot w}\,d\theta
=e^{-i\lambda}\int_0^{2\pi}e^{i\hat x(\theta)\cdot V}\,d\theta
=2\pi\,e^{-i\lambda}J_0(|V|).
\]
Since $|V|^2=\lambda^2+2\lambda k\,d\cdot w+k^2|w|^2$, we have $|V|=\lambda+k\,d\cdot w+\mathcal O(\lambda^{-1})$. Inserting this into the large-argument expansion of $J_0$ gives
\[
2\pi J_0(|V|)=\sqrt{\frac{2\pi}{|V|}}\Bigl[e^{-i\pi/4}e^{i|V|}+e^{i\pi/4}e^{-i|V|}\Bigr]+\mathcal O(|V|^{-3/2}),
\]
which implies \eqref{eq:stationary_phase}.
Next, we parametrize $\Gamma_R$ by $x=R\hat x(\theta)$, $ds=R\,d\theta$. By Lemma~\ref{lem:scattered_field_decay} and \eqref{eq:psi_asym}, we have
\[
R\,\Psi\,e^{2ikx\cdot d}\,\overline{u^s}=e^{2ikR(\hat x\cdot d-1)}\bigl[f_1(\hat x)+\mathcal O(R^{-1})\bigr],
\qquad
f_1(\hat x)=-\frac{i}{16\pi k^2}\,e^{ik\hat x\cdot z}\,\overline{u^\infty(\hat x,d)},
\]
uniformly in $\hat x$ and $z$. By the definition of $u^\infty$,
\[
f_1(\hat x)=-\frac{i}{32\pi}\int_D e^{ik\hat x\cdot(z+y)}\,\overline{q(y)u(y,d)}\,dy.
\]
Hence, by Fubini's theorem and \eqref{eq:stationary_phase} with $\lambda=2kR$ and $w=z+y$,
\[
\begin{aligned}
\int_{\Gamma_R}\Psi\,e^{2ikx\cdot d}\,\overline{u^s}\,ds
&=-\frac{i}{32\pi}\int_D\overline{q(y)u(y,d)}\int_0^{2\pi}e^{2ikR(\hat x\cdot d-1)}\,e^{ik\hat x\cdot(z+y)}\,d\theta\,dy+\mathcal O(R^{-1})\\
&=-\frac{i}{32\sqrt{\pi kR}}\Bigl[e^{-i\pi/4}\,e^{ikd\cdot z}\,\overline{m^+(d)}+e^{i\pi/4}e^{-4ikR}\,e^{-ikd\cdot z}\,\overline{m^-(d)}\Bigr]+\mathcal O(R^{-1})\\
&=\mathcal V(z,d)+\mathcal O(R^{-1}),
\end{aligned}
\]
where we used $\int_De^{\pm ikd\cdot y}\,\overline{q(y)u(y,d)}\,dy=\overline{m^\pm(d)}$.
\end{proof}

\begin{theorem}
\label{thm:imaging_identity}
 As $R\to\infty$, uniformly for $z\in\Omega_s$, we have
\begin{equation}\label{eq:phaseless_expansion}
\mathcal I(z,d)=\frac{1}{16}\int_D J_0(k|z-y|)\,q(y)u(y,d)\,dy+\mathcal V(z,d)+\mathcal O(R^{-1}),
\end{equation}
with $\mathcal V$ given by \eqref{eq:EF_terms} for phaseless data and $\mathcal V=0$ for phased data.
\end{theorem}

\begin{proof}
\noindent\textbf{Phased data.}
In this case $\tilde u=u^s$. Adding and subtracting $\operatorname{Im}G\,\partial_\nu u^s$ yields
\[
\mathcal I(z,d)=\int_{\Gamma_R}\left[u^s\,\partial_\nu\operatorname{Im}G-\operatorname{Im}G\,\partial_\nu u^s\right]ds
+\int_{\Gamma_R}\operatorname{Im}G\,(\partial_\nu-ik)u^s\,ds.
\]
On $\Gamma_R$ we have $\partial_\nu=\partial_r$, so Lemma~\ref{lem:scattered_field_decay} gives $(\partial_\nu-ik)u^s=\mathcal O(R^{-3/2})$. Together with $\operatorname{Im}G=\mathcal O(R^{-1/2})$ and $|\Gamma_R|=2\pi R$, the second integral is $\mathcal O(R^{-1})$.
For the first integral, we insert the volume representation \eqref{eq:ls_usc} of $u^s$. For a kernel $\Phi_{\kappa}(x,y), \, \kappa\in\{k,ik\}$ and $y\in D$, set
\[
\mathcal B_R[\Phi_\kappa](y)=\int_{\Gamma_R}\bigl[\Phi_\kappa(x,y)\,\partial_\nu\operatorname{Im}G(x,z)-\operatorname{Im}G(x,z)\,\partial_\nu\Phi_\kappa(x,y)\bigr]\,ds(x).
\]
By Fubini's theorem,
\[
\int_{\Gamma_R}\left[u^s\,\partial_\nu\operatorname{Im}G-\operatorname{Im}G\,\partial_\nu u^s\right]ds
=\frac{k^2}{2}\int_D q(y)u(y,d)\bigl(\mathcal B_R[\Phi_k](y)-\mathcal B_R[\Phi_{ik}](y)\bigr)\,dy.
\]
For $x\in\Gamma_R$ and $y\in D$, we have
\[
|\Phi_{ik}(x,y)|+|\partial_\nu\Phi_{ik}(x,y)|\le CR^{-1/2}e^{-kR},
\qquad
|\operatorname{Im}G(x,z)|+|\partial_\nu\operatorname{Im}G(x,z)|\le CR^{-1/2}.
\]
Since $|\Gamma_R|=2\pi R$, this gives $|\mathcal B_R[\Phi_{ik}](y)|\le Ce^{-kR}$.
On the other hand, $\operatorname{Im}G(\cdot,z)$ is a smooth solution of the homogeneous Helmholtz equation in the disk bounded by $\Gamma_R$, Green's representation formula (see \cite{ColtonKress2013}) gives
\[
\mathcal B_R[\Phi_k](y)=\operatorname{Im}G(y,z),\qquad y\in D.
\]
Therefore,
\[
\mathcal I(z,d)=\frac{k^2}{2}\int_D\operatorname{Im}G(y,z)\,q(y)u(y,d)\,dy+\mathcal O(R^{-1})
=\frac{1}{16}\int_D J_0(k|z-y|)\,q(y)u(y,d)\,dy+\mathcal O(R^{-1}).
\]
\textbf{Phaseless data.}
By \eqref{eq:utilde_expansion},
\[
\mathcal I(z,d)=\int_{\Gamma_R}\Psi\,u^s\,ds
+\int_{\Gamma_R}\Psi\,e^{ikx\cdot d}|u^s|^2\,ds
+\int_{\Gamma_R}\Psi\,e^{2ikx\cdot d}\,\overline{u^s}\,ds.
\]
The first integral was estimated in the phased case, and the third integral equals $\mathcal V(z,d)+\mathcal O(R^{-1})$ by Lemma~\ref{lem:oscillatory_integrals}. The second integral is $\mathcal O(R^{-1})$ by an argument similar to the proof of Lemma~\ref{lem:oscillatory_integrals}, applying \eqref{eq:stationary_phase} with $\lambda=kR$ to $|u^s|^2=\frac{1}{8\pi kR}|u^\infty(\hat x,d)|^2+\mathcal O(R^{-2})$. This proves \eqref{eq:phaseless_expansion}.
\end{proof}



For incident directions $d_1,\dots,d_N$, we define the indicator $\mathbf I(z)=\sum_{j=1}^N|\mathcal I(z,d_j)|$. For phased data, Theorem~\ref{thm:imaging_identity} shows that each $\mathcal I(z,d_j)$ is, up to an error of order $R^{-1}$, a superposition of the kernel $J_0(k|z-y|)$, weighted by the contrast source $q(y)u(y,d_j)$. This kernel peaks at $z=y$ and decays away from it. Hence $\mathbf I(z)$ is expected to be large inside the support of $q$ and small elsewhere.

\begin{figure}[H]
\centering
   \begin{subfigure}{0.32\textwidth}
        \centering
        \includegraphics[width=\linewidth]{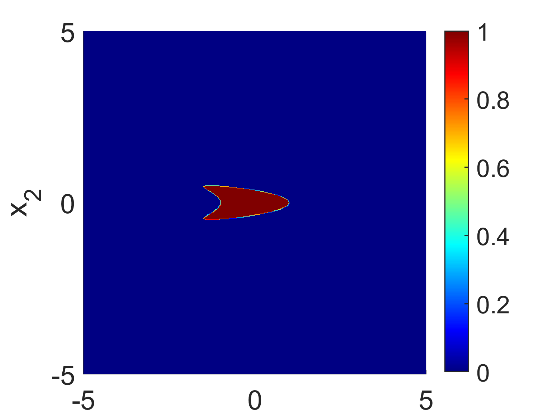}
        \caption{True $q$}
   \end{subfigure}
   \begin{subfigure}{0.32\textwidth}
        \centering
        \includegraphics[width=\linewidth]{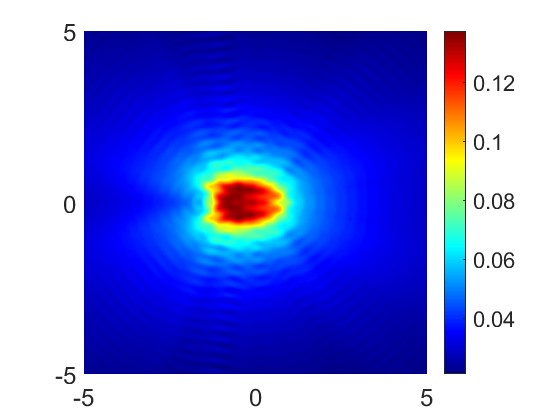}
        \caption{$\mathbf I(z)$, phased data}
   \end{subfigure}
    \begin{subfigure}{0.32\textwidth}
        \centering
        \includegraphics[width=\linewidth]{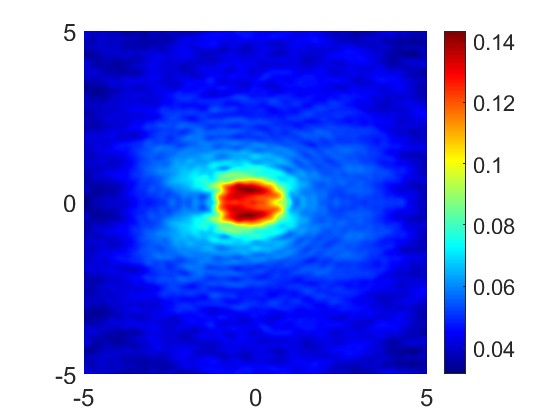}
        \caption{$\mathbf I(z)$, phaseless data }
   \end{subfigure}

   \begin{subfigure}{0.32\textwidth}
        \centering
        \includegraphics[width=\linewidth]{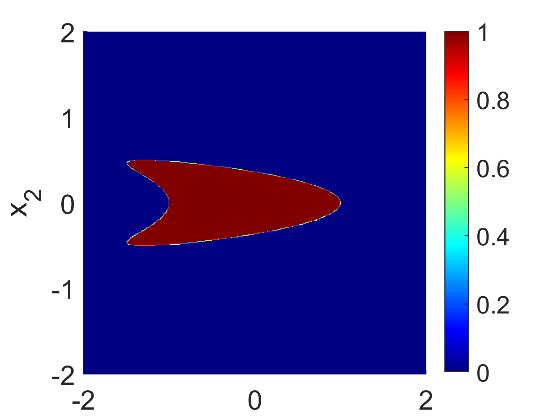}
        \caption{True $q$}
   \end{subfigure}
   \begin{subfigure}{0.32\textwidth}
        \centering
        \includegraphics[width=\linewidth]{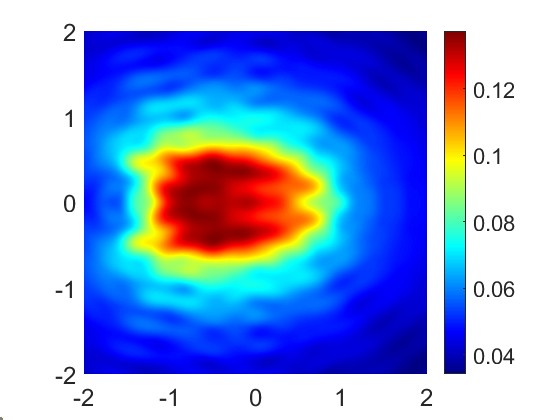}
        \caption{$\mathbf I(z)$, phased data}
   \end{subfigure}
    \begin{subfigure}{0.32\textwidth}
        \centering
        \includegraphics[width=\linewidth]{figures_secondtrial/imaging_funct/phased_near.jpg}
        \caption{$\mathbf I(z)$, phaseless data}
   \end{subfigure}
   \caption{Indicator $\mathbf I(z)$ from phased and phaseless data on $\Gamma_{100}$ ($N_{\rm mea}=256$, $k=10$, $32$ incident directions). (a)--(c) True contrast and $\mathbf I(z)$ on the sampling region $(-5,5)^2$; (d)--(f) the same on the reduced domain $(-2,2)^2$ selected from (b) and (c).}\label{fig:domain_reduction}
\end{figure}

For phaseless data, the same holds. By Theorem~\ref{thm:imaging_identity}, the phaseless imaging function differs from the phased one only by $\mathcal V$, up to an error of order $R^{-1}$. Since $|m^\pm(d)|\le\|qu(\cdot,d)\|_{L^1(D)}$, the definitions \eqref{eq:EF_terms} and \eqref{eq:EF_constants} give, uniformly in $z$,
\[
|\mathcal V(z,d)|\le\frac{\|qu(\cdot,d)\|_{L^1(D)}}{16\sqrt{\pi kR}}.
\]
This term therefore decays as $R\to\infty$. Moreover, it is a combination of the plane waves $e^{\pm ikd\cdot z}$, whose modulus is constant. It does not peak at the scatterers and only adds a small background, uniform in $z$. Hence the phaseless indicator localizes the scatterers in the same way as the phased one. This is illustrated in Figure~\ref{fig:domain_reduction}.

This localization can be used to reduce the computational domain. We compute $\mathbf I(z)$ on a large region $(-5,5)^2$, which is inexpensive, and select a smaller domain $(-2,2)^2$ containing $q$. The reconstruction of Section~\ref{section4} is then carried out on this smaller computational domain. Since the number of unknowns is proportional to the area of the domain, this considerably lowers the cost, while the accuracy is preserved.

\section{Imaging-based quantitative reconstruction approach}\label{section4}

In this section we turn the approximate imaging equation~\eqref{eq:phaseless_expansion} into a reconstruction method. We take it 
as the data equation and the Lippmann--Schwinger equation as the 
state equation, and minimize a normalized cost functional of the 
two residuals by alternately updating the contrast sources and the 
contrast, as in contrast source inversion (see \cite{VanDenBergKleinman1997}). Since the imaging 
function also supplies the computational domain and the initial 
guess, the measurements enter the iteration only through quantities 
computed once in advance.

By Theorem~\ref{thm:imaging_identity}, the imaging functions obtained from phased 
and phaseless measurements are, up to an error of order $R^{-1}$, explicit 
functions of the contrast sources: the leading term is the same for both 
types of data, and for phaseless data the correction term $\mathcal V$ is 
added. 

\subsection{Imaging-based model equations}

Let $d_1,\dots,d_N\in\mathbb S^1$ be the incident directions, $u_j^i(x)=e^{ikx\cdot d_j}$, $u_j=u_j^i+u_j^s$, and let $\omega_j=qu_j$ be the contrast sources in $D$. With the volume potential operator $\mathcal B:L^2(D)\to L^2(D)$,
\[
(\mathcal B\omega)(x)=k^4\int_D G(x,y)\,\omega(y)\,dy,\qquad x\in D,
\]
the Lippmann--Schwinger equation \eqref{eq:lippmann_schwinger} gives $u_j=u_j^i+\mathcal B\omega_j$, and hence the state equations
\begin{equation}\label{eq:csi_state_equation}
\omega_j=q\,(u_j^i+\mathcal B\omega_j)\qquad\text{in } D,\qquad j=1,\dots,N.
\end{equation}
Let $\mathcal I_j=\mathcal I(\cdot,d_j)$ be the imaging function computed from the measurements for the direction $d_j$, and define the imaging operator $\mathcal A:L^2(D)\to L^2(\Omega_s)$,
\[
(\mathcal A\omega)(z)=\frac{1}{16}\int_D J_0(k|z-y|)\,\omega(y)\,dy,\qquad z\in\Omega_s.
\]
With $e_j(y)=e^{ikd_j\cdot y}$ and the moments $m_j^\pm(\omega)=\int_D e^{\mp ikd_j\cdot y}\,\omega(y)\,dy$, we define
\[
\mathcal V_j\omega=\tau_+\,\overline{m_j^+(\omega)}\,e_j+\tau_-\,\overline{m_j^-(\omega)}\,\overline{e_j}\qquad\text{on }\Omega_s,
\]
with the constants \eqref{eq:EF_constants}, so that $\mathcal V_j\omega_j=\mathcal V(\cdot,d_j)$. For phased data, we set $\mathcal V_j=0$. With the imaging operator
\[
\mathcal T_j\omega=\mathcal A\omega+\mathcal V_j\omega,
\]
Theorem~\ref{thm:imaging_identity} then gives, for both types of data,
\begin{equation}\label{eq:csi_imaging_equation}
\mathcal T_j\omega_j\approx\mathcal I_j,\qquad j=1,\dots,N,
\end{equation}
with an error of order $R^{-1}$.

We seek $q$ and $\boldsymbol\omega=(\omega_1,\dots,\omega_N)$ that approximately satisfy \eqref{eq:csi_state_equation} and \eqref{eq:csi_imaging_equation} by minimizing the normalized cost functional
\begin{equation}\label{eq:csi_cost_function}
\mathcal J(q,\boldsymbol\omega)
=\frac{\sum_{j=1}^N\|\mathcal I_j-\mathcal T_j\omega_j\|_{L^2(\Omega_s)}^2}{\sum_{j=1}^N\|\mathcal I_j\|_{L^2(\Omega_s)}^2}
+\frac{\sum_{j=1}^N\|q(u_j^i+\mathcal B\omega_j)-\omega_j\|_{L^2(D)}^2}{\sum_{j=1}^N\|qu_j^i\|_{L^2(D)}^2}.
\end{equation}
The first term incorporates the measured data, and the second enforces the scattering model through $\mathcal B$; the denominators balance the two contributions.

\subsection{Iterative reconstruction algorithm}
\label{algorithm}

We minimize \eqref{eq:csi_cost_function} by alternately updating the contrast sources and the contrast. Throughout, $\langle\cdot,\cdot\rangle$ denotes the $L^2$ inner product on the respective domain. For phaseless data, $\mathcal V_j$ is antilinear, so $\mathcal T_j$ is only real-linear. We denote by $\mathcal T_j^*$ its adjoint with respect to the real inner product $\operatorname{Re}\langle\cdot,\cdot\rangle$, defined by
\[
\operatorname{Re}\langle\mathcal T_jv,w\rangle=\operatorname{Re}\langle v,\mathcal T_j^*w\rangle,\qquad\text{for all } v\in L^2(D),\ w\in L^2(\Omega_s).
\]
It is given by
\[
\mathcal T_j^*w=\mathcal A^*w+\tau_+\langle e_j,w\rangle\,e_j+\tau_-\langle\overline{e_j},w\rangle\,\overline{e_j}\qquad\text{in } D.
\]
For phased data, $\mathcal T_j^*=\mathcal A^*$.

\paragraph{Initialization.} The initial contrast sources are obtained by backpropagating the imaging functions,
\[
\omega_j^{(0)}=\gamma_j\,\mathcal T_j^*\mathcal I_j,
\qquad
\gamma_j=\frac{\|\mathcal T_j^*\mathcal I_j\|_{L^2(D)}^2}{\|\mathcal T_j\mathcal T_j^*\mathcal I_j\|_{L^2(\Omega_s)}^2},
\]
where $\gamma_j$ minimizes
\[
\gamma\mapsto\bigl\|\mathcal I_j-\gamma\,\mathcal T_j\mathcal T_j^*\mathcal I_j\bigr\|_{L^2(\Omega_s)},\qquad\gamma\in\mathbb R.
\]
With $u_j^{(0)}=u_j^i+\mathcal B\omega_j^{(0)}$, the initial contrast is given by the pointwise least-squares formula
\begin{equation}\label{eq:csi_contrast_update}
q^{(0)}=\frac{\sum_{j=1}^N\omega_j^{(0)}\,\overline{u_j^{(0)}}}{\sum_{j=1}^N|u_j^{(0)}|^2}.
\end{equation}

\paragraph{Contrast-source update.} Given $q^{(n)}$ and $\omega_j^{(n)}$, let $u_j^{(n)}=u_j^i+\mathcal B\omega_j^{(n)}$ and define the residuals and normalization weights
\[
\rho_j^{(n)}=\mathcal I_j-\mathcal T_j\omega_j^{(n)},
\qquad
s_j^{(n)}=q^{(n)}u_j^{(n)}-\omega_j^{(n)},
\]
\[
\eta_{\rm d}=\Bigl(\sum_{j=1}^N\|\mathcal I_j\|^2_{L^2(\Omega_s)}\Bigr)^{-1},
\qquad
\eta_{\rm s}^{(n)}=\Bigl(\sum_{j=1}^N\|q^{(n)}u_j^i\|^2_{L^2(D)}\Bigr)^{-1}.
\]
For fixed $q^{(n)}$, the state residual is $s_j^{(n)}=q^{(n)}u_j^i-\mathcal C_n\omega_j^{(n)}$ with $\mathcal C_n=I-q^{(n)}\mathcal B$. With the weights fixed, the negative gradient of $\mathcal J$ with respect to $\omega_j$ is, up to a factor of two,
\[
g_j^{(n)}=\eta_{\rm d}\,\mathcal T_j^*\rho_j^{(n)}+\eta_{\rm s}^{(n)}\,\mathcal C_n^*s_j^{(n)}
=\eta_{\rm d}\,\mathcal T_j^*\rho_j^{(n)}+\eta_{\rm s}^{(n)}\bigl[s_j^{(n)}-\mathcal B^*\bigl(\overline{q^{(n)}}\,s_j^{(n)}\bigr)\bigr].
\]
The search directions are $v_j^{(n)}=g_j^{(n)}+\beta_{n,j}v_j^{(n-1)}$, with $v_j^{(0)}=g_j^{(0)}$ and the Polak--Ribi\`ere coefficients
\[
\beta_{n,j}=\max\left\{0,\ \frac{\operatorname{Re}\langle g_j^{(n)},\,g_j^{(n)}-g_j^{(n-1)}\rangle}{\|g_j^{(n-1)}\|^2}\right\},
\qquad n\ge1,\quad j=1,\dots,N.
\]
For fixed $q^{(n)}$ and fixed weights, $\mathcal J$ is a sum of independent terms over $j$, so a separate step size $\alpha_{n,j}$ is chosen for each direction. Dropping the indices $j$ and $n$, let $P=\mathcal Tv$, $Q=\mathcal T(iv)$ and $c=\mathcal C_nv$. Along $\omega+\alpha v$ with $\alpha=\alpha_1+i\alpha_2$, the state residual is $s-\alpha c$ and, since $\mathcal T$ is real-linear, the data residual is $\rho-\alpha_1P-\alpha_2Q$. Minimizing $\mathcal J$ with these residuals gives the $2\times2$ system
\[
\begin{pmatrix}
\eta_{\rm d}\|P\|^2+\eta_{\rm s}\|c\|^2 & \eta_{\rm d}\operatorname{Re}\langle P,Q\rangle\\
\eta_{\rm d}\operatorname{Re}\langle P,Q\rangle & \eta_{\rm d}\|Q\|^2+\eta_{\rm s}\|c\|^2
\end{pmatrix}
\begin{pmatrix}\alpha_1\\ \alpha_2\end{pmatrix}
=
\begin{pmatrix}
\operatorname{Re}\bigl(\eta_{\rm d}\langle\rho,P\rangle+\eta_{\rm s}\langle s,c\rangle\bigr)\\
\operatorname{Re}\bigl(\eta_{\rm d}\langle\rho,Q\rangle+\eta_{\rm s}\langle s,ic\rangle\bigr)
\end{pmatrix}.
\]
The contrast sources are updated by $\omega_j^{(n+1)}=\omega_j^{(n)}+\alpha_{n,j}v_j^{(n)}$, and the residual is updated by $\rho_j^{(n+1)}=\rho_j^{(n)}-\operatorname{Re}(\alpha_{n,j})P-\operatorname{Im}(\alpha_{n,j})Q$. Since $\mathcal V_j$ depends on $v$ only through the moments $m_j^\pm(v)$, it adds only a few inner products per direction to the cost of an iteration.

\paragraph{Contrast update.} With $u_j^{(n+1)}=u_j^i+\mathcal B\omega_j^{(n+1)}$, the contrast $q^{(n+1)}$ is obtained from \eqref{eq:csi_contrast_update} with $\omega_j^{(n+1)}$ and $u_j^{(n+1)}$ in place of $\omega_j^{(0)}$ and $u_j^{(0)}$, which minimizes $\sum_j\|qu_j^{(n+1)}-\omega_j^{(n+1)}\|_{L^2(D)}^2$ pointwise.

In the implementation, $\beta_{n,j}$ and $\alpha_{n,j}$ are set to zero if the corresponding denominator or determinant vanishes, and a small positive constant is added to the denominator of \eqref{eq:csi_contrast_update}.

\begin{remark}[Comparison with the CSI and PD-CSI]
The CSI \cite{VanDenBergKleinman1997} uses the same state term. Its data term is the misfit of the exact data equation $u_j^s=\mathcal S\omega_j$ on $\Gamma_R$, where $(\mathcal S\omega)(x)=k^4\int_DG(x,y)\omega(y)\,dy$. The operator $\mathcal S$ has the same kernel as $\mathcal B$, but it is evaluated on the measurement curve $\Gamma_R$ instead of in $D$. The phaseless CSI (PD-CSI) of \cite{LiZhengLi2009} fits the intensities through $|u_j^i+\mathcal S\omega_j|^2=|u_j|^2$.
The CSI and PD-CSI apply $\mathcal S$ and $\mathcal S^*$ in every iteration. Each application couples all $N_{\rm mea}$ measurement points with all grid points in $D$, so the cost per iteration grows linearly with $N_{\rm mea}$. In the proposed method, the measurements enter only through the imaging functions $\mathcal I_j$, which are computed once before the iteration. The operator $\mathcal T_j$ acts on the reconstruction grid only, and so the cost per iteration does not depend on $N_{\rm mea}$.

The initialization also differs. The CSI starts from the 
backpropagated data $\gamma_j\mathcal S^*u^s_j$. PD-CSI 
backpropagates $|u_j|e^{i\pi/4}-u^i_j$ with an assumed phase. The 
proposed method starts from $\gamma_j\mathcal T^*_j\mathcal I_j$. By 
Theorem~\ref{thm:imaging_identity}, $\mathcal I_j$ is related to $\omega_j$ 
through an explicit imaging equation with an approximation error of 
order $R^{-1}$. Hence the initial guess for phaseless data needs no 
assumed phase, and it is constructed in the same way for phased and 
phaseless data. This costs nothing extra, because the imaging 
functions have already been computed for the domain selection. 
Backpropagation is still a heuristic step in both methods, and the 
initial guess has little effect on the final reconstruction in our 
experiments. The imaging equation is real-linear, however, so the adjoint, a pseudo-inverse, and a step size obtained in closed form from a $2\times2$ linear system are all available for phaseless data. 
The quadratic intensity equation admits none of them.

\end{remark}
\section{Numerical results}\label{section5}
We present several numerical examples to evaluate the performance of the proposed imaging-based contrast source inversion (IB-CSI). In the following experiments, the wavenumber is $k=10$ and $32$ incident plane waves with equally spaced directions are used. The synthetic data are generated by solving the  Lippmann--Schwinger integral equation on a $100\times100$ grid of $(-3,3)^2$ using the spectral method studied in~\cite{Lechleiter2014}. The data are measured at $N_{\rm mea}$ equally spaced points on the circle $\Gamma_R$; the values of $R$ and $N_{\rm mea}$ are specified in each experiment. The reconstruction domain $D=(-2,2)^2$ is discretized by a uniform grid of $64\times64$ points, and the imaging function $\mathcal I(z)$ is sampled on the same grid.

For phased data, the noisy measurements are
\[
u^s_\delta=u^s+\delta\,\|u^s\|\,\frac{\eta_1}{\|\eta_1\|},
\]
where $\eta_1$ is a vector of independent standard complex Gaussian random variables. For phaseless data, real Gaussian noise is added to the measured amplitudes,
\[
|u|_\delta=\max\Big\{0,\ |u|+\delta\,\|u\|\,\frac{\eta_2}{\|\eta_2\|}\Big\},
\]
where $\eta_2$ is a vector of independent standard real Gaussian random variables. Here $\delta>0$ denotes the relative noise level. In both cases the noise is generated separately for each incident direction.  Note that the phaseless noise is scaled by the total-field amplitude $|u|\approx|u^i|=1$, whereas the information on the scatterer is carried by the much smaller difference $|u|-|u^i|$. Hence, at the same nominal noise level $\delta$, the phaseless data are considerably more contaminated than the phased data.

For each example, we perform $n_{\max}=1500$ iterations of the reconstruction algorithm described in Section~\ref{section4}. To assess the reconstruction accuracy, we compute the relative $L^2$ error at the $n$-th iteration,
\[
\mathcal E_n
=\frac{\|q^{(n)}-q\|_{L^2(D)}}
{\|q\|_{L^2(D)}},
\]
where $q$ denotes the true contrast and $q^{(n)}$ is the reconstructed contrast at iteration $n$. In our numerical experiments, we observe semi-convergence behavior, where the reconstruction error initially decreases but may increase as the iterations continue. We therefore report the following three quantities:
\[
\begin{aligned}
\text{Final error:}\quad &
\mathcal E_{\mathrm{final}}=\mathcal E_{n_{\max}},\\[4pt]
\text{Optimal error:}\quad &
\mathcal E_{\mathrm{opt}}=\min_{1\leq n\leq n_{\max}}\mathcal E_n,\\[4pt]
\text{Penalty:}\quad &
\mathcal P=\frac{\mathcal E_{\mathrm{final}}-\mathcal E_{\mathrm{opt}}}{\mathcal E_{\mathrm{opt}}}.
\end{aligned}
\]
The penalty measures the relative increase of the reconstruction error from the optimal iteration to the final iteration, and thereby quantifies the deterioration in accuracy due to semi-convergence. In the experiments on the measurement radius and the number of measurement points we report the final error, while in the noise experiments we compare the proposed method with the CSI \cite{VanDenBergKleinman1997} for phased data and with PD-CSI \cite{LiZhengLi2009} for phaseless data, with the same data, reconstruction grid and number of iterations, and report all three quantities. 
\subsection{Phased measurements}\label{sec:phased}

\subsubsection{Experiments on measurement radii and number of measurement points}\label{sec:ph_R}

\begin{figure}[H]
    \centering
    \begin{subfigure}[t]{0.32\textwidth}
        \includegraphics[width=\textwidth]{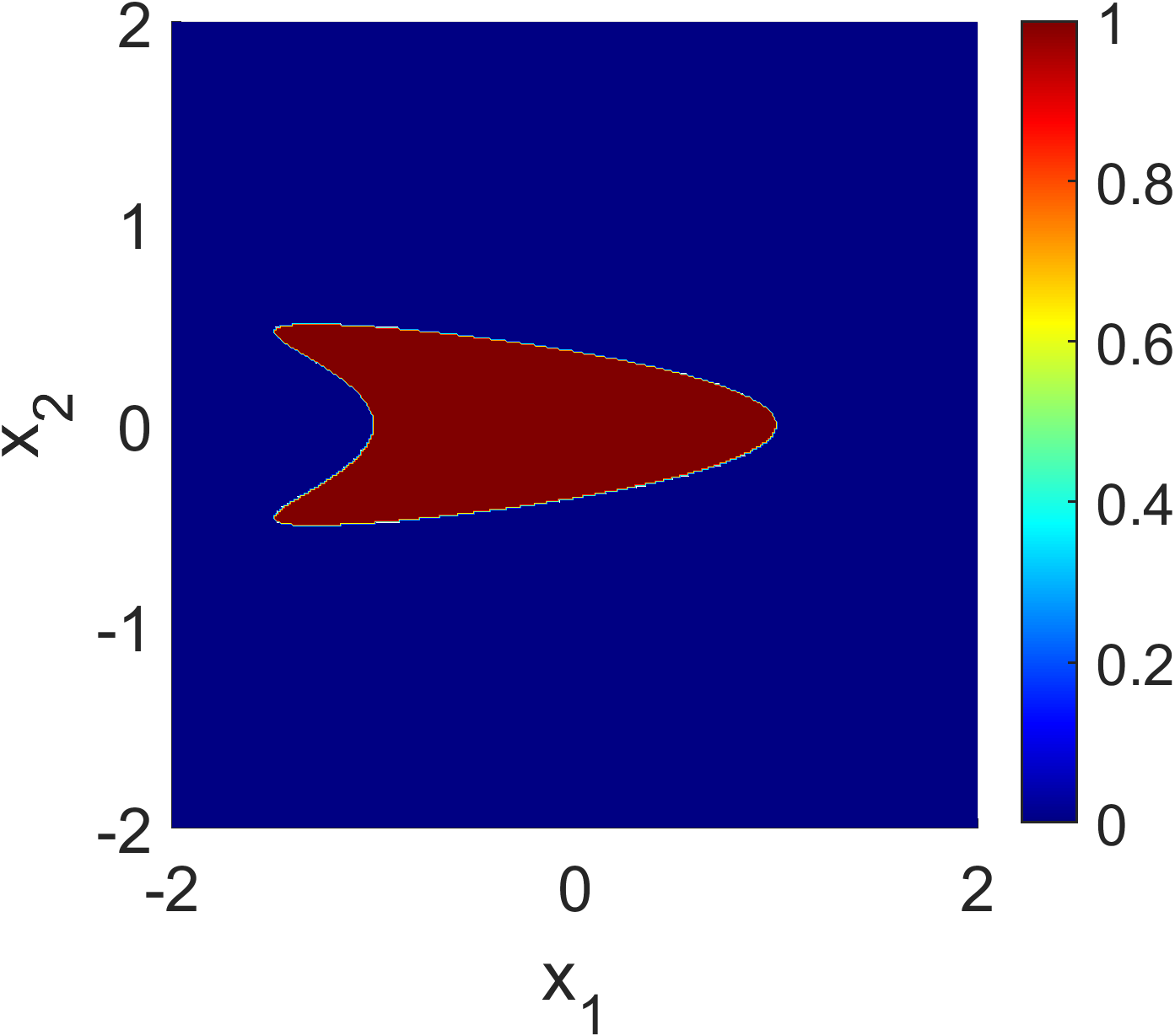}
        \caption{True $q$}
    \end{subfigure}
    \begin{subfigure}[t]{0.32\textwidth}
        \includegraphics[width=\textwidth]{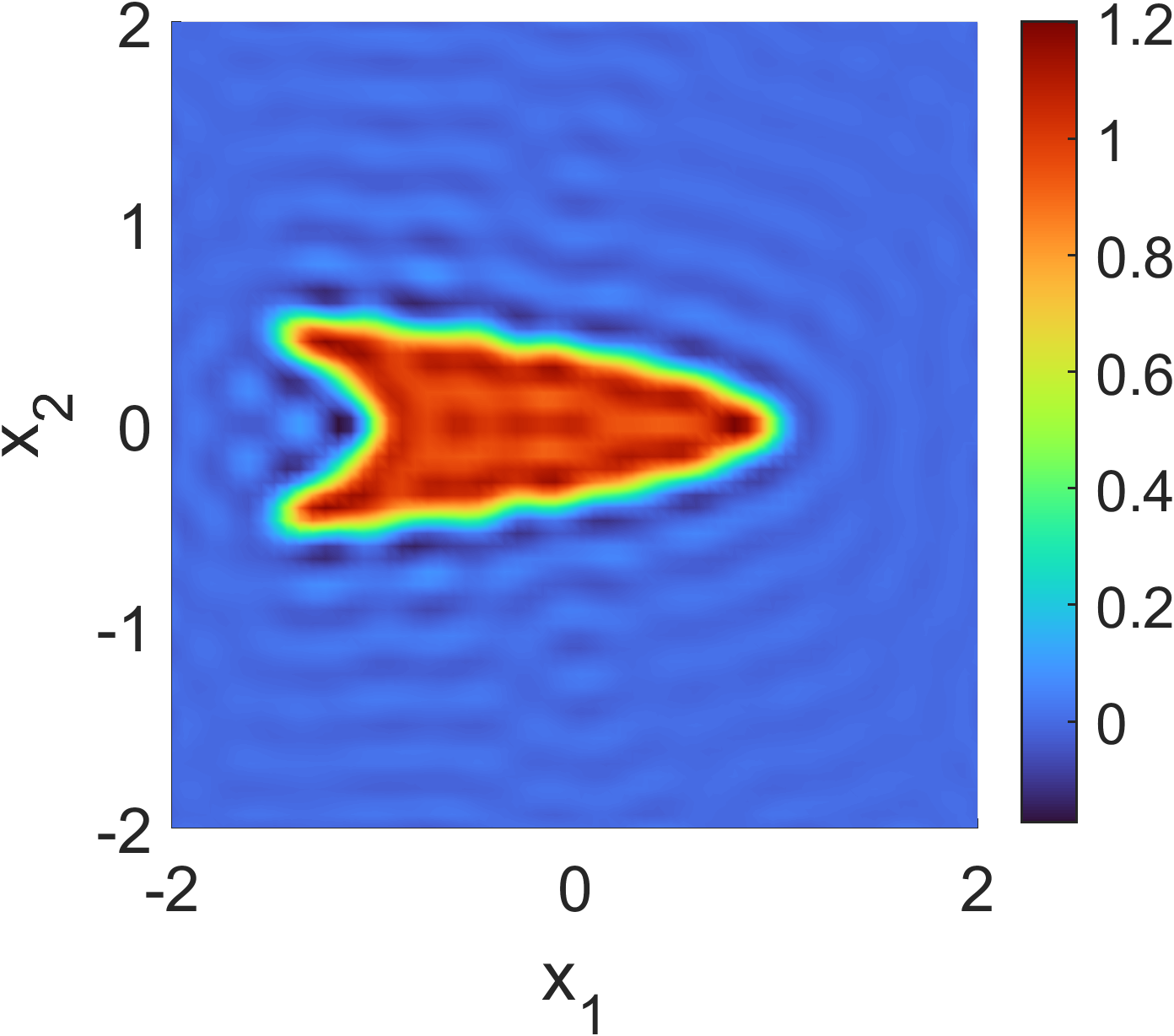}
        \caption{$R=50,\, N_{\text{mea}} =1000$}
    \end{subfigure}
    \begin{subfigure}[t]{0.32\textwidth}
        \includegraphics[width=\textwidth]{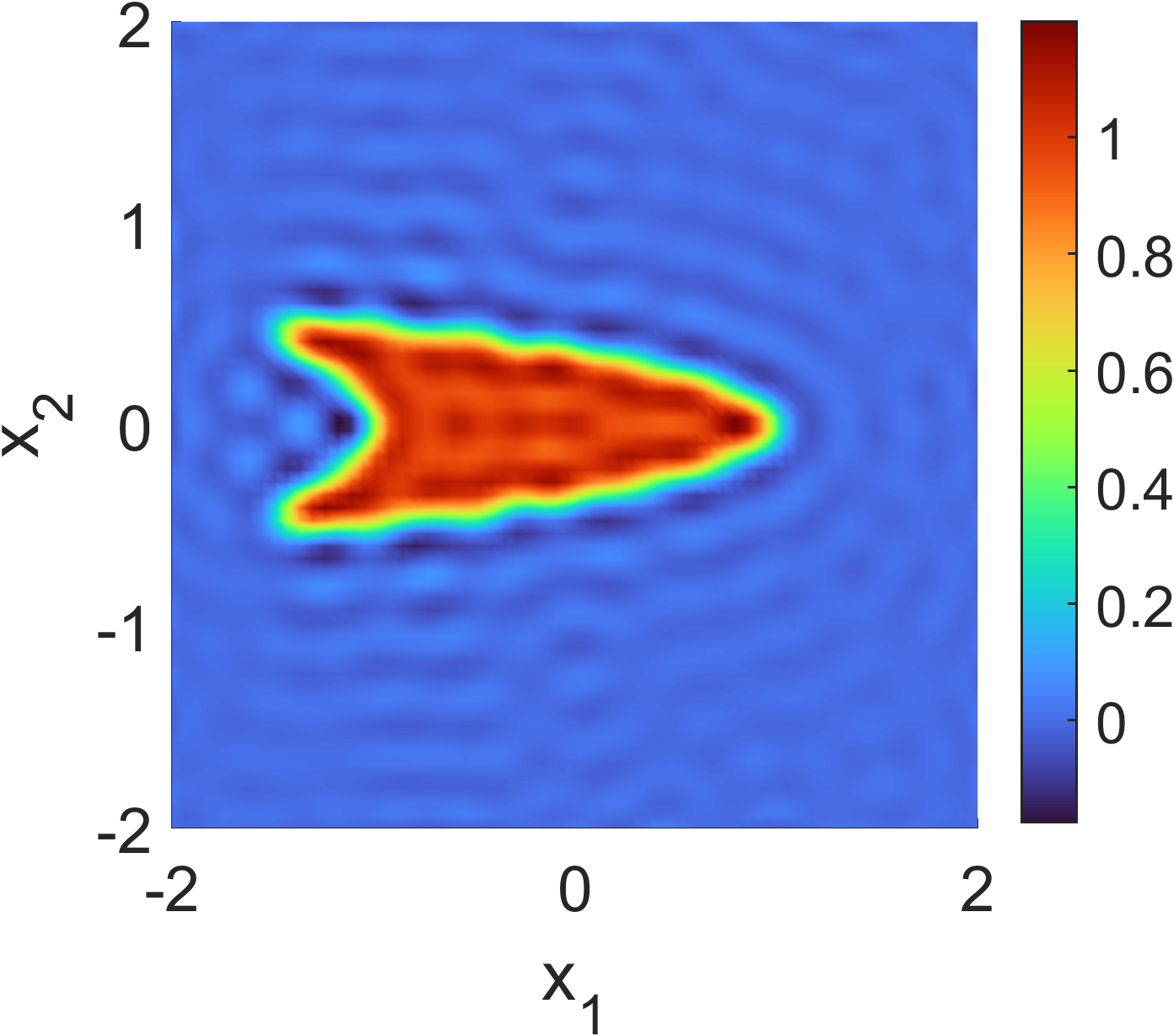}
        \caption{$R=100\, N_{\text{mea}} =256$}
    \end{subfigure}

    \begin{subfigure}[t]{0.32\textwidth}
        \includegraphics[width=\textwidth]{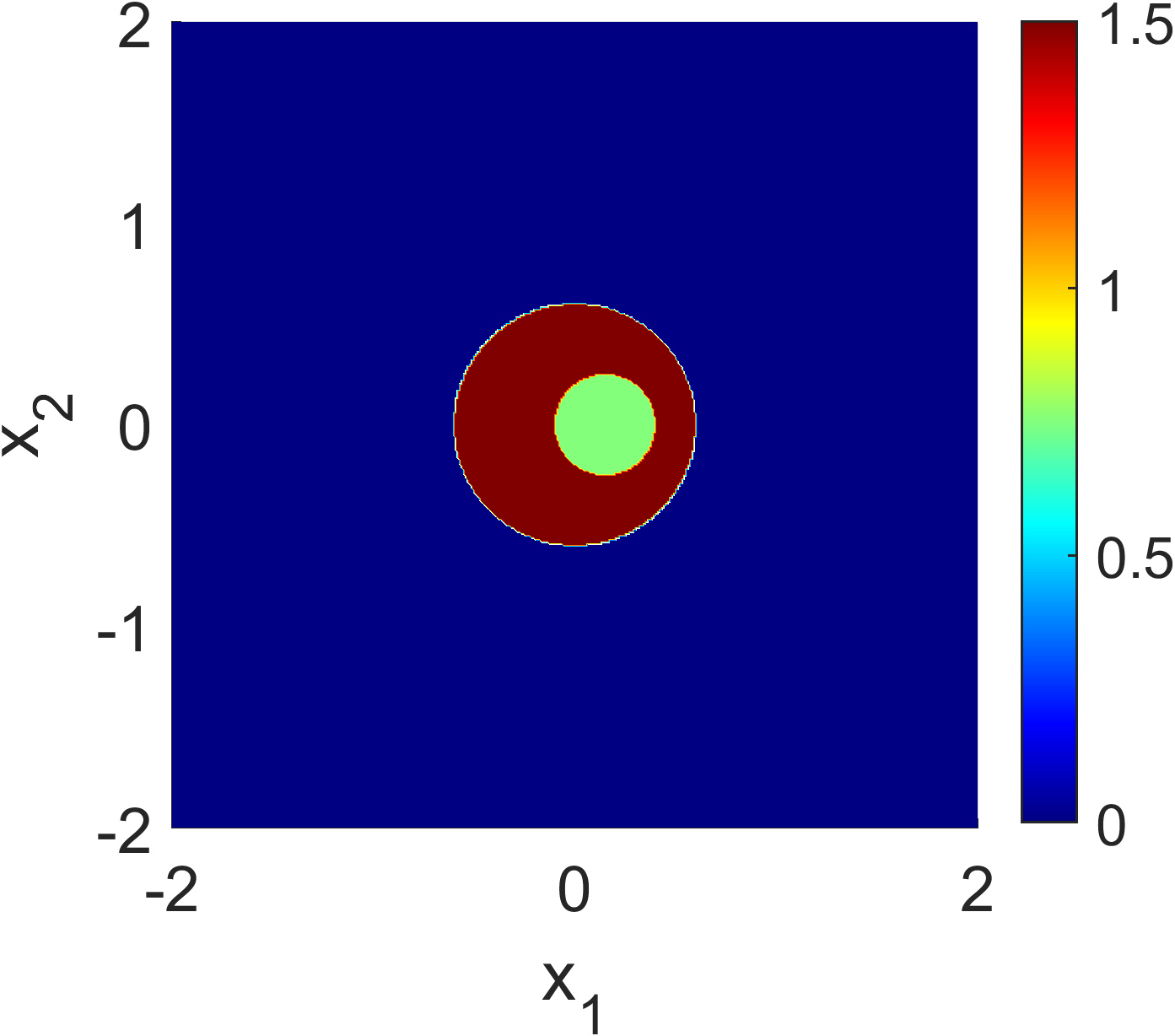}
        \caption{True $q$}
    \end{subfigure}
    \begin{subfigure}[t]{0.32\textwidth}
        \includegraphics[width=\textwidth]{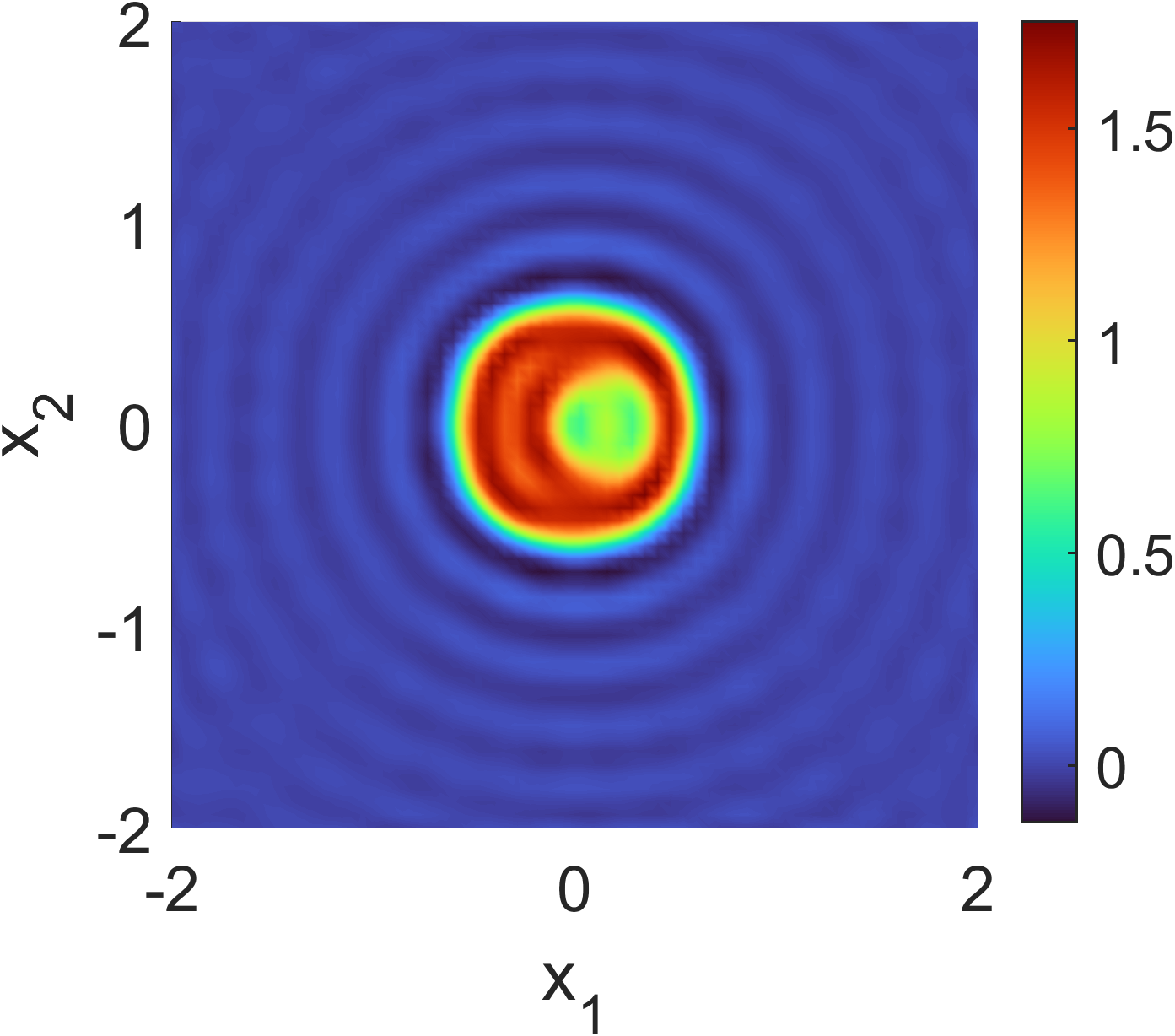}
        \caption{$R=50\, N_{\text{mea}} =1000$}
    \end{subfigure}
    \begin{subfigure}[t]{0.32\textwidth}
        \includegraphics[width=\textwidth]{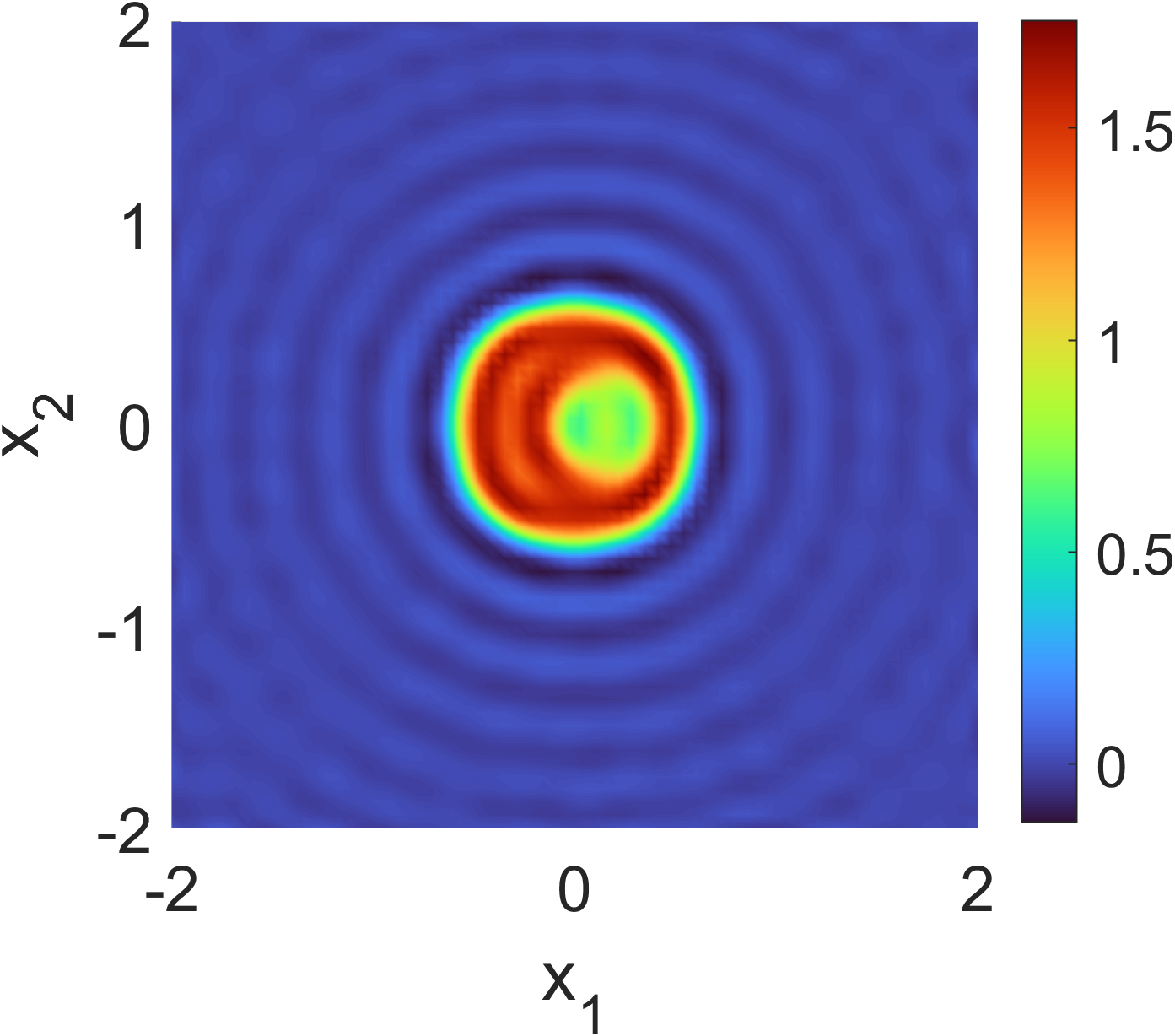}
        \caption{$R=100\, N_{\text{mea}} =256$}
    \end{subfigure}
  \caption{Reconstruction of the kite-shaped (top) and layer-included (bottom) scatterers from phased data with different measurement radii $R$ and numbers of measurement points $N_{\rm mea}$. (a), (d) True $q$; (b), (c), (e), (f) real part of the reconstructions by the IB-CSI.}
\label{fig:ph_R}
\end{figure}

Table~\ref{tab:ph_R} and Figure~\ref{fig:ph_R} show the reconstructions of the kite-shaped and the layer-included scatterers from phased data with $3\%$ noise, measured on $\Gamma_R$ with $N_{\rm mea}=2kR$ points.

For phased data, the radius $R$ has essentially no effect on the reconstruction. This is consistent with Theorem~\ref{thm:imaging_identity}. For phased data, the correction term vanishes and the error in the data equation is of order $R^{-1}$. Hence already moderate radii lie in the asymptotic regime. We therefore use $R=100$ in the subsequent phased experiments.

We next fix $R=100$ and vary the number of measurement points (Table~\ref{tab:ph_N} and Figure~\ref{fig:ph_R}). Even a small number of points yields almost the same reconstruction. The reason is that the oscillations of $e^{ikR}$ in $u^s$ and in the kernel $\Psi$ cancel in the product $\Psi\,u^s$. The integrand in \eqref{imaging_funct} therefore varies slowly along $\Gamma_R$, at a rate determined by $k$ and the size of $D$ but not by $R$. A few hundred points already resolve it, so we use $N_{\rm mea}=256$ in the subsequent phased experiments. This is in sharp contrast to phaseless data, as discussed below.

\begin{table}[H]
    \centering
    \begin{minipage}[t]{0.48\textwidth}
        \centering
        \begin{tabular}{cccc}
        \hline
        $R$ & $N_{\rm mea}$ & Kite & Layer \\ \hline
        $50$  & $1000$  & $24.10\%$ & $23.91\%$ \\ \hline
        $100$ & $2000$  & $24.07\%$ & $23.92\%$ \\ \hline
        $400$ & $8000$  & $24.06\%$ & $23.90\%$ \\ \hline
        $800$ & $16000$ & $24.06\%$ & $23.89\%$ \\ \hline
        \end{tabular}
        \caption{$\mathcal{E}_{\text{final}}$ for IB-CSI reconstruction with phased data and different $R$.}\label{tab:ph_R}
    \end{minipage}
    \hfill
    \begin{minipage}[t]{0.48\textwidth}
        \centering
        \begin{tabular}{cccc}
        \hline
        $R$ & $N_{\rm mea}$ & Kite & Layer \\ \hline
        $100$ & $128$  & $24.26\%$ & $24.04\%$ \\ \hline
        $100$ & $256$  & $24.19\%$ & $23.99\%$ \\ \hline
        $100$ & $512$  & $24.15\%$ & $23.95\%$ \\ \hline
        $100$ & $1000$ & $24.07\%$ & $23.92\%$ \\ \hline
        \end{tabular}
        \caption{$\mathcal{E}_{\text{final}}$ for IB-CSI reconstruction with phased data and different $N_{\text{mea}}$.}\label{tab:ph_N}
    \end{minipage}
\end{table}

\subsubsection{Comparison with the CSI at different noise levels}\label{sec:ph_noise}
Figures~\ref{fig:ph_star}--\ref{fig:ph_mix} and Table~\ref{tab:ph_noise} report the reconstructions of the star-shaped, U-shaped and two-component (rectangular and elliptical) scatterers with different noise levels, using $N_{\rm mea}=256$ on $\Gamma_{100}$. Both methods recover the location, shape and contrast of all three scatterers. The arms of the star, the cavity of the U-shape and the two contrast values of the two-component scatterer are clearly distinguished. The sharp tips of the star appear rounded, as expected from the limited resolution at a single frequency.
\begin{table}[H]
    \centering
    \setlength{\tabcolsep}{4pt}
    \begin{tabular}{ll|ccc|ccc}
    \hline
    & & \multicolumn{3}{c|}{IB-CSI} & \multicolumn{3}{c}{CSI} \\
    Scatterer & Noise & $\mathcal E_{\mathrm{opt}}$ & $\mathcal E_{\mathrm{final}}$ & $\mathcal P$ & $\mathcal E_{\mathrm{opt}}$ & $\mathcal E_{\mathrm{final}}$ & $\mathcal P$ \\ \hline
    \multirow{3}{*}{Star-shaped}   & $5\%$  & \textbf{31.95\%} & \textbf{31.95\%} & \textbf{0.01\%}  & $37.04\%$ & $37.14\%$ & $0.27\%$ \\
                                   & $10\%$ & \textbf{32.24\%} & \textbf{32.35\%} & \textbf{0.33\%}  & $37.36\%$ & $38.30\%$ & $2.52\%$ \\
                                   & $20\%$ & \textbf{32.83\%} & \textbf{33.58\%} & \textbf{2.26\%}  & $38.04\%$ & $42.35\%$ & $11.32\%$ \\ \hline
    \multirow{3}{*}{U-shaped}      & $5\%$  & \textbf{31.45\%} & \textbf{31.58\%} & \textbf{0.40\%}  & $35.27\%$ & $35.70\%$ & $1.21\%$ \\
                                   & $10\%$ & \textbf{31.98\%} & \textbf{32.46\%} & \textbf{1.50\%}  & $35.72\%$ & $37.41\%$ & $4.72\%$ \\
                                   & $20\%$ & \textbf{32.57\%} & \textbf{34.32\%} & \textbf{5.38\%}  & $36.48\%$ & $42.63\%$ & $16.87\%$ \\ \hline
    \multirow{3}{*}{Two-component} & $5\%$  & \textbf{17.39\%} & \textbf{17.60\%} & \textbf{1.23\%}  & $19.85\%$ & $20.62\%$ & $3.89\%$ \\
                                   & $10\%$ & \textbf{18.01\%} & \textbf{18.81\%} & \textbf{4.46\%}  & $20.57\%$ & $23.94\%$ & $16.39\%$ \\
                                   & $20\%$ & \textbf{19.67\%} & \textbf{23.48\%} & \textbf{19.41\%} & $22.03\%$ & $33.11\%$ & $50.33\%$ \\ \hline
    \end{tabular}
    \caption{Optimal error, final error and penalty for phased data with different noise levels. Bold entries mark the better method.}\label{tab:ph_noise}
\end{table}

\newlength{\noisefigw}
\setlength{\noisefigw}{0.28\textwidth}

\begin{figure}[H]
    \centering
    \begin{minipage}[c]{\noisefigw}
        \begin{subfigure}{\textwidth}
            \includegraphics[width=\textwidth]{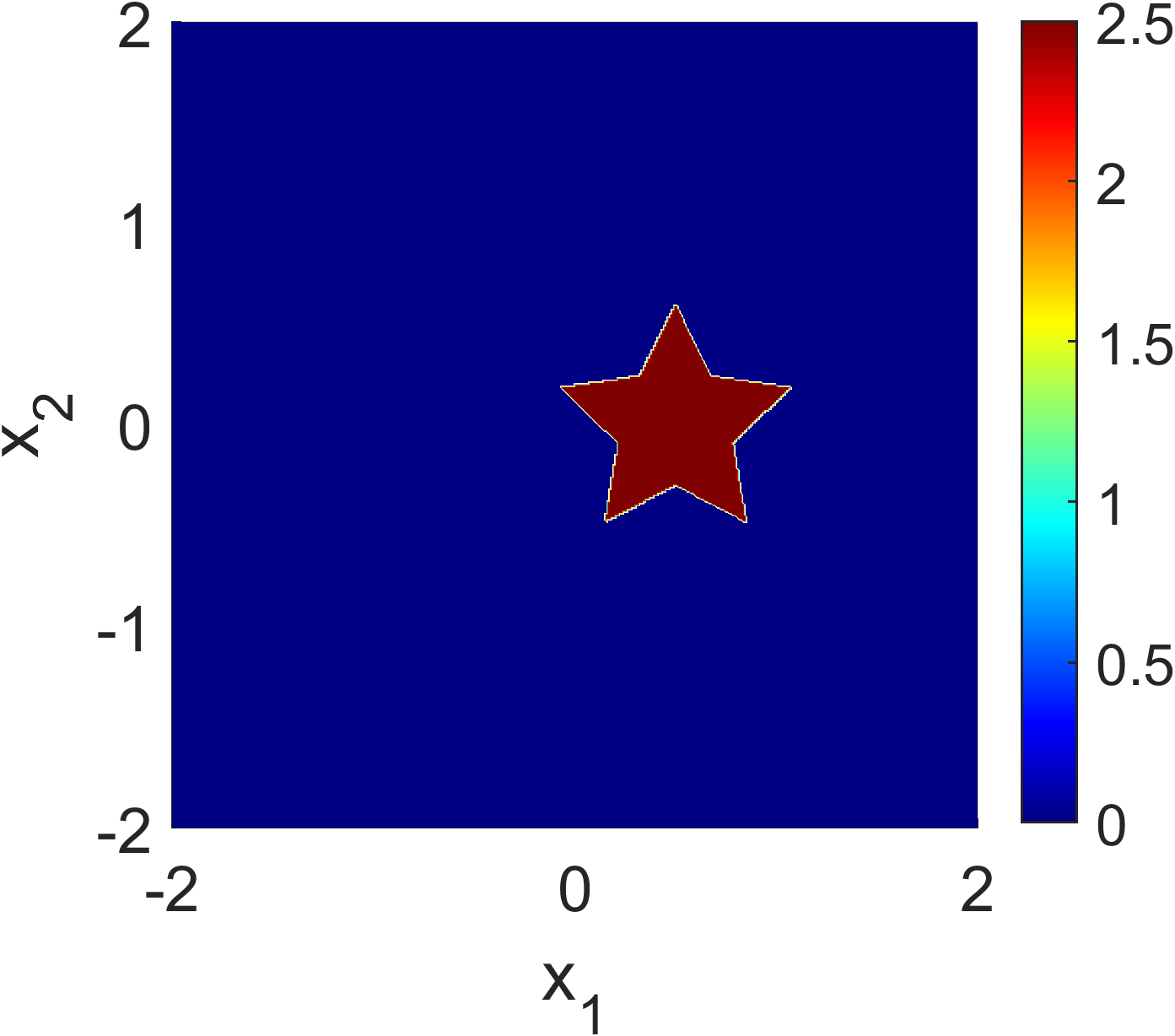}
            \caption{True $q$}
        \end{subfigure}
    \end{minipage}
    \hspace{0.02\textwidth}
    \begin{minipage}[c]{2.08\noisefigw}
        \begin{subfigure}[t]{0.48\textwidth}
            \includegraphics[width=\textwidth]{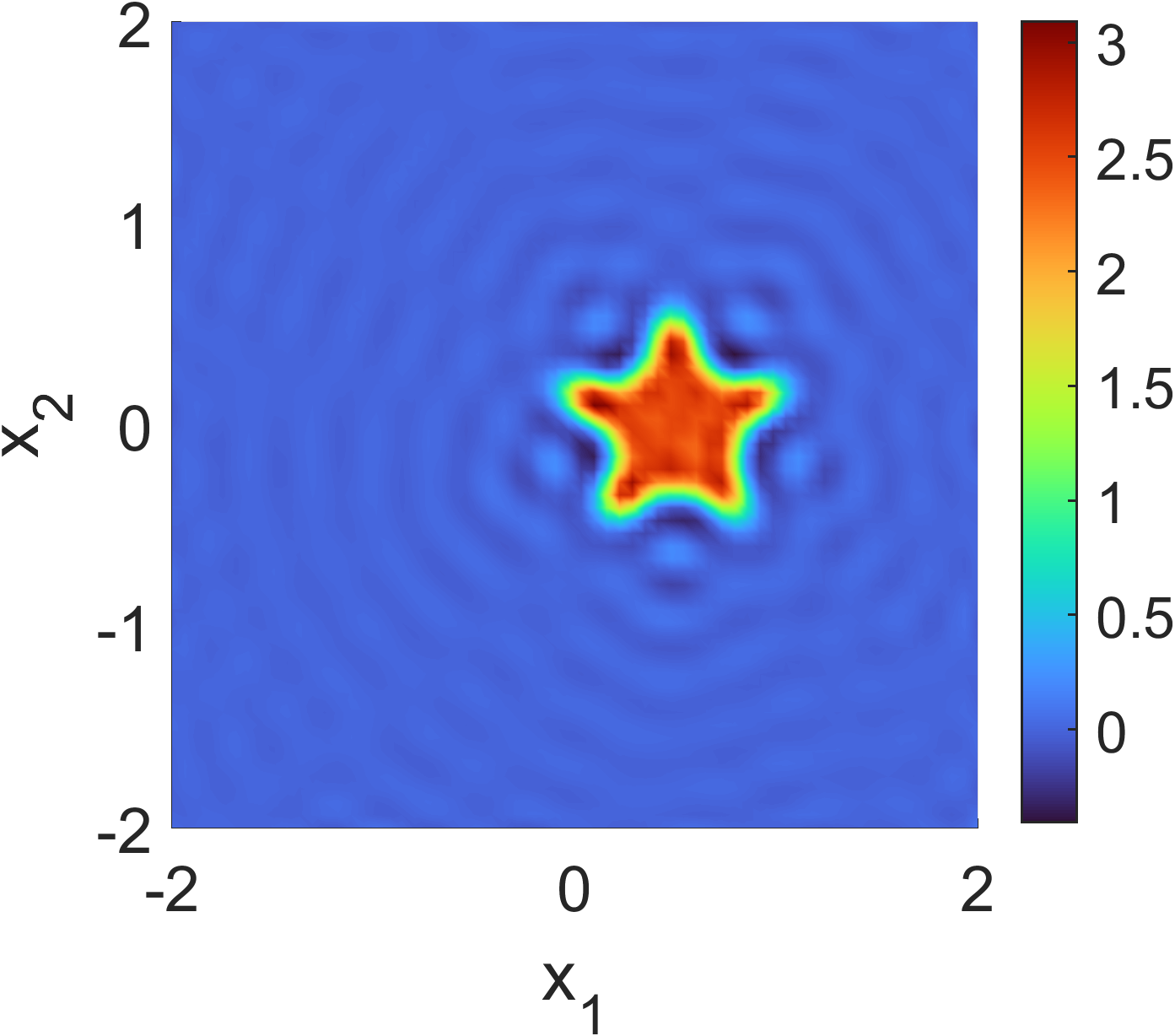}
            \caption{IB-CSI, $5\%$ noise}
        \end{subfigure}\hfill
        \begin{subfigure}[t]{0.48\textwidth}
            \includegraphics[width=\textwidth]{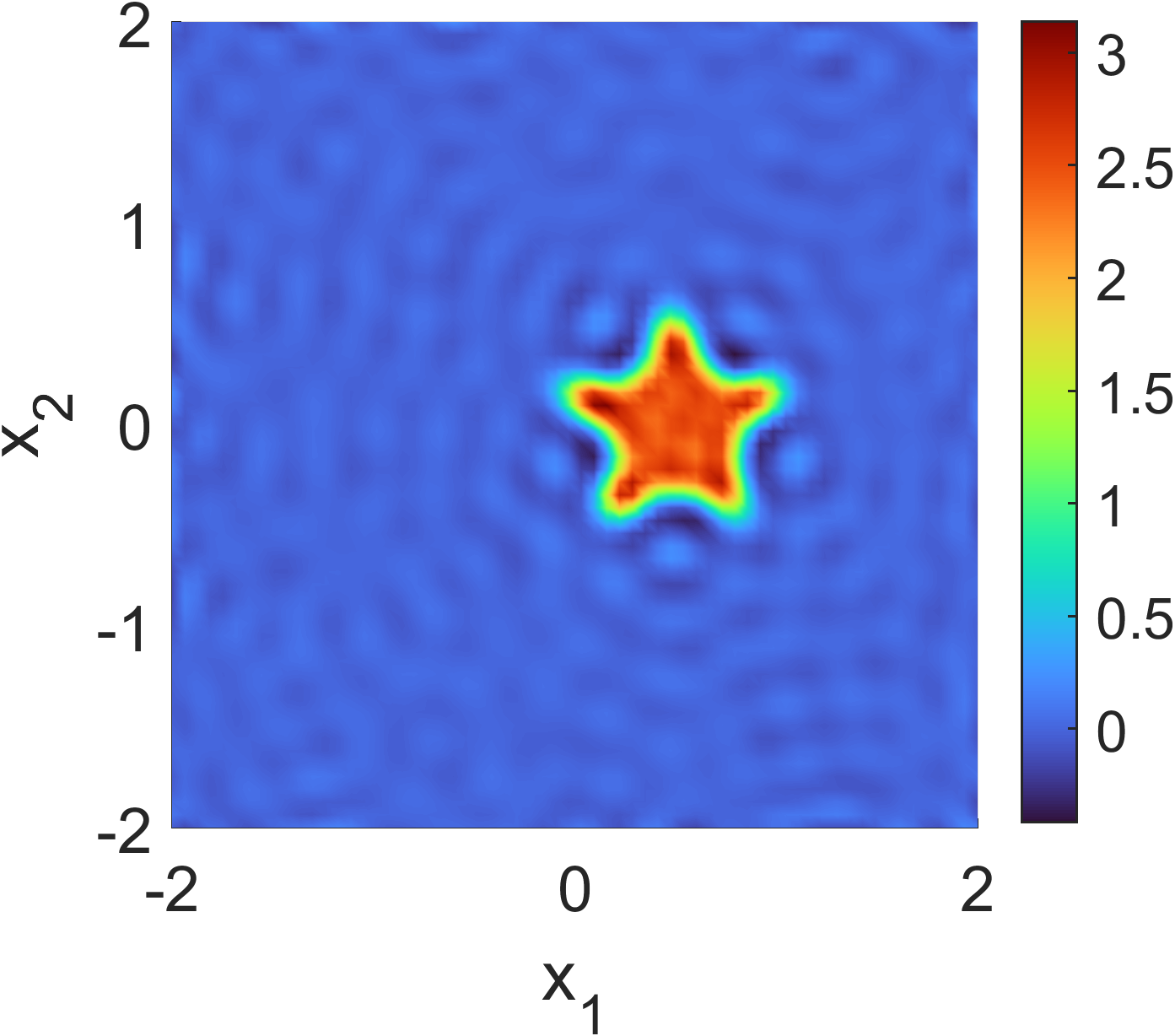}
            \caption{IB-CSI, $20\%$ noise}
        \end{subfigure}

        \smallskip
        \begin{subfigure}[t]{0.48\textwidth}
            \includegraphics[width=\textwidth]{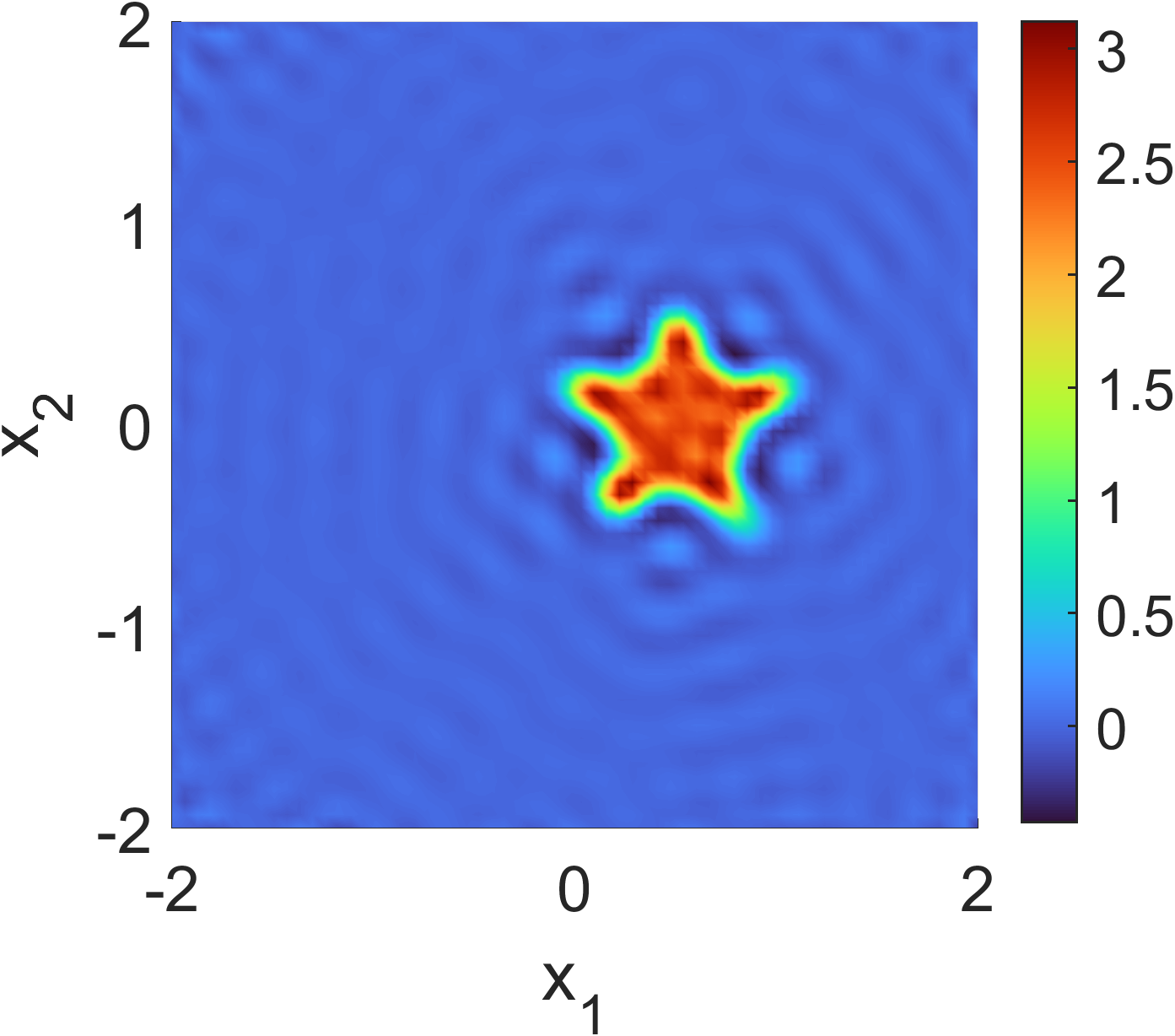}
            \caption{CSI, $5\%$ noise}
        \end{subfigure}\hfill
        \begin{subfigure}[t]{0.48\textwidth}
            \includegraphics[width=\textwidth]{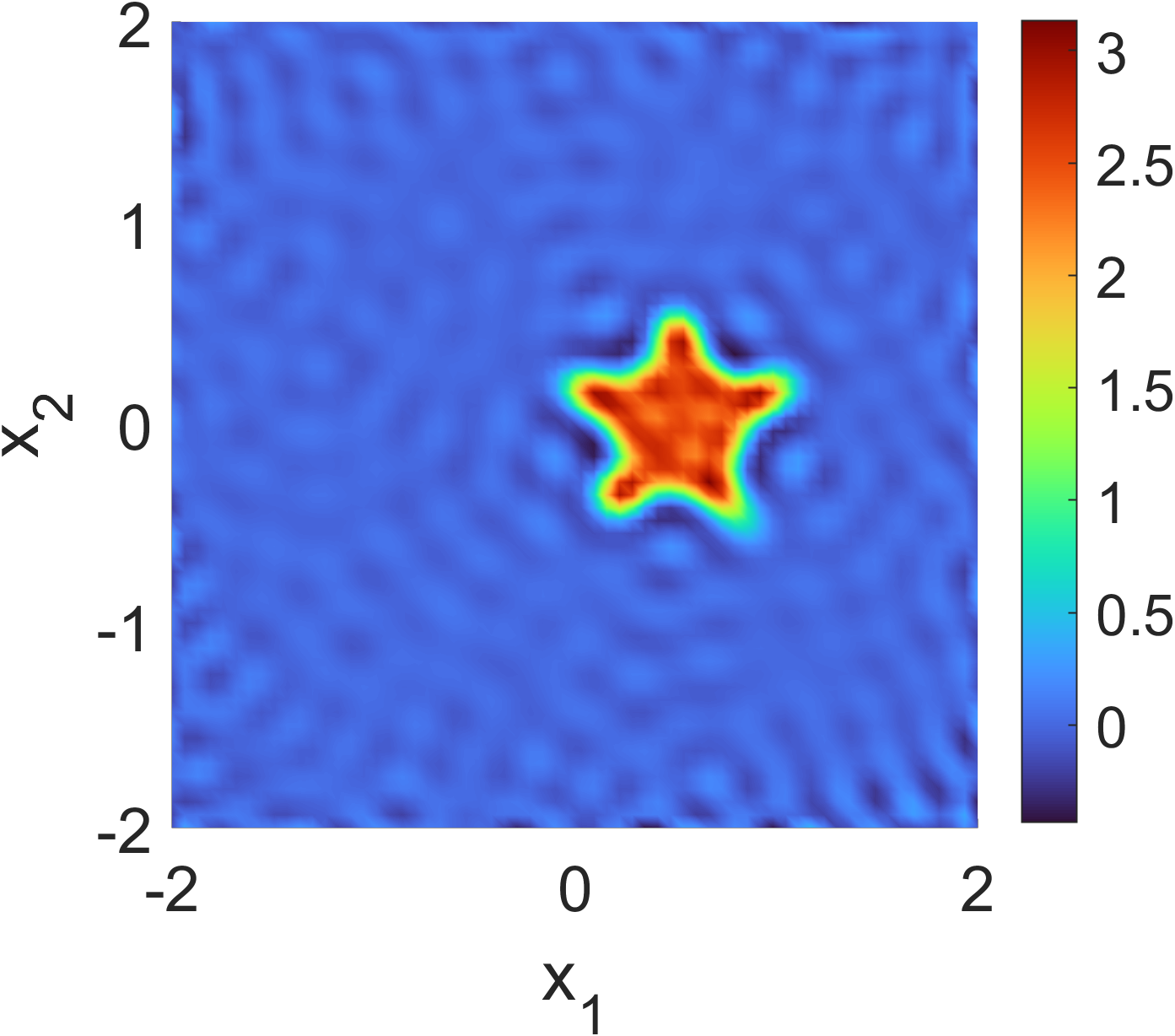}
            \caption{CSI, $20\%$ noise}
        \end{subfigure}
    \end{minipage}
   \caption{Reconstruction of the star-shaped scatterer from phased data with different noise levels. (a) True $q$; real part of the reconstructions by (b), (c) the IB-CSI and (d), (e) the CSI.}
    \label{fig:ph_star}
\end{figure}

\begin{figure}[H]
    \centering
    \begin{minipage}[c]{\noisefigw}
        \begin{subfigure}{\textwidth}
            \includegraphics[width=\textwidth]{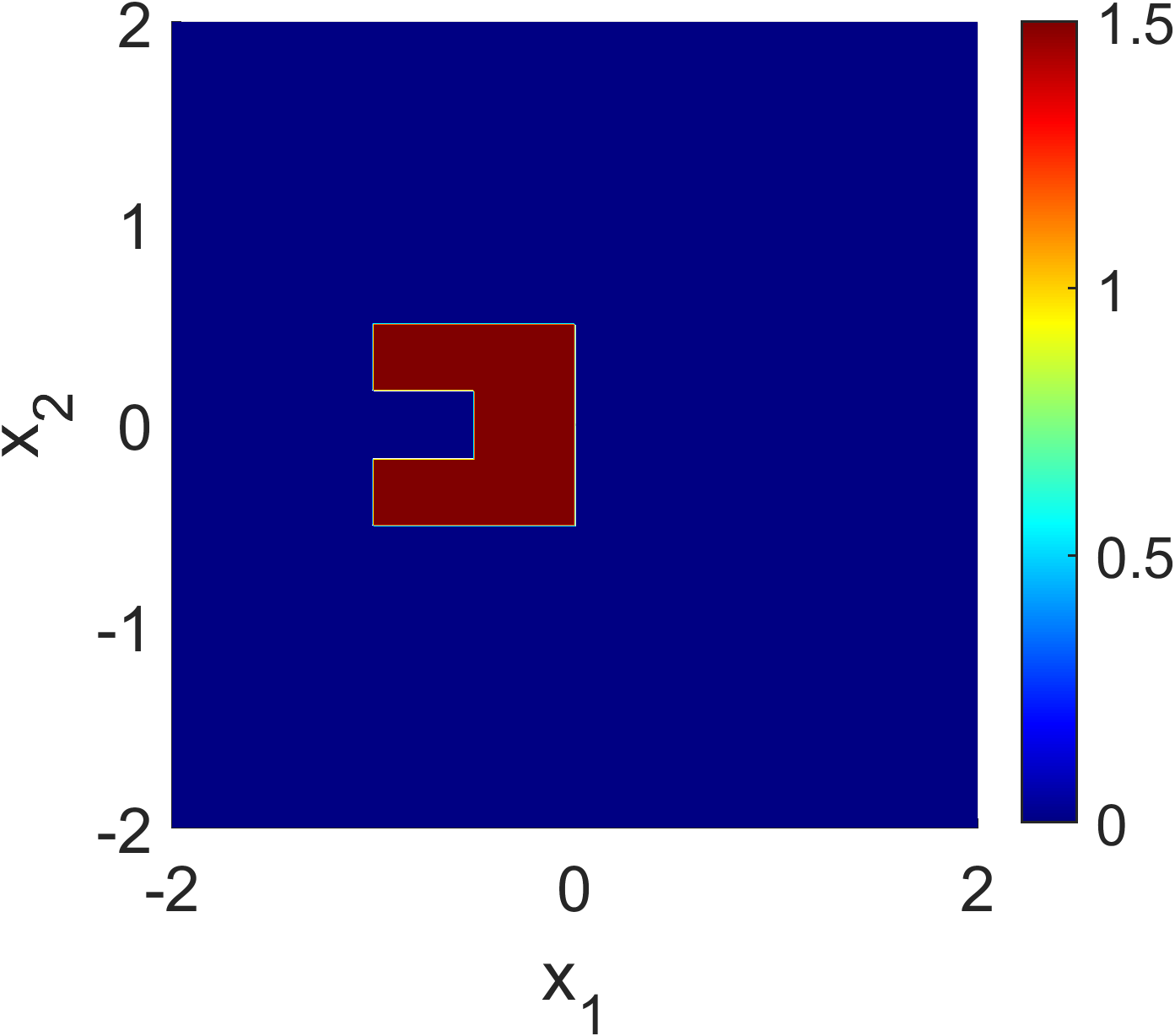}
            \caption{True $q$}
        \end{subfigure}
    \end{minipage}
    \hspace{0.02\textwidth}
    \begin{minipage}[c]{2.08\noisefigw}
        \begin{subfigure}[t]{0.48\textwidth}
            \includegraphics[width=\textwidth]{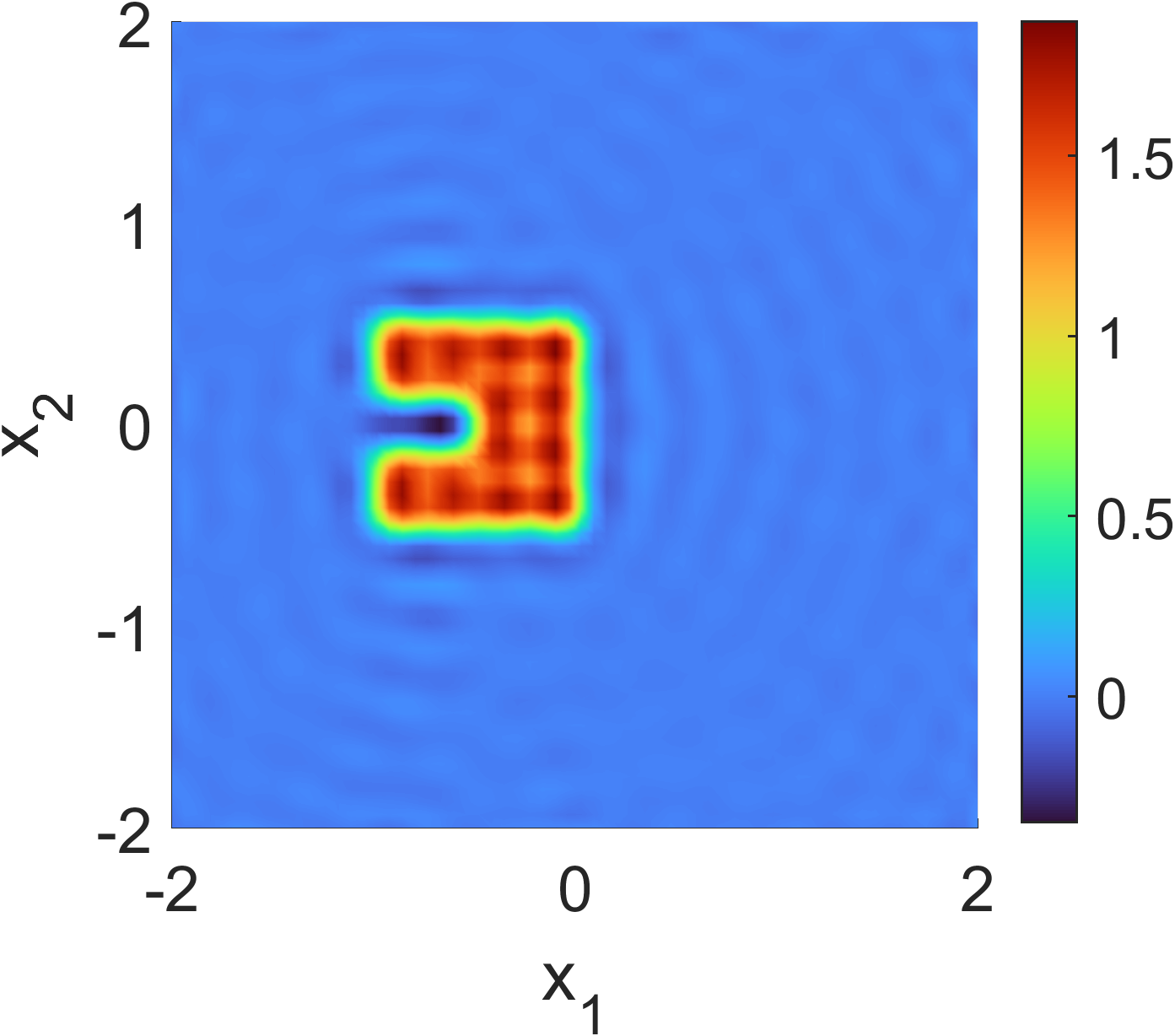}
            \caption{IB-CSI, $5\%$ noise}
        \end{subfigure}\hfill
        \begin{subfigure}[t]{0.48\textwidth}
            \includegraphics[width=\textwidth]{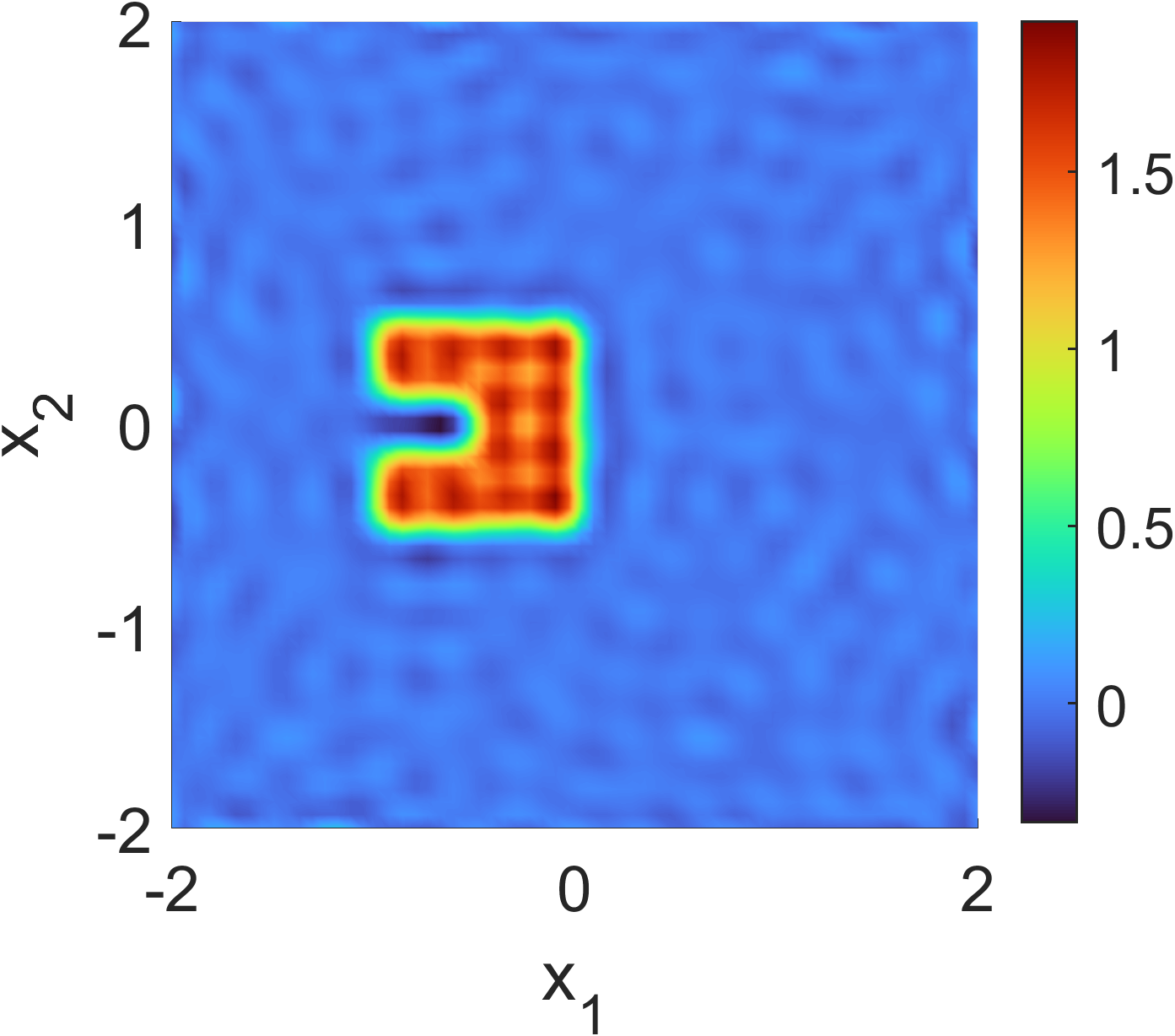}
            \caption{IB-CSI, $20\%$ noise}
        \end{subfigure}

        \smallskip
        \begin{subfigure}[t]{0.48\textwidth}
            \includegraphics[width=\textwidth]{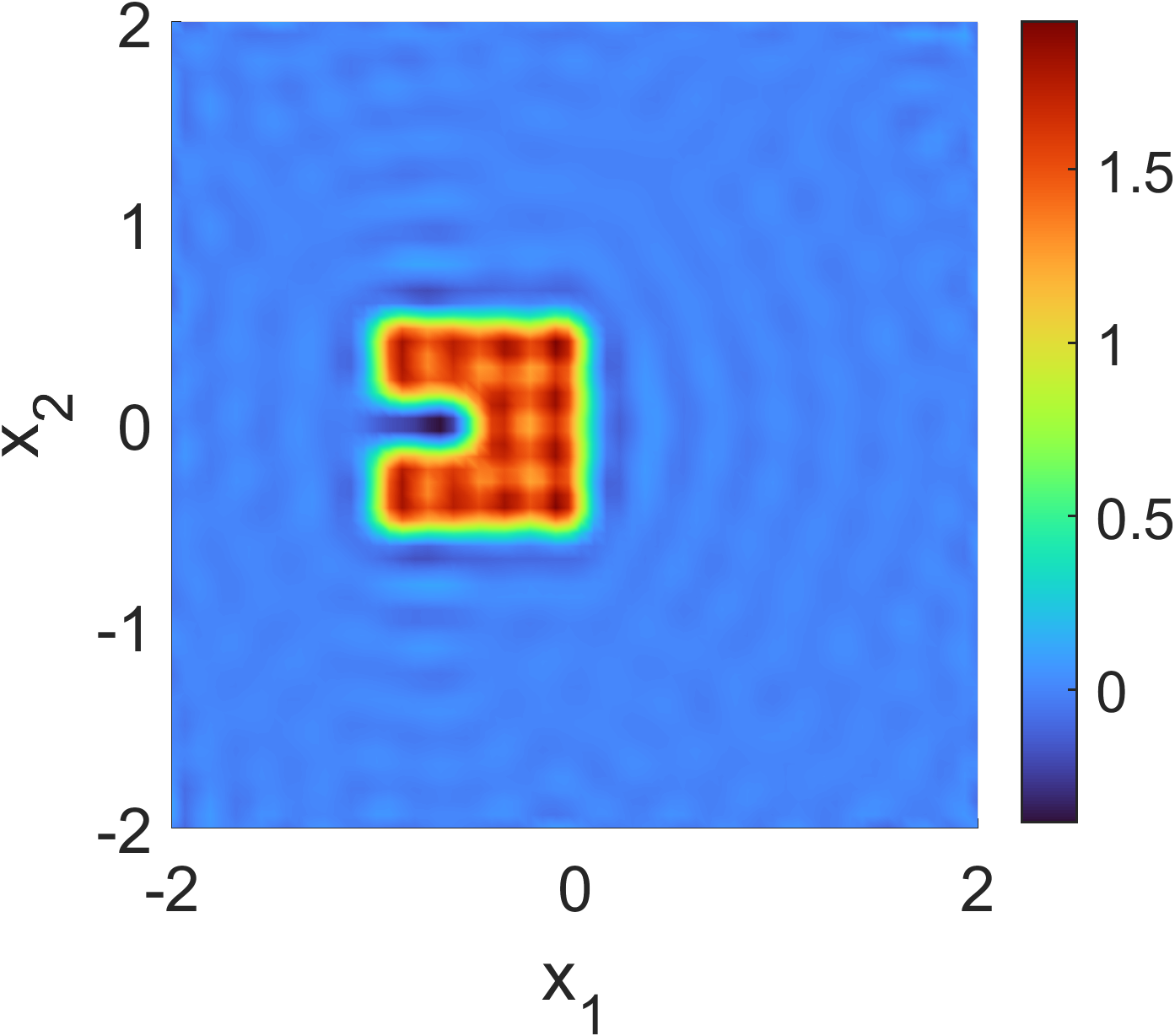}
            \caption{CSI, $5\%$ noise}
        \end{subfigure}\hfill
        \begin{subfigure}[t]{0.48\textwidth}
            \includegraphics[width=\textwidth]{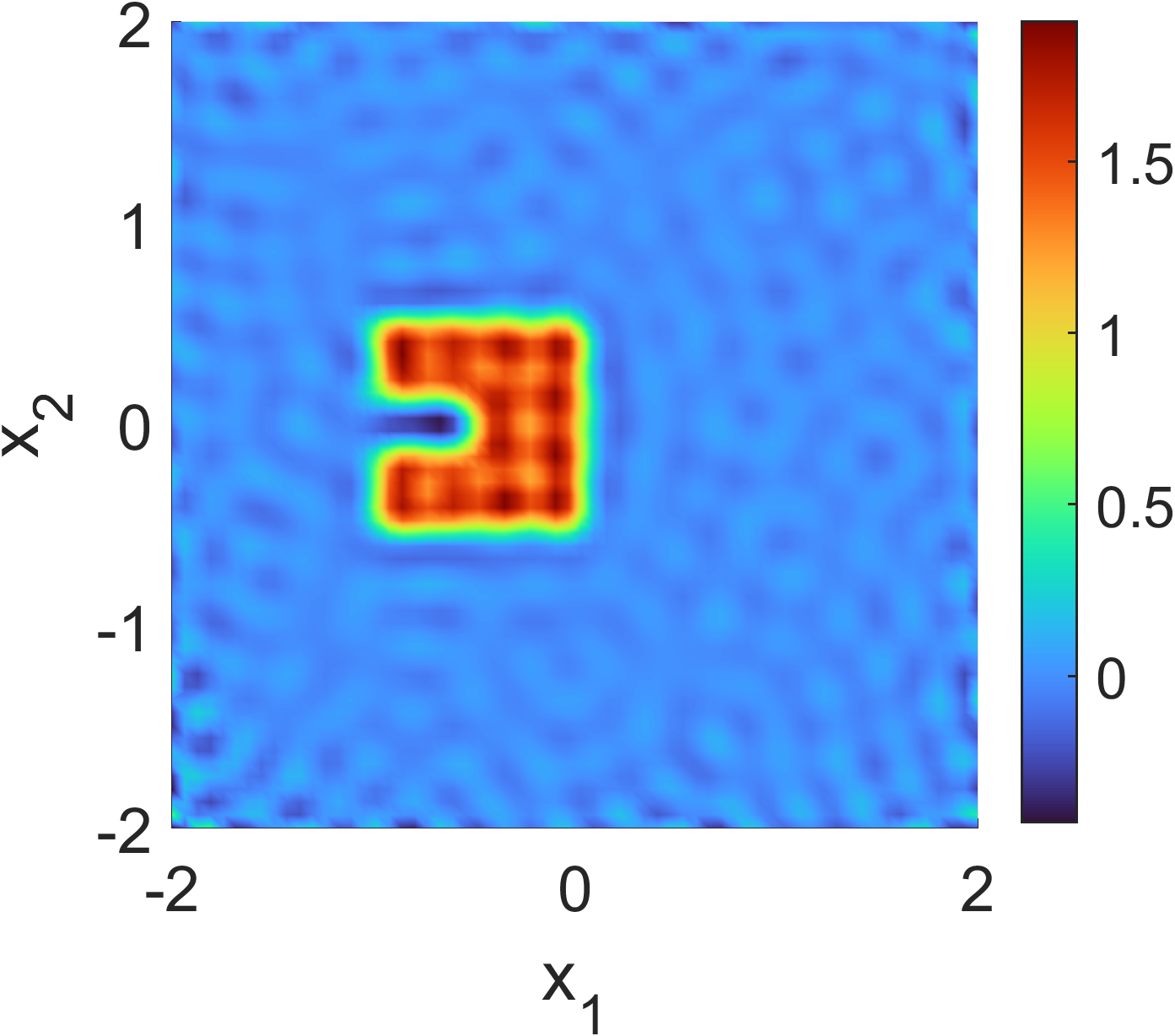}
            \caption{CSI, $20\%$ noise}
        \end{subfigure}
    \end{minipage}
   \caption{Reconstruction of the U-shaped scatterer from phased data with different noise levels. (a) True $q$; real part of the reconstructions by (b), (c) the IB-CSI and (d), (e) the CSI.}
    \label{fig:ph_ushape}
\end{figure}

\begin{figure}[H]
    \centering
    \begin{minipage}[c]{\noisefigw}
        \begin{subfigure}{\textwidth}
            \includegraphics[width=\textwidth]{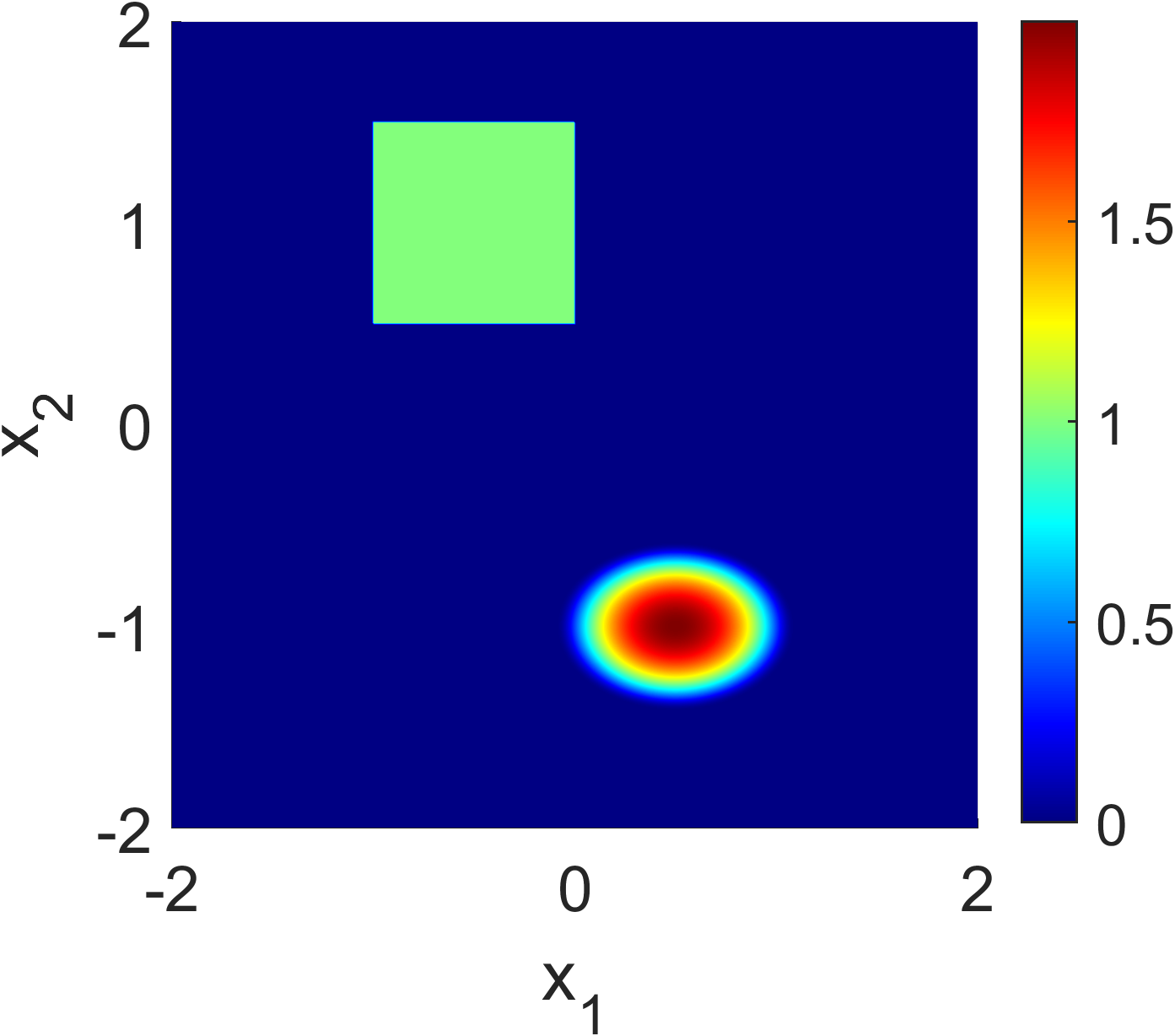}
            \caption{True $q$}
        \end{subfigure}
    \end{minipage}
    \hspace{0.02\textwidth}
    \begin{minipage}[c]{2.08\noisefigw}
        \begin{subfigure}[t]{0.48\textwidth}
            \includegraphics[width=\textwidth]{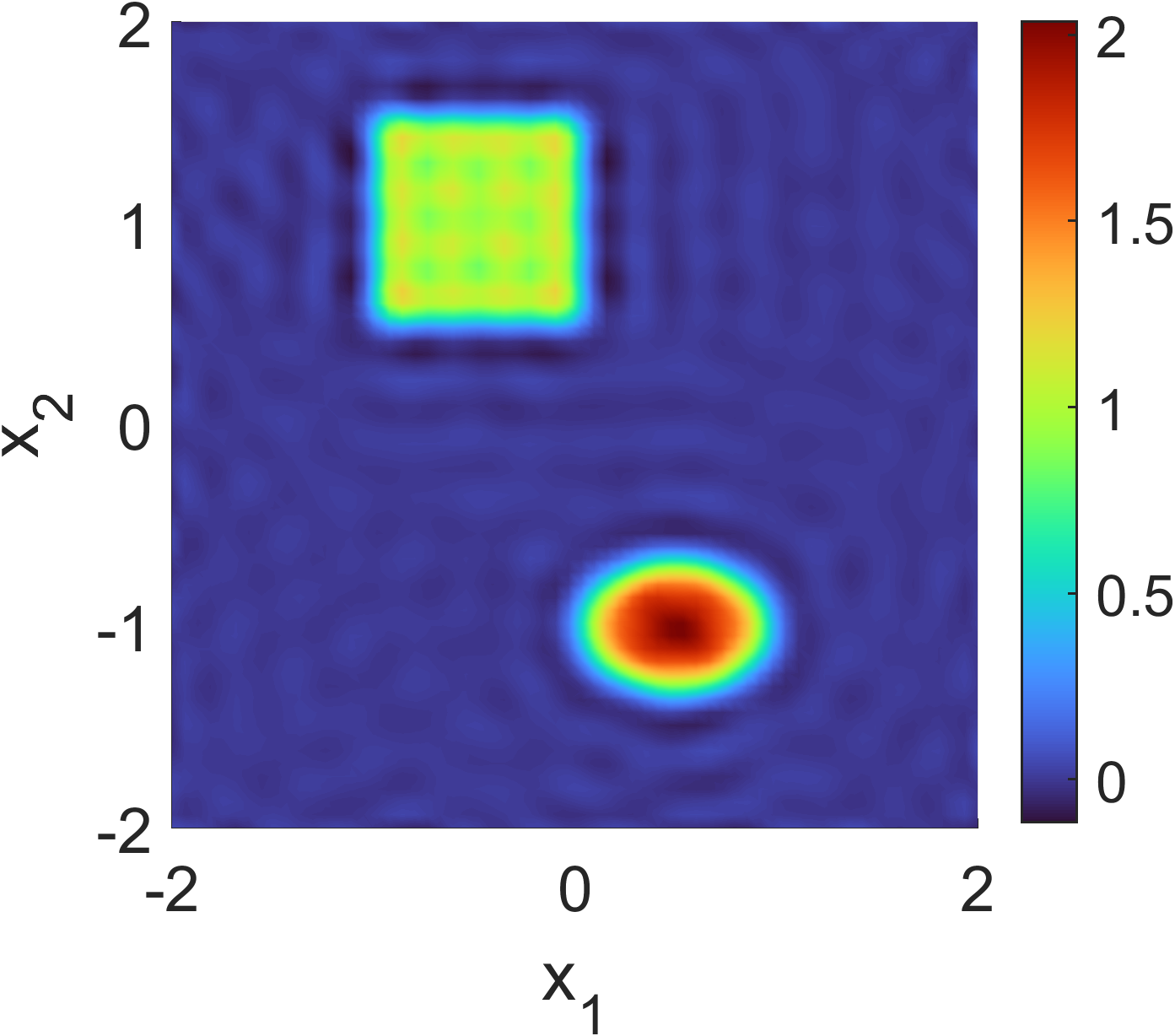}
            \caption{IB-CSI, $5\%$ noise}
        \end{subfigure}\hfill
        \begin{subfigure}[t]{0.48\textwidth}
            \includegraphics[width=\textwidth]{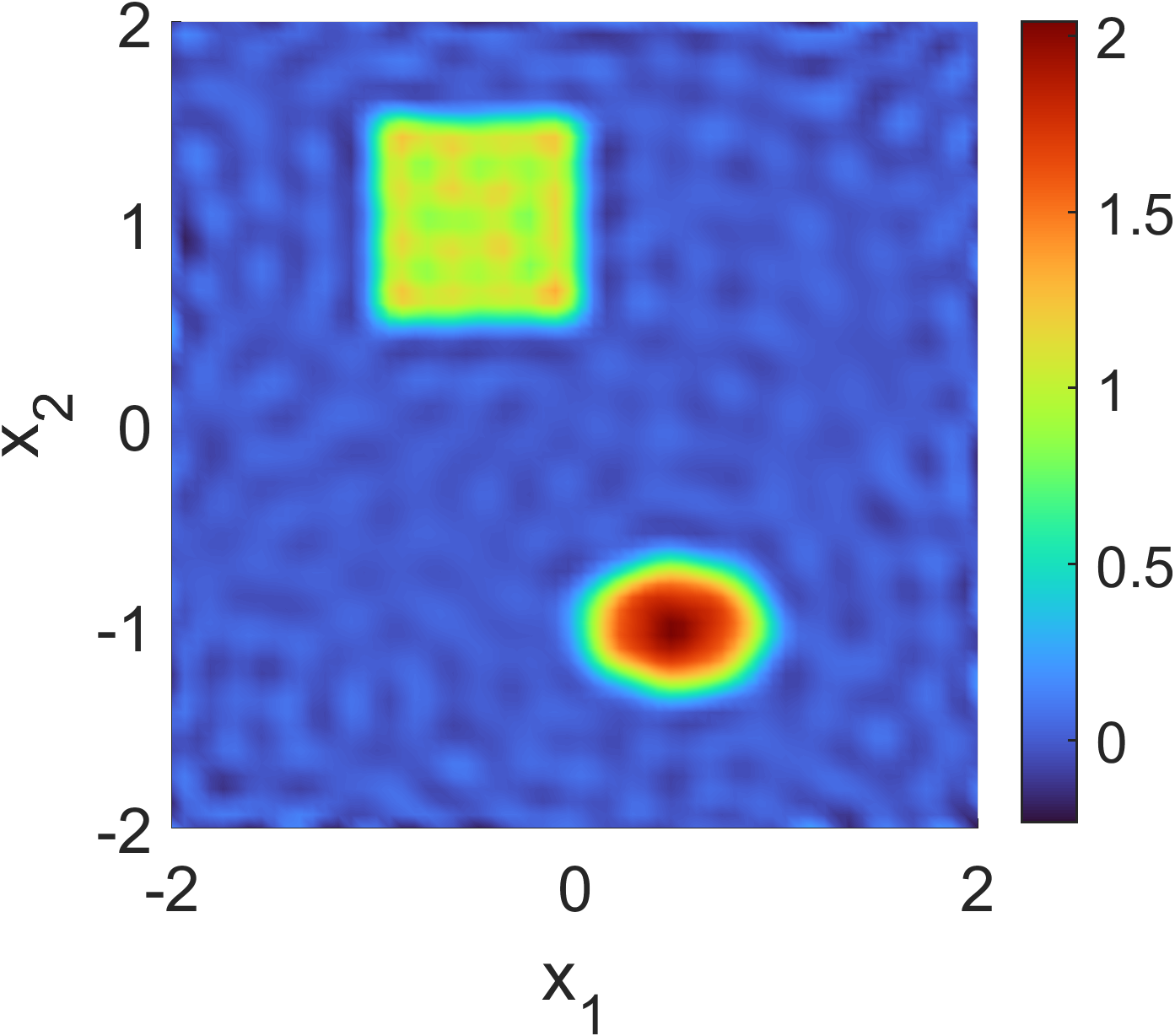}
            \caption{IB-CSI, $20\%$ noise}
        \end{subfigure}

        \smallskip
        \begin{subfigure}[t]{0.48\textwidth}
            \includegraphics[width=\textwidth]{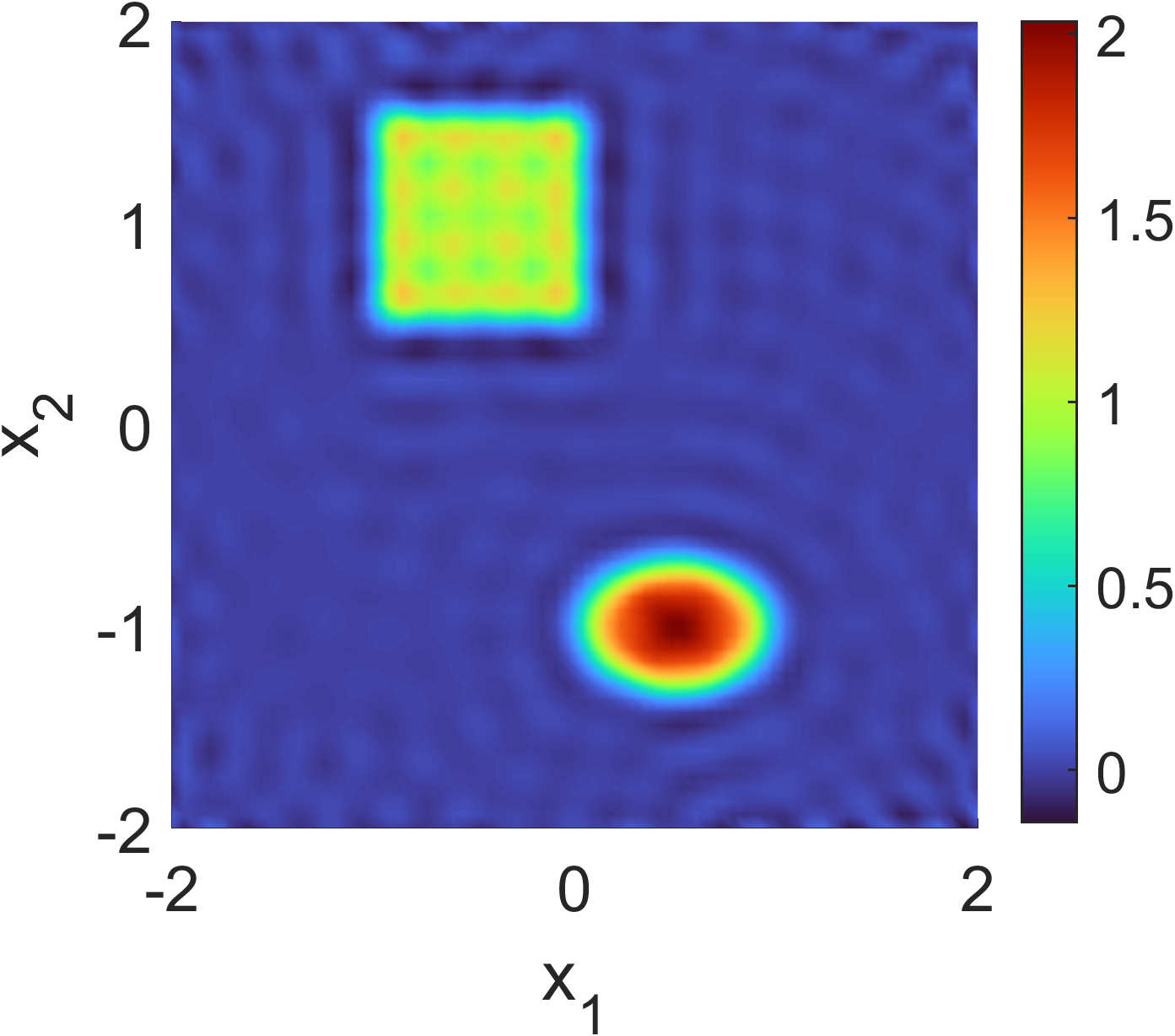}
            \caption{CSI, $5\%$ noise}
        \end{subfigure}\hfill
        \begin{subfigure}[t]{0.48\textwidth}
            \includegraphics[width=\textwidth]{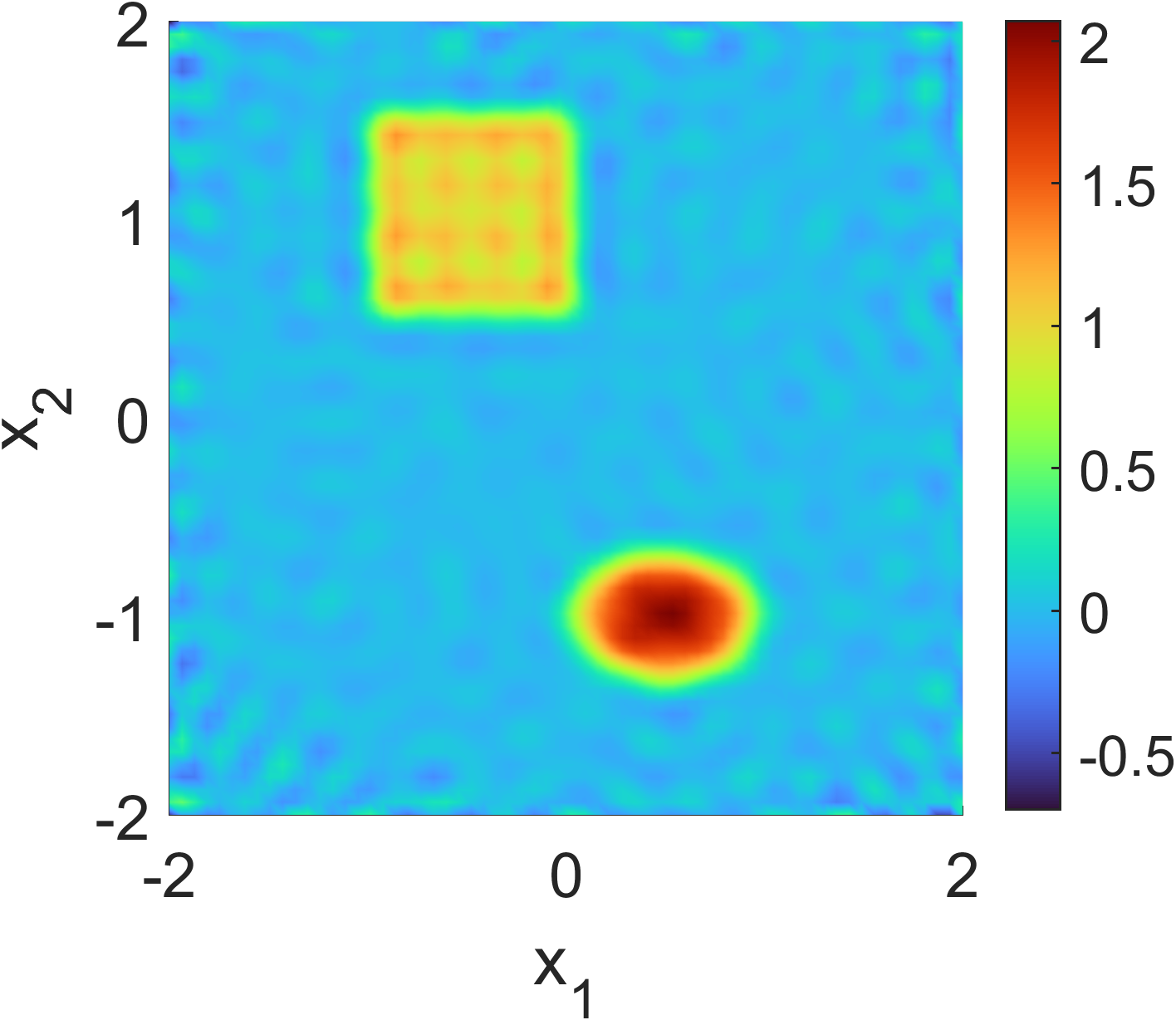}
            \caption{CSI, $20\%$ noise}
        \end{subfigure}
    \end{minipage}
   \caption{Reconstruction of the two-component (rectangular and elliptical) scatterer from phased data with different noise levels. (a) True $q$; real part of the reconstructions by (b), (c) the IB-CSI and (d), (e) the CSI.}
    \label{fig:ph_mix}
\end{figure}

The IB-CSI reaches a lower optimal error in every case. In 
additional experiments we varied the initial guess of both methods, 
using the same and different initializations, and found no 
significant change in either the optimal error or the penalty. The 
difference between the two methods is therefore attributable to the 
data equation rather than to the initialization. The behavior after 
the optimal iteration shows the same effect more clearly: the error 
of the CSI grows considerably as the iterations continue, and this 
growth increases with the noise level, while the IB-CSI shows much 
milder semi-convergence. This difference is essential in practice. 
The optimal error can only be computed when the true contrast is 
known, as in our numerical experiments. In real applications the 
true contrast is unknown, so the optimal iterate cannot be 
identified, and only the reconstruction at the stopping index is 
available. For the IB-CSI this reconstruction remains close to the 
optimal one, which makes the method reliable without an accurate 
stopping rule.

The milder semi-convergence observed above can be partially explained by the
structure of the imaging operator. Let $F:L^2(D)\to L^2(\mathbb S^1)$ be the far
field operator
\[
(F\omega)(\hat x)=\frac{k^2}{2}\int_D e^{-ik\hat x\cdot y}\omega(y)\,dy,
\]
so that $F\omega_j=u^\infty(\cdot,d_j)$ by~\eqref{eq:far-field}. Its adjoint is given by
\[
(F^*g)(z)=\frac{k^2}{2}\int_{\mathbb S^1}e^{ik\hat x\cdot z}g(\hat x)\,ds(\hat x).
\]
Since $\int_{\mathbb S^1}e^{ik\hat x\cdot(z-y)}\,ds(\hat x)=2\pi J_0(k|z-y|)$,
for $\Omega_s=D$, as in our numerical experiments, we have
\[
\mathcal A=\frac{1}{8\pi k^4}\,F^*F.
\]
Together with Theorem~\ref{thm:imaging_identity}, this gives
$\mathcal I_j=(8\pi k^4)^{-1}F^*g_j+\mathcal O(R^{-1})$, where $g_j$ denotes the
far field data obtained approximately by rescaling the measured scattered field.
Thus, up to the asymptotic remainder, the imaging data equation
$\mathcal A\omega_j\approx\mathcal I_j$ corresponds to the normal equation of the
far field equation $F\omega_j\approx g_j$. The latter is asymptotically
equivalent to the data equation of conventional CSI.

The consequence is a reweighting of the data residual. Let
$\sigma_1\ge\sigma_2\ge\cdots$ be the nonzero singular values of $F$, with left
singular vectors $\psi_m$ and right singular vectors $\varphi_m$, and set
$e_j=F\omega_j-g_j$. Neglecting the asymptotic remainder, we obtain
\[
\|\mathcal A\omega_j-\mathcal I_j\|^2_{L^2(D)}
\approx\frac{1}{(8\pi k^4)^2}\sum_m \sigma_m^2\,|\langle e_j,\psi_m\rangle|^2,
\]
whereas the data term of conventional CSI is asymptotically proportional to
$\|e_j\|^2_{L^2(\mathbb S^1)}$. The essential difference between the two data
terms is therefore the spectral weights $\sigma_m^2$. Since the singular values
of $F$ decay rapidly, the signal coefficients
$\langle F\omega_j,\psi_m\rangle=\sigma_m\langle\omega_j,\varphi_m\rangle$ also
decay, while the noise does not, making the components associated with small
singular values particularly sensitive to measurement noise. The imaging data
term gives considerably less weight to these components, thereby reducing their
influence on the iterative reconstruction. Indeed, the eigenvalues of the
Hessians of the two data misfit terms are proportional to $\sigma_m^2$ for CSI
and $\sigma_m^4$ for IB-CSI, respectively. This spectral weighting provides a
possible explanation for the milder semi-convergence observed in our numerical
experiments. For phaseless data $\mathcal T_j=\mathcal A+\mathcal V_j$, where $\|\mathcal V_j\|=\mathcal O(R^{-1/2})$, so the same structure
holds up to a perturbation of that order.

In addition, the imaging function 
integrates the data against the smooth kernel $\Psi$ over $\Gamma_R$, 
which averages the measurement noise. This second effect diminishes 
as the number of measurement points grows: in additional experiments 
with many more points (e.g.\ $N_{\rm mea}=8000$), the noise is 
averaged out in the CSI as well, and both methods show negligible 
semi-convergence. Since the optimal stopping index is unknown in 
practice, the proposed method is preferable when the number of 
measurement points is moderate. For phaseless data the measurements 
are considerably more contaminated at the same nominal noise level, 
as noted above, and the advantage persists there even for large 
$N_{\rm mea}$.
\subsection{Phaseless measurements}\label{sec:phaseless}

\subsubsection{Experiments on measurement radii and number of measurement points}\label{sec:pl_R}

\begin{figure}[H]
    \centering
    \begin{subfigure}[t]{0.32\textwidth}
        \includegraphics[width=\textwidth]{figures_secondtrial/true/kite.png}
        \caption{True $q$}
    \end{subfigure}
    \begin{subfigure}[t]{0.32\textwidth}
        \includegraphics[width=\textwidth]{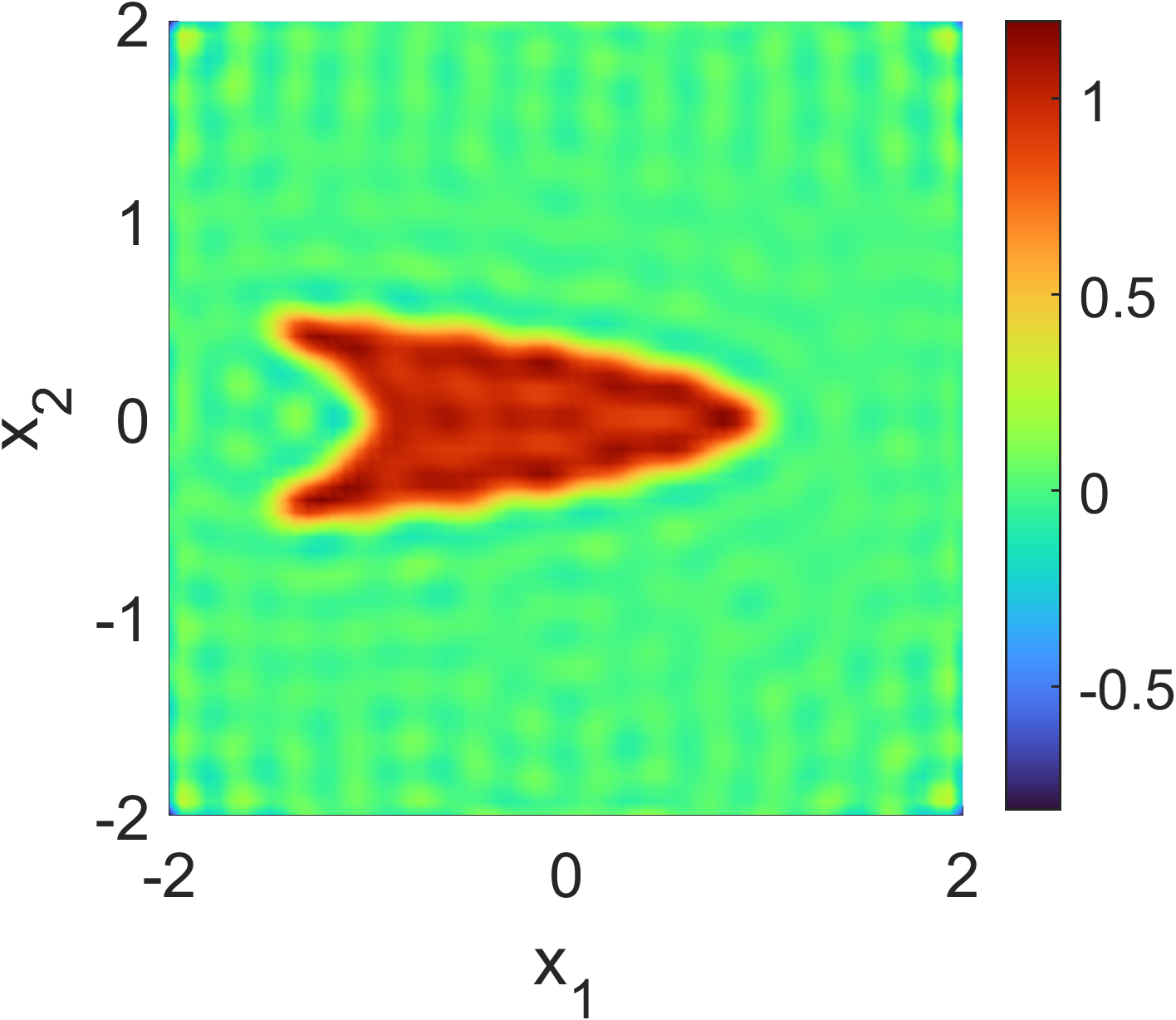}
        \caption{$R=50, \, N_{\text{mea}}=10000$}
    \end{subfigure}
    \begin{subfigure}[t]{0.32\textwidth}
        \includegraphics[width=\textwidth]{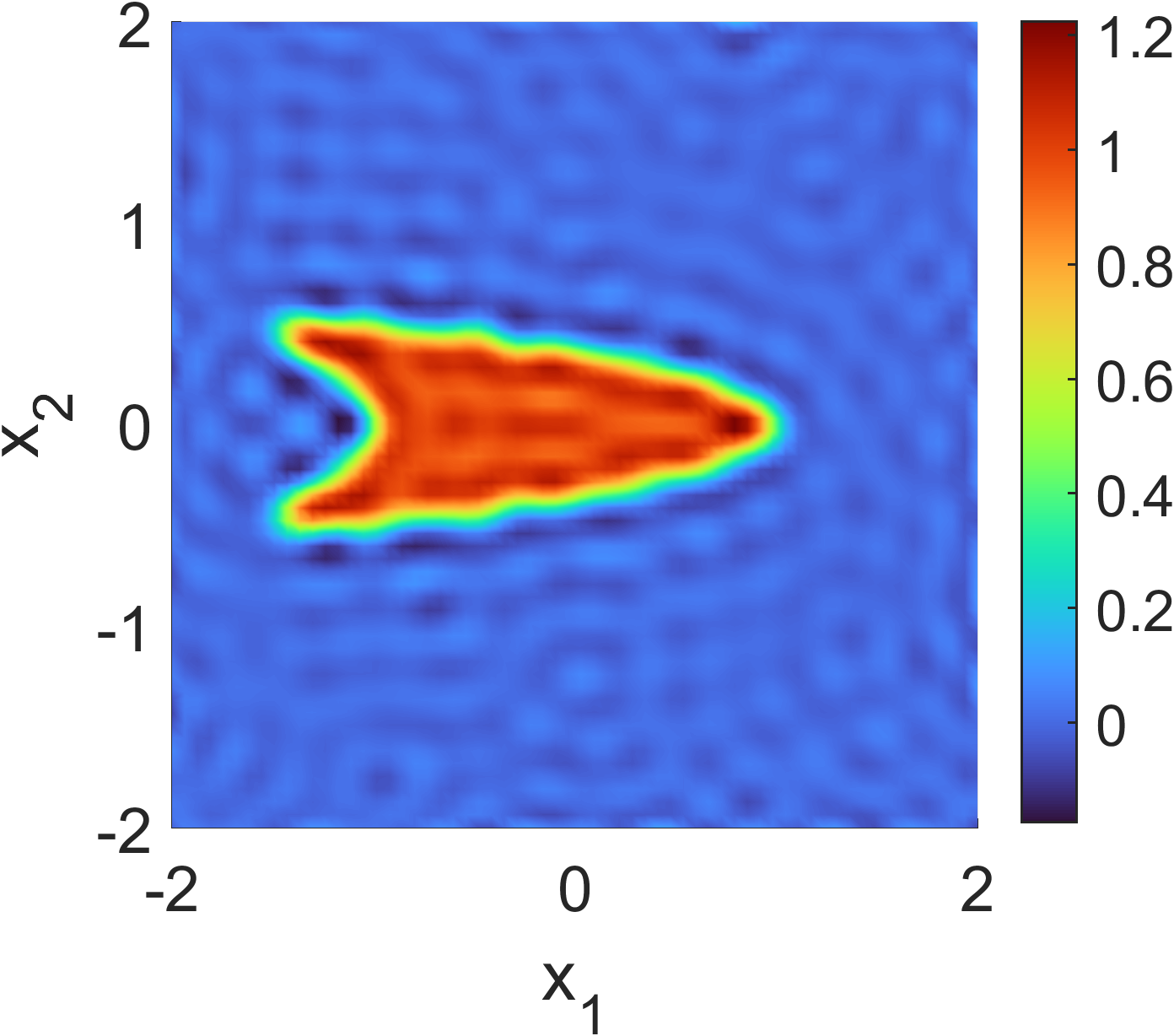}
        \caption{$R=100, \, N_{\text{mea}}=20000$}
    \end{subfigure}

    \begin{subfigure}[t]{0.32\textwidth}
        \includegraphics[width=\textwidth]{figures_secondtrial/true/layer.png}
        \caption{True $q$}
    \end{subfigure}
    \begin{subfigure}[t]{0.32\textwidth}
        \includegraphics[width=\textwidth]{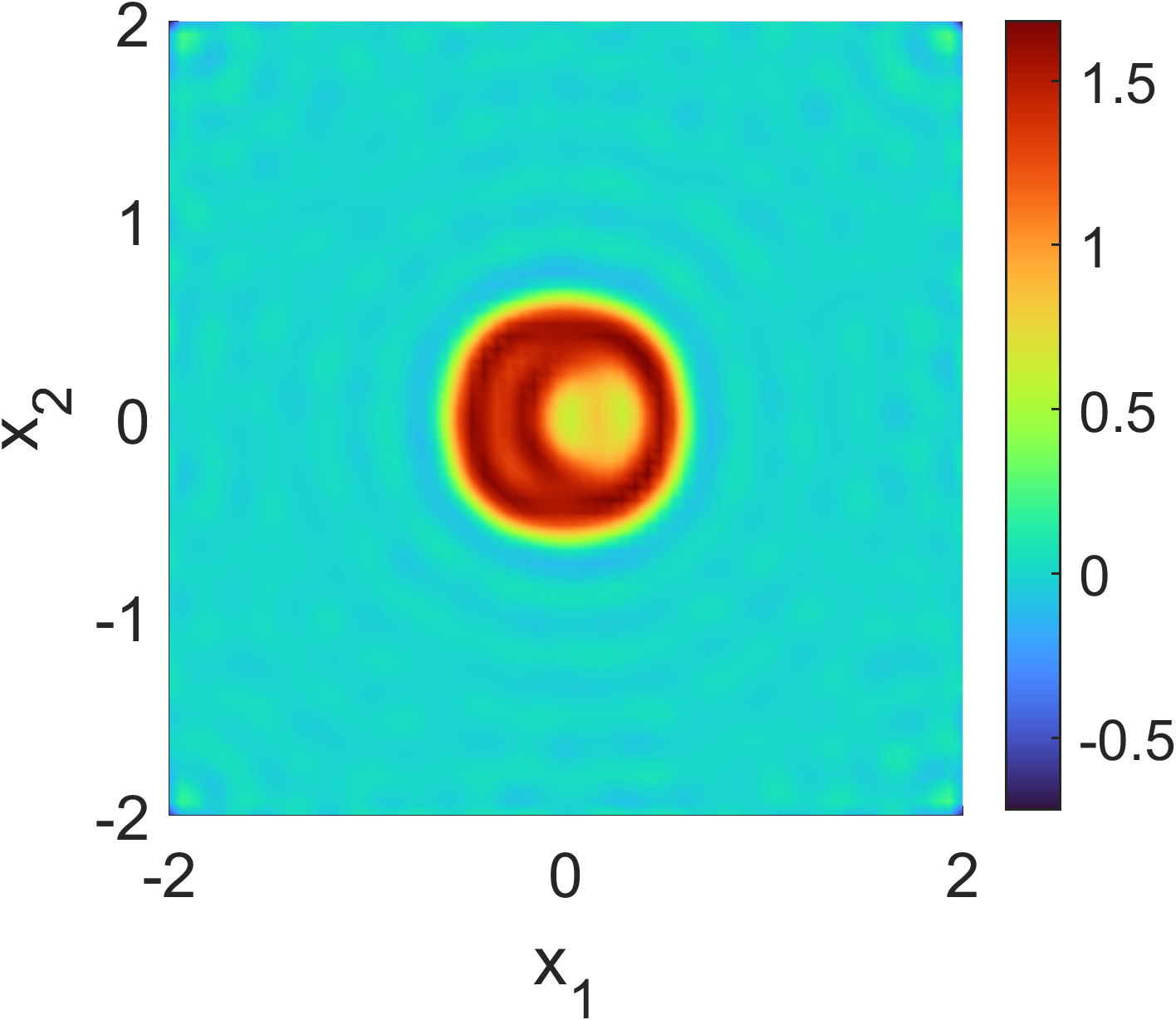}
        \caption{$R=50, \, N_{\text{mea}}=10000$}
    \end{subfigure}
    \begin{subfigure}[t]{0.32\textwidth}
        \includegraphics[width=\textwidth]{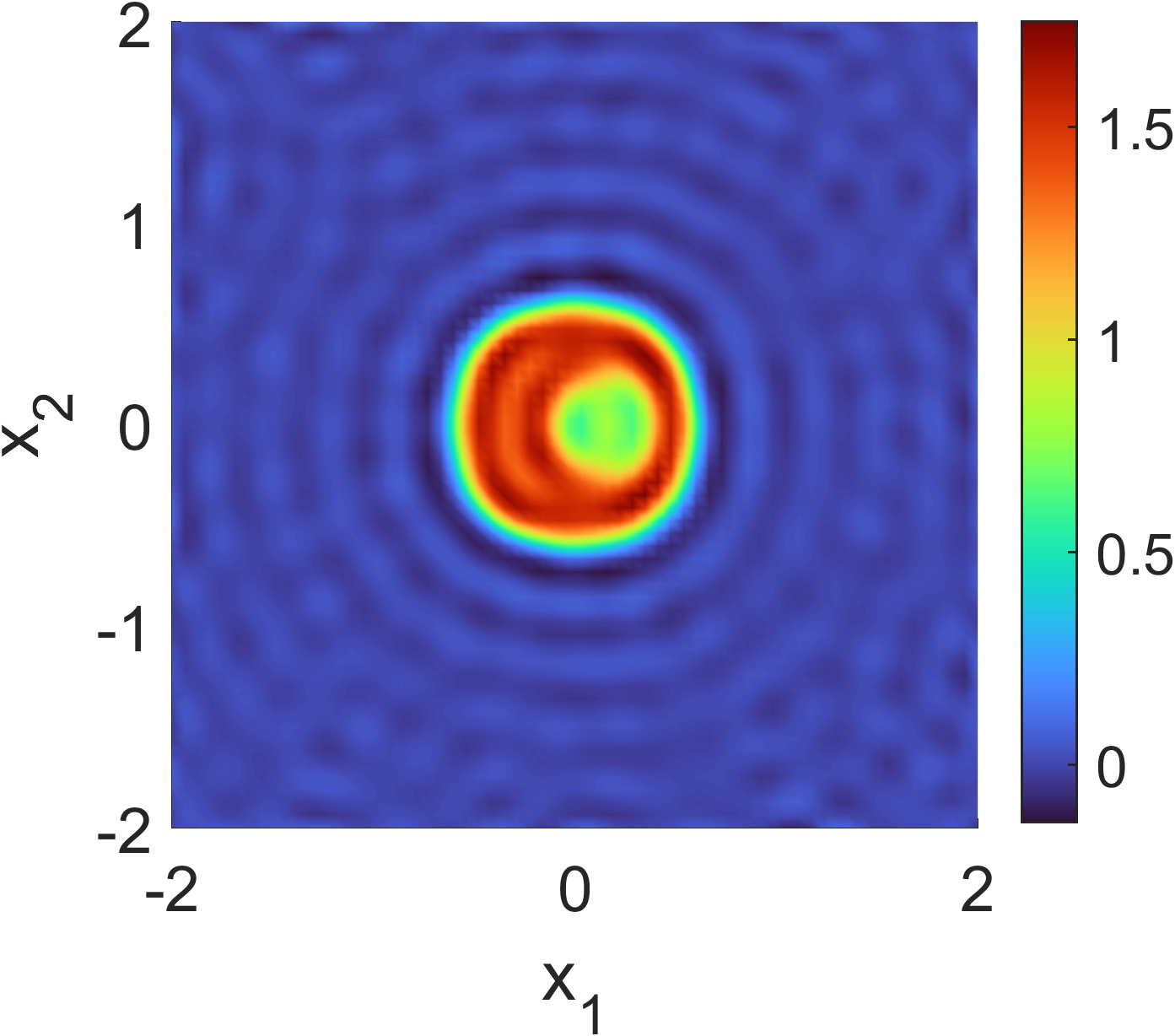}
        \caption{$R=100, \, N_{\text{mea}}=20000$}
    \end{subfigure}
   \caption{Reconstruction of the kite-shaped (top) and layer-included (bottom) scatterers from phaseless data with different measurement radii $R$. (a), (d) True $q$; (b), (c), (e), (f) real part of the reconstructions by the IB-CSI.}
    \label{fig:pl_R}
\end{figure}

We now turn to phaseless data, using the imaging equation \eqref{eq:csi_imaging_equation}. Table~\ref{tab:pl_R} and Figure~\ref{fig:pl_R} show the reconstructions of the kite-shaped and the layer-included scatterers from phaseless data with $3\%$ noise, measured on $\Gamma_R$ with $N_{\rm mea}=10\times 2kR$ points.

Unlike for phased data, the radius $R$ affects the accuracy. At $R=50$ the reconstructions are visibly worse. This agrees with Theorem~\ref{thm:imaging_identity}, since the terms neglected in the imaging equation decay  like $R^{-1}$. From $R=100$ on, the errors decrease and are close to those for phased data. A larger radius would slightly improve the reconstruction but would require more measurement points. We therefore use $R=100$ in the subsequent phaseless experiments.

With $R=100$ and $3\%$ noise fixed, we next vary the number of measurement points (Table~\ref{tab:pl_N} and Figure~\ref{fig:pl_R}). Phaseless data require far more points than phased data since the integral in \eqref{imaging_funct} is approximated by a sum over the measurement points, which is accurate only if the points resolve the oscillations of the integrand along $\Gamma_R$. For phased data, these oscillations do not depend on $R$. For phaseless data, the interference term $e^{2ikx\cdot d}\,\overline{u^s}$ oscillates like $e^{2ikR\cos(\theta-\theta_d)}$, so more than $2kR$ points are required. With fewer points, the sampling error dominates and the reconstruction deteriorates.  This explains why most of the improvement is reached at $N_{\rm mea}=10000$ and the gain beyond it is small. In the comparison below, we use $N_{\rm mea}=20000$.

\begin{table}[H]
    \centering
    \begin{minipage}[t]{0.48\textwidth}
        \centering
        \begin{tabular}{cccc}
        \hline
        $R$ & $N_{\rm mea}$ & Kite & Layer \\ \hline
        $50$  & $10000$  & $31.08\%$ & $29.72\%$ \\ \hline
        $100$ & $20000$  & $26.64\%$ & $25.88\%$ \\ \hline
        $400$ & $80000$  & $25.14\%$ & $24.69\%$ \\  \hline
        $800$ & $160000$ & $25.04\%$ & $24.64\%$ \\ \hline
        \end{tabular}
        \caption{$\mathcal{E}_{\text{final}}$ for IB-CSI reconstruction with phaseless data and different $R$.}\label{tab:pl_R}
    \end{minipage}
    \hfill
    \begin{minipage}[t]{0.48\textwidth}
        \centering
        \begin{tabular}{cccc}
        \hline
        $R$ & $N_{\rm mea}$ & Kite & Layer \\ \hline
        $100$ & $2000$  & $37.27\%$ & $32.87\%$ \\ \hline
        $100$ & $10000$ & $27.70\%$ & $26.32\%$ \\ \hline
        $100$ & $20000$ & $26.64\%$ & $25.88\%$ \\ \hline
        $100$ & $30000$ & $26.47\%$ & $25.76\%$ \\ \hline
        \end{tabular}
        \caption{$\mathcal{E}_{\text{final}}$ for IB-CSI reconstruction with phaseless data and different $N_{\text{mea}}$.}\label{tab:pl_N}
    \end{minipage}
\end{table}

\subsubsection{Effect of the correction term $\mathcal V$ at different noise levels}\label{sec:pl_correction}
\begin{figure}[H]
    \centering
    \begin{subfigure}[t]{0.32\textwidth}
        \includegraphics[width=\textwidth]{figures_secondtrial/true/kite.png}
        \caption{True $q$}
    \end{subfigure}
    \begin{subfigure}[t]{0.32\textwidth}
        \includegraphics[width=\textwidth]{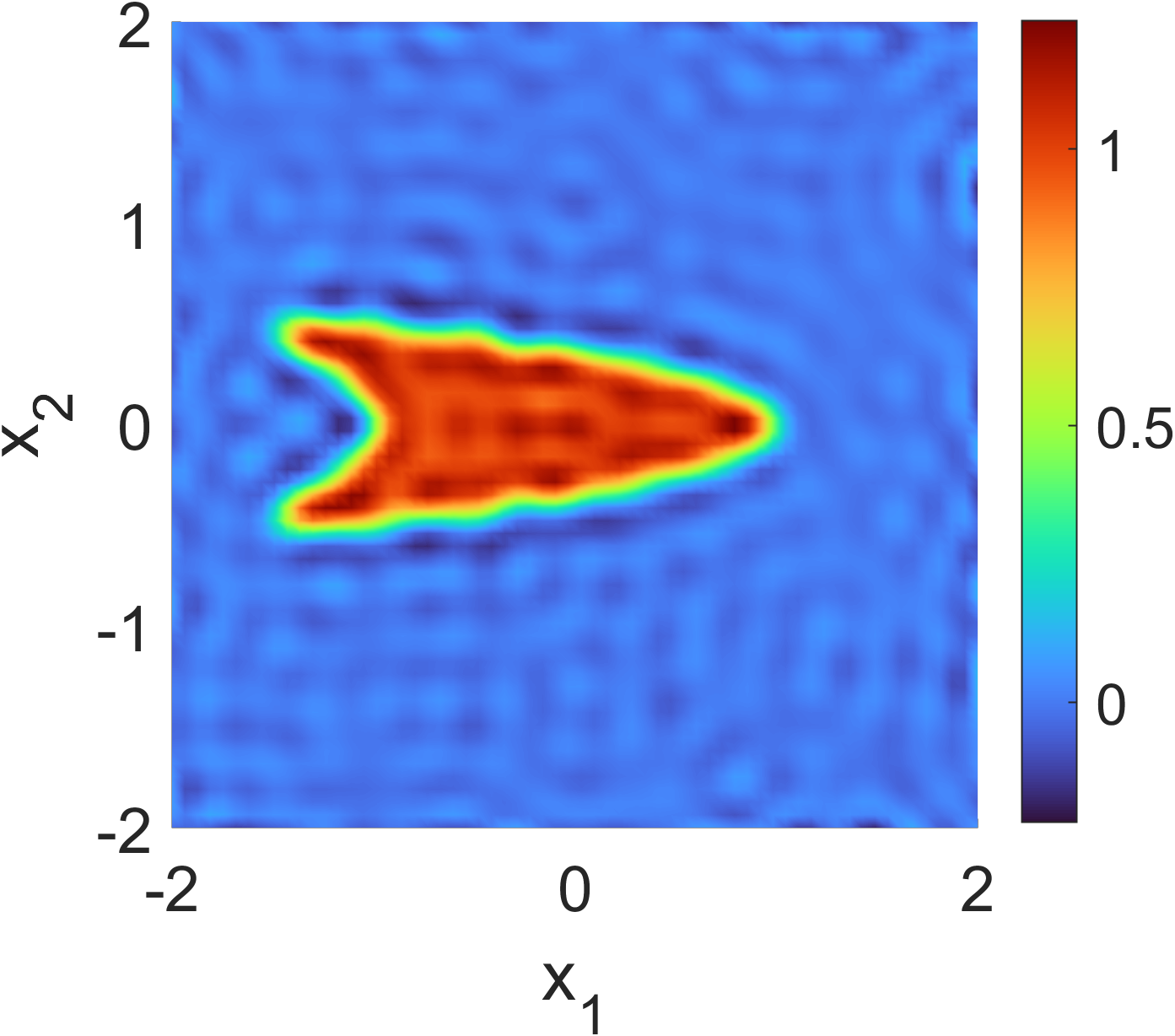}
        \caption{With $\mathcal V$}
    \end{subfigure}
    \begin{subfigure}[t]{0.32\textwidth}
        \includegraphics[width=\textwidth]{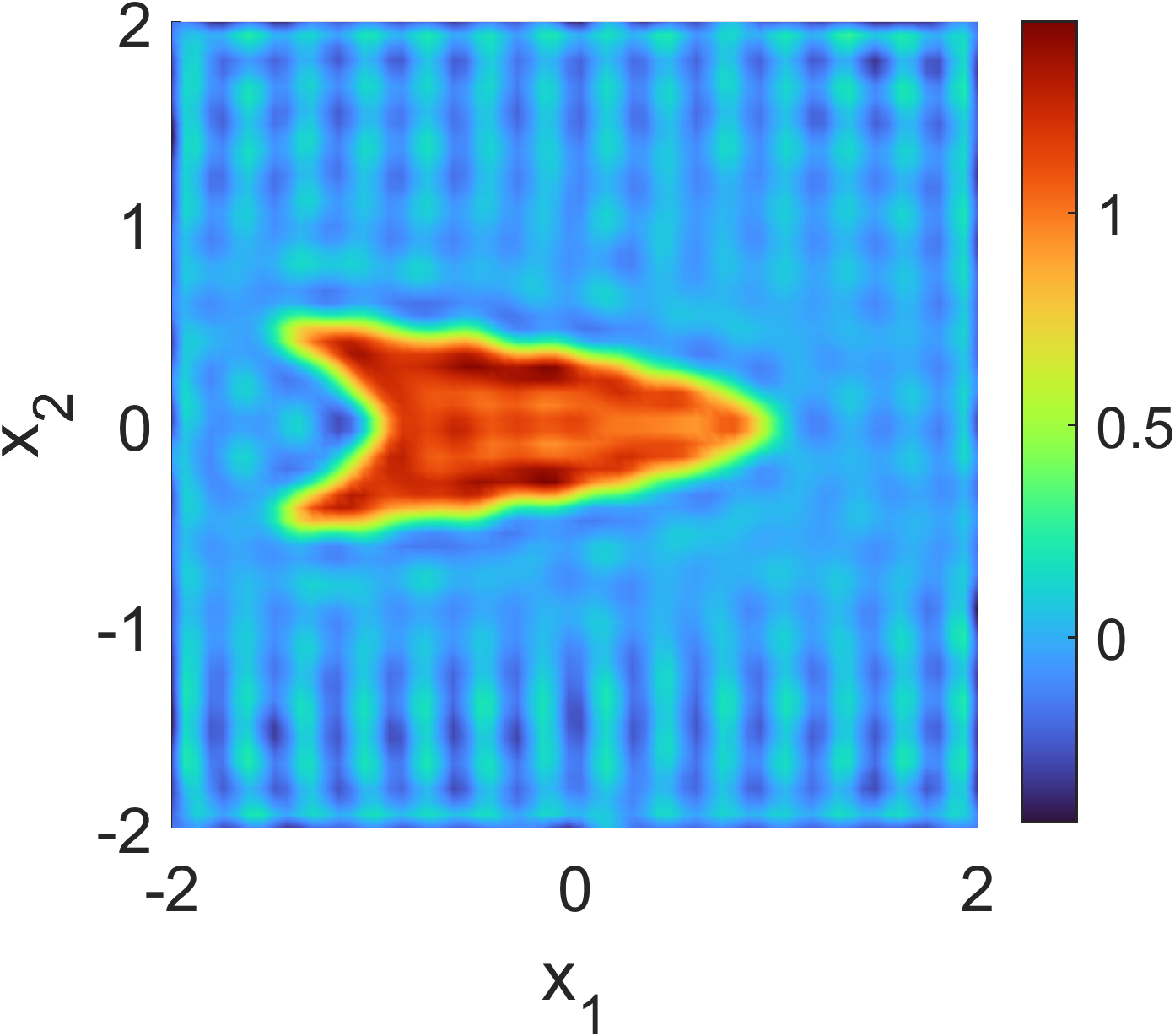}
        \caption{Without $\mathcal V$}
    \end{subfigure}

    \begin{subfigure}[t]{0.32\textwidth}
        \includegraphics[width=\textwidth]{figures_secondtrial/true/layer.png}
        \caption{True $q$}
    \end{subfigure}
    \begin{subfigure}[t]{0.32\textwidth}
        \includegraphics[width=\textwidth]{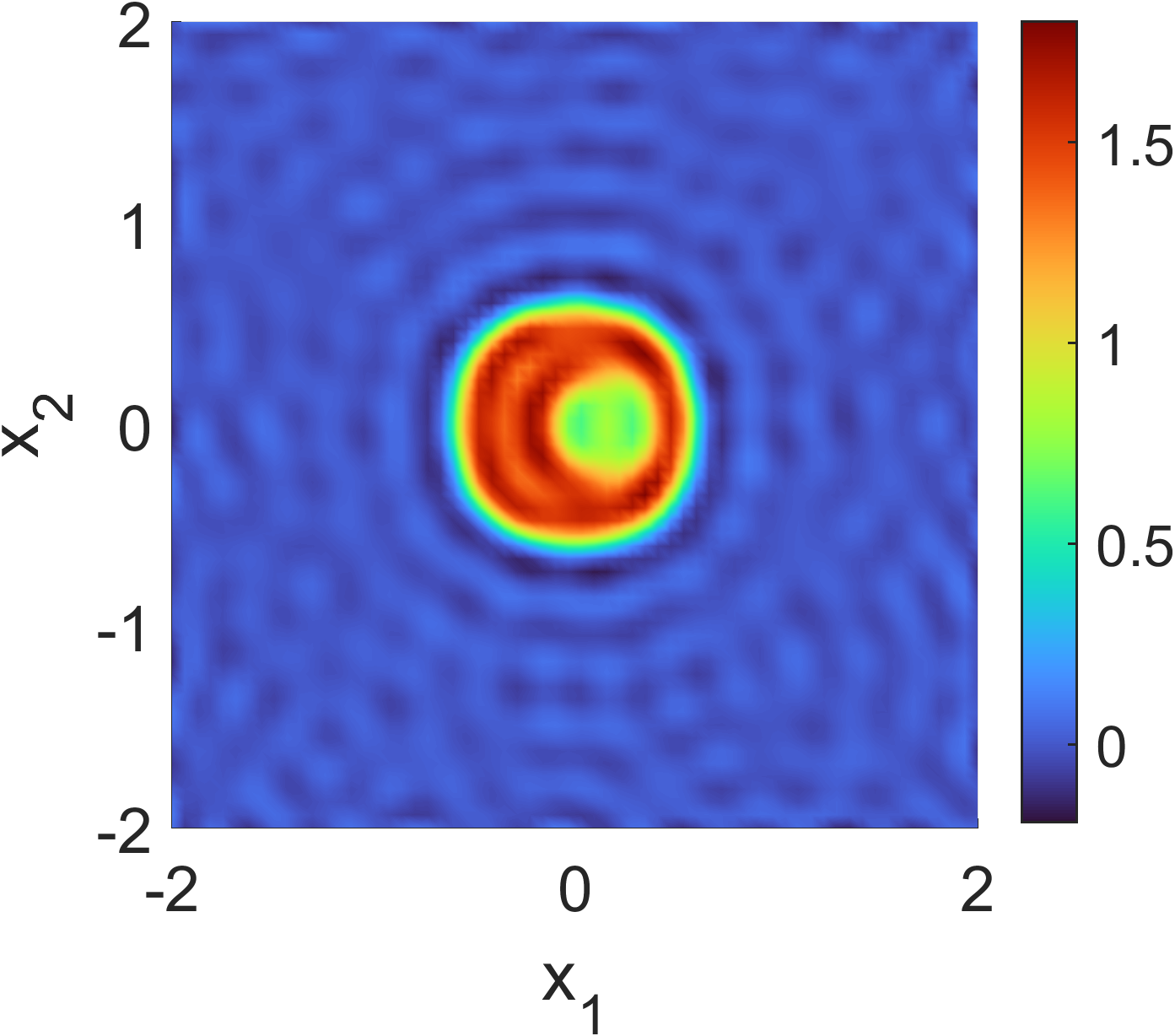}
        \caption{With $\mathcal V$}
    \end{subfigure}
    \begin{subfigure}[t]{0.32\textwidth}
        \includegraphics[width=\textwidth]{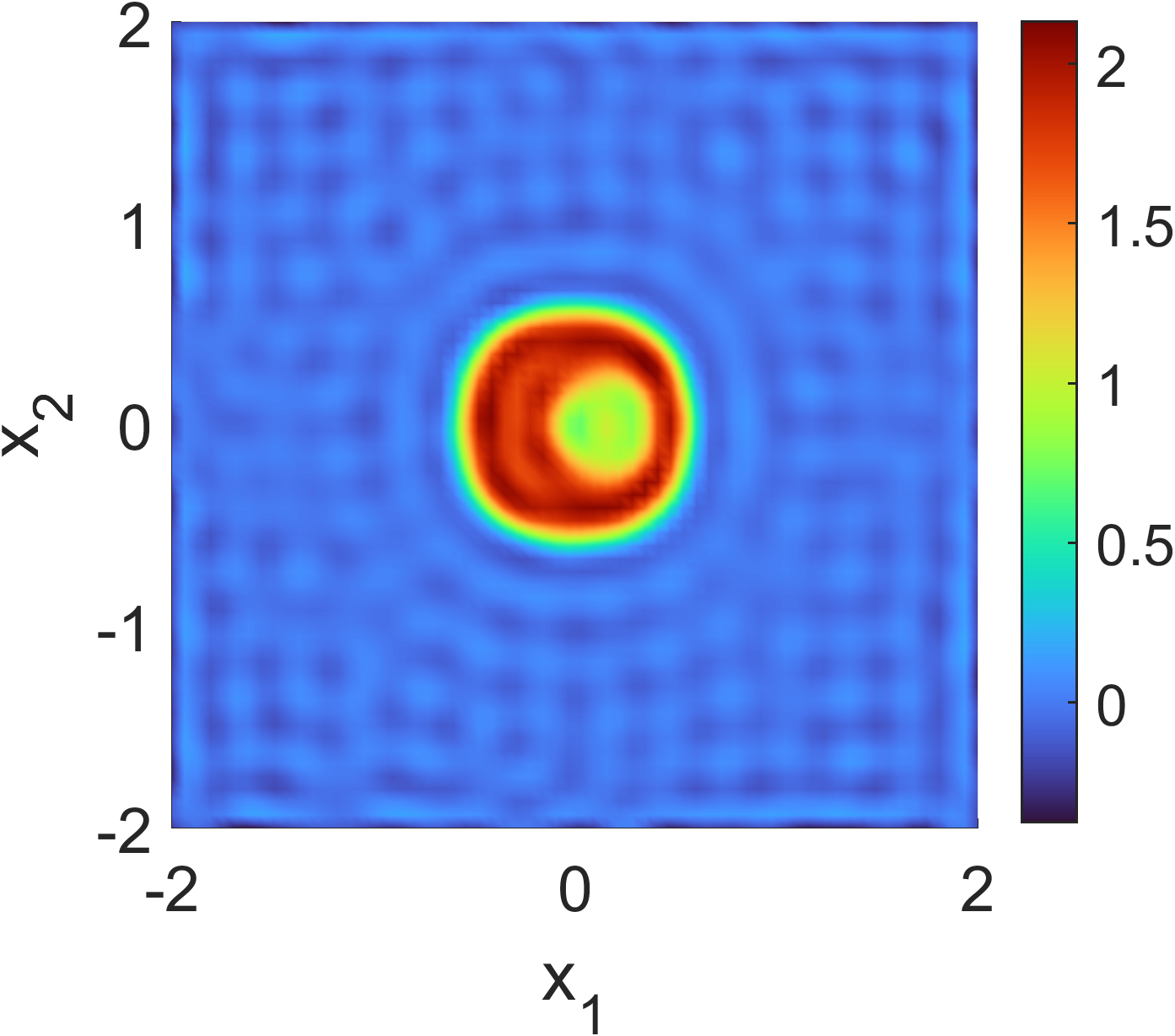}
        \caption{Without $\mathcal V$}
    \end{subfigure}
    \caption{Reconstruction of the kite-shaped (top) and layer-included (bottom) scatterers from phaseless data with $5\%$ noise. (a), (d) True $q$; real part of the reconstructions by the IB-CSI (b), (e) with $\mathcal{V}$ and (c), (f) without $\mathcal{V}$.}
    \label{fig:pl_correction}
\end{figure}

We now examine the role of the correction term $\mathcal V$ in the phaseless data equation. We compare the proposed IB-CSI with a version without correction, which uses the phased data equation $\mathcal A\omega_j\approx\mathcal I_j$ for the phaseless imaging function. The two versions differ only in the data equation. They use the same data, initial guess and reconstruction grid. We consider the kite-shaped and the layer-included scatterers, with phaseless data measured at $N_{\rm mea}=20000$ points on $\Gamma_{100}$ and $3\%$, $5\%$ and $10\%$ noise. The errors are listed in Table~\ref{tab:pl_correction}, and the reconstructions for $5\%$ noise are shown in Figure~\ref{fig:pl_correction}.

Without correction, the reconstructions are less accurate at every 
noise level since the data equation neglects $\mathcal V$, which 
decays only like $R^{-1/2}$, so its error is of order $R^{-1/2}$ 
instead of $R^{-1}$. The iteration then attributes the neglected 
term to the contrast source, which degrades the reconstruction. 
The effect is most pronounced in the penalty, which reaches 53\% 
without the correction against 5\% with it. Unlike measurement 
noise, the neglected term is the same at every iteration, so the 
iteration continues to respond to it, and the deterioration after 
the optimal iterate is correspondingly larger. The correction term 
removes this error at almost no additional cost. It only adds two 
inner products per incident direction to each application of 
$\mathcal T_j$ and $\mathcal T_j^*$.

\begin{table}[H]
    \centering
    \begin{tabular}{cc|ccc|ccc}
    \hline
    \multirow{2}{*}{Scatterer} & \multirow{2}{*}{Noise} & \multicolumn{3}{c|}{With $\mathcal V$} & \multicolumn{3}{c}{Without $\mathcal V$} \\
     & & $\mathcal E_{\rm opt}$ & $\mathcal E_{\rm final}$ & $P$ & $\mathcal E_{\rm opt}$ & $\mathcal E_{\rm final}$ & $P$ \\ \hline
    \multirow{3}{*}{Kite-shaped}  & $3\%$  & \textbf{25.32\%} & \textbf{26.64\%} & \textbf{5.19\%}  & $30.53\%$ & $46.83\%$ & $53.38\%$ \\
                           & $5\%$  & \textbf{25.97\%} & \textbf{28.59\%} & \textbf{10.07\%} & $31.15\%$ & $48.05\%$ & $54.28\%$ \\
                           & $10\%$ & \textbf{28.25\%} & \textbf{34.77\%} & \textbf{23.07\%} & $32.15\%$ & $53.69\%$ & $67.00\%$ \\ \hline
    \multirow{3}{*}{Layer-included} & $3\%$  & \textbf{25.38\%} & \textbf{25.88\%} & \textbf{1.96\%}  & $29.25\%$ & $36.68\%$ & $25.42\%$ \\
                           & $5\%$  & \textbf{25.99\%} & \textbf{27.32\%} & \textbf{5.12\%}  & $29.45\%$ & $37.39\%$ & $26.96\%$ \\
                           & $10\%$ & \textbf{27.85\%} & \textbf{32.69\%} & \textbf{17.38\%} & $30.76\%$ & $42.16\%$ & $37.04\%$ \\ \hline
    \end{tabular}
    \caption{Optimal error, final error and penalty for phaseless data by IB-CSI with and without the correction term $\mathcal{V}$ at different noise levels. Bold entries mark the better method.}
    \label{tab:pl_correction}
\end{table}

\subsubsection{Comparison with the PD-CSI at different noise levels}\label{sec:pl_noise}
\begin{figure}[H]
    \centering
    \begin{minipage}[c]{\noisefigw}
        \begin{subfigure}{\textwidth}
            \includegraphics[width=\textwidth]{figures_secondtrial/true/mix.png}
            \caption{True $q$}
        \end{subfigure}
    \end{minipage}
    \hspace{0.02\textwidth}
    \begin{minipage}[c]{2.08\noisefigw}
        \begin{subfigure}[t]{0.48\textwidth}
            \includegraphics[width=\textwidth]{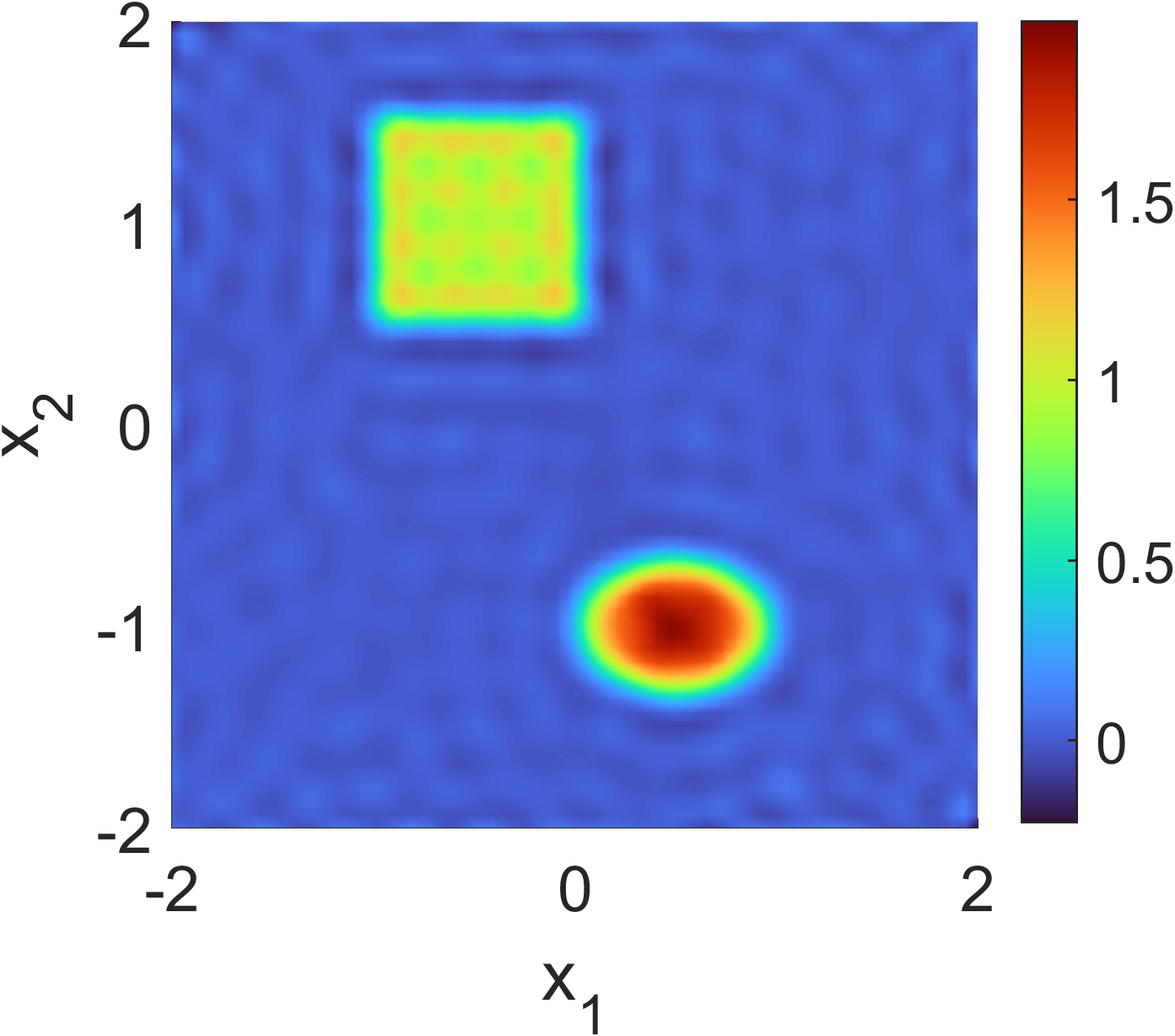}
            \caption{IB-CSI, $3\%$ noise}
        \end{subfigure}\hfill
        \begin{subfigure}[t]{0.48\textwidth}
            \includegraphics[width=\textwidth]{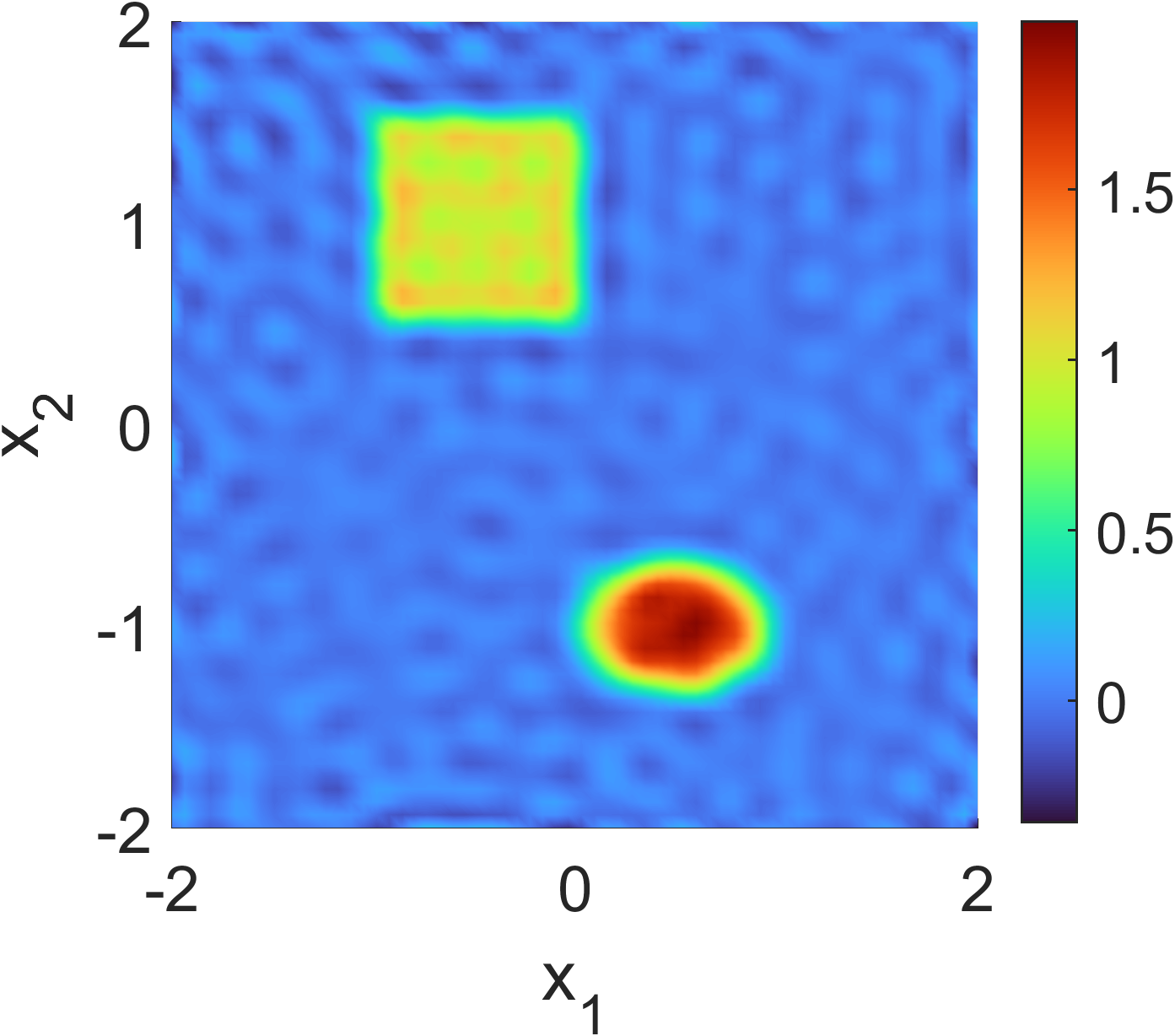}
            \caption{IB-CSI, $10\%$ noise}
        \end{subfigure}

        \smallskip
        \begin{subfigure}[t]{0.48\textwidth}
            \includegraphics[width=\textwidth]{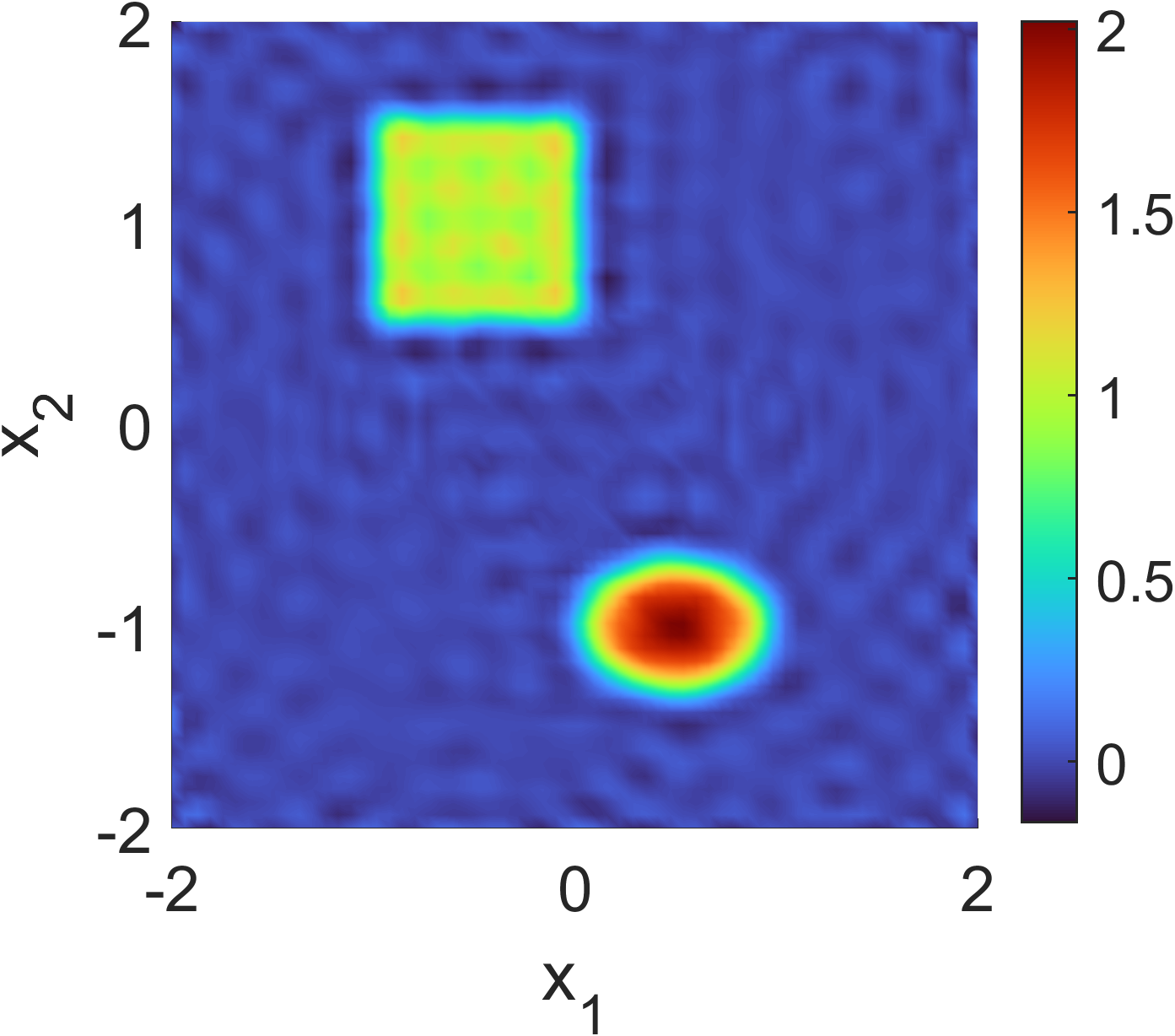}
            \caption{PD-CSI, $3\%$ noise}
        \end{subfigure}\hfill
        \begin{subfigure}[t]{0.48\textwidth}
            \includegraphics[width=\textwidth]{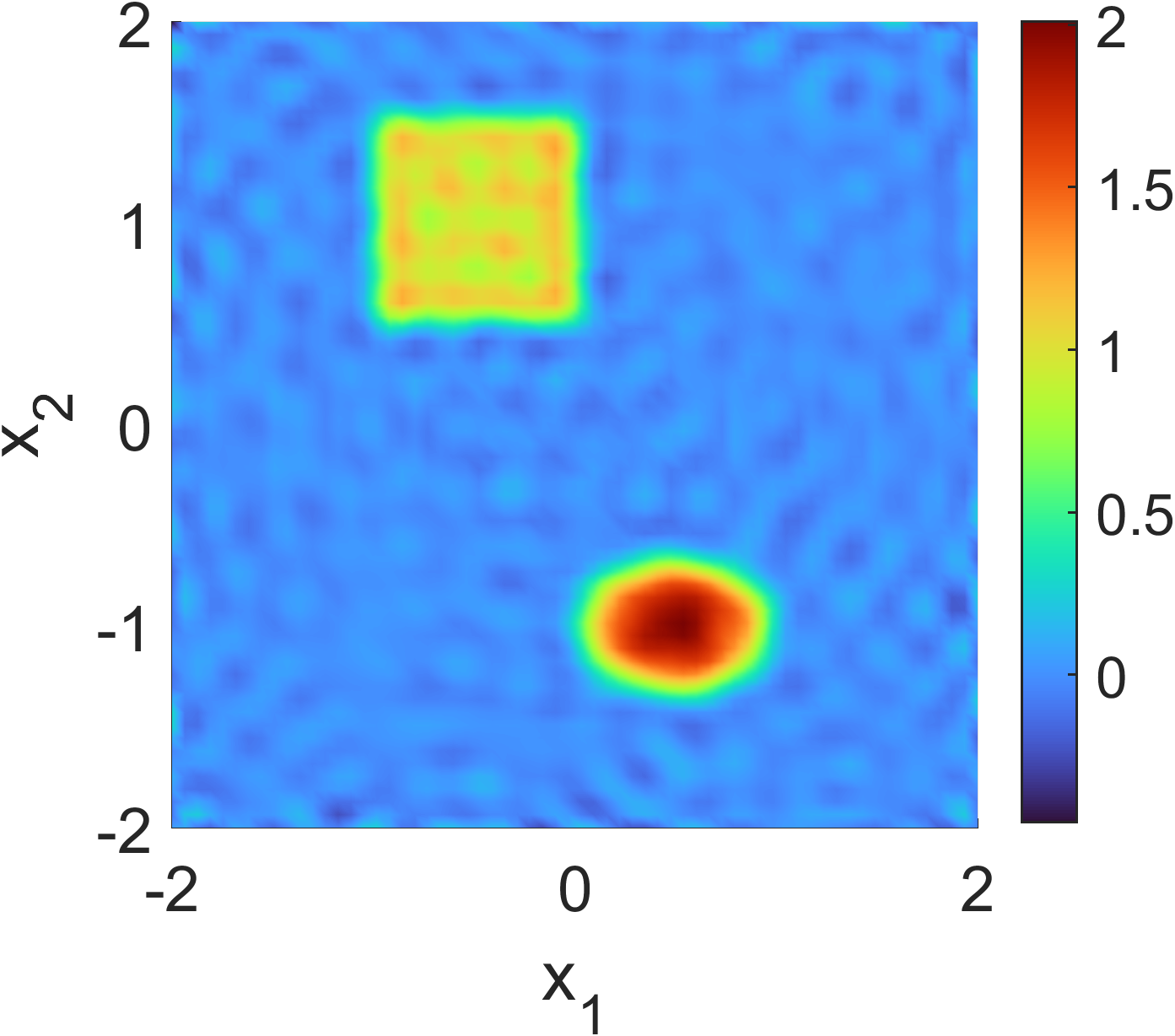}
            \caption{PD-CSI, $10\%$ noise}
        \end{subfigure}
    \end{minipage}
    \caption{Reconstruction of the two-component (rectangular and elliptical) scatterer from phaseless data with different noise levels. (a) True $q$; real part of the reconstructions by (b), (c) the IB-CSI and (d), (e) PD-CSI.}
    \label{fig:pl_mix}
\end{figure}

We compare the IB-CSI, using the imaging equation \eqref{eq:csi_imaging_equation}, with PD-CSI \cite{LiZhengLi2009}, which fits the measured intensities. Both methods are run on the reduced domain selected by the imaging function, so that the comparison isolates the effect of the data equation. Following the experiments above, the phaseless data of the star-shaped, U-shaped and two-component scatterers are measured at $N_{\rm mea}=20000$ points on $\Gamma_{100}$, with $3\%$, $5\%$ and $10\%$ noise.
Both methods use the same data and the same reconstruction grid. The results are shown in Table~\ref{tab:pl_noise} and Figure~\ref{fig:pl_mix}.

\begin{table}[H]
    \centering
    \setlength{\tabcolsep}{4pt}
    \begin{tabular}{ll|ccc|ccc}
    \hline
    & & \multicolumn{3}{c|}{IB-CSI} & \multicolumn{3}{c}{PD-CSI} \\
    Scatterer & Noise & $\mathcal E_{\mathrm{opt}}$ & $\mathcal E_{\mathrm{final}}$ & $\mathcal P$ & $\mathcal E_{\mathrm{opt}}$ & $\mathcal E_{\mathrm{final}}$ & $\mathcal P$ \\ \hline
    \multirow{3}{*}{Star-shaped}   & $3\%$  & \textbf{32.57\%} & \textbf{32.77\%} & \textbf{0.62\%}  & $32.78\%$ & $33.37\%$ & $1.81\%$ \\
                                   & $5\%$  & \textbf{32.86\%} & \textbf{33.51\%} & \textbf{1.98\%}  & $33.33\%$ & $34.76\%$ & $4.28\%$ \\
                                   & $10\%$ & \textbf{34.07\%} & \textbf{36.34\%} & \textbf{6.66\%}  & $34.85\%$ & $38.30\%$ & $9.89\%$ \\ \hline
    \multirow{3}{*}{U-shaped}      & $3\%$  & \textbf{31.90\%} & \textbf{32.34\%} & \textbf{1.38\%}  & $32.60\%$ & $33.48\%$ & $2.71\%$ \\
                                   & $5\%$  & \textbf{32.46\%} & \textbf{33.62\%} & \textbf{3.57\%}  & $33.48\%$ & $35.46\%$ & $5.93\%$ \\
                                   & $10\%$ & \textbf{34.33\%} & \textbf{37.69\%} & \textbf{9.79\%}  & $35.75\%$ & $40.03\%$ & $11.99\%$ \\ \hline
    \multirow{3}{*}{Two-component} & $3\%$  & $20.37\%$ & $21.45\%$ & \textbf{5.30\%}  & \textbf{18.41\%} & \textbf{20.43\%} & $11.00\%$ \\
                                   & $5\%$  & $20.85\%$ & \textbf{23.03\%} & \textbf{10.47\%} & \textbf{19.33\%} & $23.61\%$ & $22.14\%$ \\
                                   & $10\%$ & $23.65\%$ & \textbf{30.14\%} & \textbf{27.45\%} & \textbf{22.06\%} & $30.47\%$ & $38.15\%$ \\ \hline
    \end{tabular}
    \caption{Optimal error, final error and penalty for phaseless data with different noise levels. Bold entries mark the better method.}\label{tab:pl_noise}
\end{table}

Both methods recover the shape, location and contrast of the three scatterers. The main difference lies in how the error evolves after the optimal iteration. The IB-CSI has a smaller penalty in every case, so its semi-convergence is milder. This can be explained by the structure of the data. The imaging function integrates the data against the smooth kernel $\Psi$ over $\Gamma_R$, which averages out much of the measurement noise. PD-CSI fits the noisy intensities directly, so it eventually starts fitting the noise. As a result, the final reconstruction of the IB-CSI stays close to its best one, and the stopping index is less critical in practice.

PD-CSI attains a slightly lower optimal error for the two-component scatterer. In this case, the terms neglected in the imaging equation are larger because the scatterer has a larger support and its components interact. This modeling error limits the accuracy that the IB-CSI can reach. PD-CSI uses the exact intensity model and does not have this limitation. However, its advantage is small and is offset by its stronger semi-convergence, especially at higher noise levels.
The proposed algorithm is also computationally cheaper. The imaging function is computed only once, after which each iteration works on the reconstruction grid alone, independently of $N_{\rm mea}$, whereas each iteration of PD-CSI involves all $20000$ measurement points. On average, a complete reconstruction took $3352$ seconds with the proposed method and $6125$ seconds with PD-CSI.

\section{Conclusion}\label{section6}

We have developed an imaging-based contrast source inversion 
(IB-CSI) method for quantitative biharmonic inverse scattering 
with phased and phaseless measurements. The central idea is to 
incorporate the imaging function into CSI as a new data equation, 
in addition to using it for domain reduction and initialization. 
For phaseless measurements, we have derived in closed form the leading interference term in the imaging function. Incorporating it improves the asymptotic accuracy from $\mathcal O(R^{-1/2})$ to $\mathcal O(R^{-1})$ without introducing quadratic terms in the contrast source, as confirmed numerically in Section 5. The data equation is then approximate rather than exact, but its error is controlled by $R$. Numerical experiments demonstrate that IB-CSI exhibits 
consistently milder semi-convergence than conventional CSI methods in the presence of measurement noise, so that the reconstruction is less sensitive to the choice of stopping index. IB-CSI also achieves a lower optimal error than CSI for phased data and comparable accuracy for phaseless data. Moreover, the computational cost per iteration is independent of the number of 
measurement points once the imaging function has been computed. 
The derivation uses only far field asymptotics, so the 
construction is not restricted to the biharmonic setting.

\vspace{0.3cm}

\noindent {\bf Declaration of generative AI use.}
The authors used ChatGPT and Claude to refine the presentation of the manuscript, verify mathematical proofs, and assist with the implementation of conventional CSI methods. The ideas, mathematical proofs, and implementation of the proposed method were developed by the authors. All numerical experiments were conducted by the authors. The authors reviewed the AI-assisted content and take full responsibility for the final manuscript.

\vspace{0.3cm}

\noindent {\bf Acknowledgment.} The research of T.-P. Nguyen is partially supported by the NSF Grant DMS-2513647. The research of D.-L. Nguyen and N. H. Nguyen is partially supported by NSF Grant DMS-2243854.

\bibliographystyle{abbrv}
\bibliography{references}

@article{TyniSerov2018,
  author  = {Tyni, Teemu and Serov, Valery},
  title   = {Scattering problems for perturbations of
             the multidimensional biharmonic operator},
  journal = {Inverse Probl. Imaging},
  volume  = {12},
  number  = {1},
  pages   = {205--227},
  year    = {2018},
  doi     = {10.3934/ipi.2018008}
}

@article{RabieniaHaratbar2021,
  author  = {RabieniaHaratbar, Siamak},
  title   = {Inverse scattering and stability for
             the biharmonic operator},
  journal = {Inverse Probl. Imaging},
  volume  = {15},
  number  = {2},
  pages   = {271--283},
  year    = {2021},
  doi     = {10.3934/ipi.2020064}
}

@article{HarjuKultimaSerovTyni2021,
  author  = {Harju, Markus and Kultima, Jaakko
             and Serov, Valery and Tyni, Teemu},
  title   = {Two-dimensional inverse scattering for
             quasi-linear biharmonic operator},
  journal = {Inverse Probl. Imaging},
  volume  = {15},
  number  = {5},
  pages   = {1015--1033},
  year    = {2021},
  doi     = {10.3934/ipi.2021026}
}

@article{KultimaSerov2022,
  author  = {Kultima, Jaakko and Serov, Valery},
  title   = {Reconstruction of singularities in
             two-dimensional quasi-linear biharmonic operator},
  journal = {Inverse Probl. Imaging},
  volume  = {16},
  number  = {5},
  pages   = {1047--1061},
  year    = {2022},
  doi     = {10.3934/ipi.2022011}
}

@article{LiWang2024,
  author  = {Li, Peijun and Wang, Xu},
  title   = {Inverse scattering for the biharmonic wave
             equation with a random potential},
  journal = {SIAM J. Math. Anal.},
  volume  = {56},
  number  = {2},
  pages   = {1959--1995},
  year    = {2024},
  doi     = {10.1137/22M1538399}
}

@article{ZhuGe2025,
  author  = {Zhu, Tielei and Ge, Zhihao},
  title   = {Direct imaging methods for inverse scattering
             problem of biharmonic wave with phased and
             phaseless data},
  journal = {Inverse Probl.},
  volume  = {41},
  number  = {9},
  pages   = {095003},
  year    = {2025},
  doi     = {10.1088/1361-6420/ae002b}
}

@article{CejaAyalaHarrisOzochiawaeze2026,
  author  = {Ceja Ayala, Rafael and Harris, Isaac
             and Ozochiawaeze, General},
  title   = {Factorization method for the biharmonic
             scattering problem for an absorbing
             penetrable scatterer},
  journal = {Commun. Anal. Comput.},
  volume  = {9},
  pages   = {16--39},
  year    = {2026},
  doi     = {10.3934/cac.2026010}
}

@article{VanDenBergKleinman1997,
  author  = {van den Berg, Peter M.
             and Kleinman, Ralph E.},
  title   = {A contrast source inversion method},
  journal = {Inverse Probl.},
  volume  = {13},
  number  = {6},
  pages   = {1607--1620},
  year    = {1997},
  doi     = {10.1088/0266-5611/13/6/013}
}

@article{VanDenBergVanBroekhovenAbubakar1999,
  author  = {van den Berg, Peter M.
             and van Broekhoven, A. L.
             and Abubakar, Aria},
  title   = {Extended contrast source inversion},
  journal = {Inverse Probl.},
  volume  = {15},
  number  = {5},
  pages   = {1325--1344},
  year    = {1999},
  doi     = {10.1088/0266-5611/15/5/315}
}

@article{VanDenBergAbubakar2001,
  author  = {van den Berg, Peter M.
             and Abubakar, Aria},
  title   = {Contrast source inversion method:
             State of art},
  journal = {Prog. Electromagn. Res.},
  volume  = {34},
  pages   = {189--218},
  year    = {2001},
  doi     = {10.2528/PIER01061103}
}

@article{LiZhengLi2009,
  author  = {Li, Lianlin and Zheng, Hu and Li, Fang},
  title   = {Two-dimensional contrast source inversion
             method with phaseless data: {TM} case},
  journal = {IEEE Trans. Geosci. Remote Sens.},
  volume  = {47},
  number  = {6},
  pages   = {1719--1736},
  year    = {2009},
  doi     = {10.1109/TGRS.2008.2006360}
}

@article{ZhengLiLi2009,
  author  = {Zheng, Hu and Li, Lianlin and Li, Fang},
  title   = {A multi-frequency {MRCSI} algorithm
             with phaseless data},
  journal = {Inverse Probl.},
  volume  = {25},
  number  = {6},
  pages   = {065006},
  year    = {2009},
  doi     = {10.1088/0266-5611/25/6/065006}
}

@article{KlibanovEtAl2018,
  author  = {Klibanov, Michael V.
             and Koshev, Nikolay A.
             and Nguyen, Dinh-Liem
             and Nguyen, Loc H.
             and Brettin, Aaron
             and Astratov, Vasily N.},
  title   = {A numerical method to solve a phaseless
             coefficient inverse problem from a single
             measurement of experimental data},
  journal = {SIAM J. Imaging Sci.},
  volume  = {11},
  number  = {4},
  pages   = {2339--2367},
  year    = {2018},
  doi     = {10.1137/18M1179560}
}

@article{ItoJinZou2013,
  author  = {Ito, Kazufumi and Jin, Bangti and Zou, Jun},
  title   = {A two-stage method for inverse
             medium scattering},
  journal = {J. Comput. Phys.},
  volume  = {237},
  pages   = {211--223},
  year    = {2013},
  doi     = {10.1016/j.jcp.2012.12.004}
}

@article{NguyenRavi2026,
  author  = {Nguyen, Dinh-Liem and Nguyen, Nhung H and Ravi, Aravinth},
  title   = {A spectral model-informed neural network for inverse source problems},
  journal = {Submitted (arXiv:2609.33062)},
  volume  = {},
  pages   = {},
  year    = {2026},
  doi     = {arXiv:2609.33062}
}

@article{Lechleiter2014,
  author  = {Lechleiter, Armin and Nguyen, Dinh-Liem
            },
  title   = {A trigonometric Galerkin method for volume integral equations arising in TM grating scattering},
  journal = {Adv. Comput. Math.},
  volume  = {40},
  number  = {},
  pages   = {1-25},
  year    = {2014},
  doi     = {}
}

@article{NguyenTruong2026,
  author  = {Nguyen, Dinh-Liem and Truong, Trung},
  title   = {A direct inversion method for the inverse scattering problem with phaseless data},
  journal = {Submitted},
  volume  = {},
  pages   = {},
  year    = {2026},
  doi     = {}
}

@misc{CejaAyalaHarrisSanchezVizuet2025,
  author        = {Ceja Ayala, Rafael
                   and Harris, Isaac
                   and S{\'a}nchez-Vizuet, Tonatiuh},
  title         = {Well-posedness for the biharmonic
                   scattering problem for a
                   penetrable obstacle},
  journal       = {Preprint (arXiv:2506.10176)},
    year          = {2025},
  primaryClass  = {math.AP},
}

@article{HarrisLiOzochiawaeze2026,
  author  = {Harris, Isaac and Li, Peijun
             and Ozochiawaeze, General},
  title   = {Sampling methods for the inverse cavity
             scattering problem of biharmonic waves},
  journal = {Inverse Probl.},
  volume  = {42},
  number  = {1},
  pages   = {015002},
  year    = {2026},
  doi     = {10.1088/1361-6420/ae2ef8}
}

@article{Chen2015PhaselessIB,
  title={Phaseless imaging by reverse time migration: acoustic waves},
  author={Chen, Zhiming and Huang, Guanghui},
  journal={NMTMA},
  volume={10},
  number={1},
  pages={1--21},
  year={2017},
  publisher={Cambridge University Press}
}

@article{LeNguyenNguyenTruong2023,
  author  = {Le, Thu and Nguyen, Dinh-Liem
             and Nguyen, Vu and Truong, Trung},
  title   = {Sampling type method combined with deep
             learning for inverse scattering with
             one incident wave},
  journal = {Contemp. Math.},
  volume  = {784},
  pages   = {63--80},
  year    = {2023},
  doi     = {10.1090/conm/784/15753}
}

@book{ColtonKress2013,
  author    = {Colton, David and Kress, Rainer},
  title     = {Inverse Acoustic and Electromagnetic Scattering Theory},
  edition   = {3},
  publisher = {Springer},
  address   = {New York},
  year      = {2013}
}

@article{NingHanZou2024,
  author  = {Ning, Jianfeng and Han, Fuqun and Zou, Jun},
  title   = {A Direct Sampling Method and Its Integration with Deep Learning for Inverse Scattering Problems with Phaseless Data},
  journal = {SIAM J. Sci. Comput.},
  volume  = {47},
  number  = {2},
  pages   = {C343--C368},
  year    = {2025},
  doi     = {10.1137/24M1642627}
}
\end{document}